\documentclass[11pt,leqno]{amsart}
\usepackage[foot]{amsaddr}
\usepackage{amsthm,amsfonts,amssymb,amsmath,amscd,latexsym}
\usepackage{graphicx,exscale,cite,epsfig}
\usepackage{mathrsfs}
\usepackage{enumitem}
\usepackage{hyperref,xcolor}
\usepackage{fullpage}
\usepackage{bbm}

\usepackage[perpage]{footmisc}

\renewcommand{\geq}{\geqslant}
\renewcommand{\leq}{\leqslant}
\newcommand\bp{\begin{pmatrix}}
\newcommand\ep{\end{pmatrix}}
\def\eps{\varepsilon}
\newcommand{\Id}{{\rm Id }}

\DeclareMathOperator{\avg}{avg}

\DeclareMathOperator{\diag}{diag}

\DeclareMathOperator{\sgn}{sign}
\usepackage{scalerel,stackengine}
\stackMath
\newcommand\reallywidehat[1]{%
\savestack{\tmpbox}{\stretchto{%
  \scaleto{%
    \scalerel*[\widthof{\ensuremath{#1}}]{\kern-.6pt\bigwedge\kern-.6pt}%
    {\rule[-\textheight/2]{1ex}{\textheight}}
  }{\textheight}
}{0.5ex}}
\stackon[1pt]{#1}{\tmpbox}
}
\newcommand\ba{\begin{equation}\begin{aligned}}
\newcommand\ea{\end{aligned}\end{equation}}
\newcommand{\be}{\begin{equation}}
\newcommand{\ee}{\end{equation}}
\newcommand{\bes}{\begin{equation*}}
\newcommand{\ees}{\end{equation*}}

\newtheorem{theorem}{Theorem}[section]
\newtheorem{proposition}[theorem]{Proposition}
\newtheorem{corollary}[theorem]{Corollary}

\newtheorem{lemma}[theorem]{Lemma}
\newtheorem{definition}[theorem]{Definition}
\newtheorem*{definition*}{Definition}

\theoremstyle{remark}
\newtheorem{remark}{Remark}
\newtheorem*{remark*}{Remark}

\newcommand{\Rmnum}[1]{\uppercase\expandafter{\romannumeral #1} }
 \numberwithin{equation}{section}

\allowdisplaybreaks[4]

\NewCommandCopy{\accentSan}{\d}

\def \per {\mathrm{per} }
\def\vp{\varphi}
\def \f {\frac}
\def \p {\partial}
\def \d {\mathrm{d}}
\def \i {\mathrm{i\,}}
\def \e {\mathrm{e}}

\def \Op {\mathrm{Op}}
\def \ad {\mathrm{ad}}
\def \cR {\mathbf {\mathcal{R}}}
\def \cL {\mathbf {\mathcal{L}}}

\def \cB{\mathcal{B}}

\def \fp{\mathfrak{p}}
\def \cA {\mathcal{A}}
\def \frL {\mathfrak{L}}
\def \fL {\mathbf{L}}
\def \cJ {\mathcal{J}}

\def \cT {\mathcal{T}}
\def \mR {\mathbb{R}}
\def \mB {\mathbb{B}}
\def \mF {\mathbb{F}}
\def \mI {\mathbb{I}}
\def \mU {\mathbb{U}}
\def \mC {\mathbb{C}}
\def \mCP {\mathbb{CP}}
\def \mN {\mathbb{N}}
\def \mT {\mathbb{T}}
\def \mZ {\mathbb{Z}}
\def \cO {\mathcal{O}}

\def \cS {\mathcal{S}}

\def \cD {\mathcal{D}}

\def \cP {\mathcal{P}}
\def \ux {\underline{x}}
\def \uz {\underline{z}}
\def \ud {\underline{d}}
\def \uw {\underline{w}}
\def\ueta{\underline{\eta}}
\def \I {{\rm I}}
\def \bD {\mathbf{D}}
\numberwithin{equation}{section}

\begin{document}

\title[Instability of Stokes waves]{Spectral instability of finite-depth Stokes waves\\ of arbitrary amplitude}

\author{L.~Miguel Rodrigues}
\address{
Univ Rennes, CNRS, IRMAR - UMR 6625, F-35000 Rennes, France}
\email{{\tt luis-miguel.rodrigues@univ-rennes1.fr}}
\thanks{Research of L.M.R. is partially supported by the ANR Project HEAD ANR-24-CE40-3260 and by France 2030 through the programme Centre Henri Lebesgue ANR-11-LABX-0020-01. He also acknowledges support of the Institut Henri Poincaré (UAR 839 CNRS-Sorbonne Université), and LabEx CARMIN (ANR-10-LABX-59-01) during the scientific trimester \emph{Mathematical Developments in Geophysical Fluid Dynamics}.}
\author{Changzhen Sun}
\address{Universit\'e de Marie-et-Louis-Pasteur, CNRS, Laboratoire de Math\'ematiques de Besan\c{c}on (UMR CNRS 6623), F-25000 Besançon, France.}
\email{changzhen.sun@cnrs.fr}
\thanks{Research of C.S. is partially supported by the ANR Project HEAD ANR-24-CE40-3260.}

\author{Zhao Yang}
\address{State Key Laboratory of Mathematical Sciences, Academy of Mathematics and Systems Science, Chinese Academy of Sciences, Beijing 100190, China.}
\email{yangzhao@amss.ac.cn}
\thanks{}

\begin{abstract}
We investigate the dynamics of the inviscid gravity water-wave system over a flat horizontal bottom, linearized about any member of the global Stokes family of smooth irrotational periodic wave solutions. The main upshot of our analysis is the generic spectral instability of irrotational finite-depth Stokes waves, irrespective of their amplitude. Our spectral analysis of waves of arbitrary amplitude makes the most of both pseudodifferential calculus to identify infinitely many approximate high-frequency spectral crossings, and Hamiltonian stability theory to characterize instability near these crossings through sharp indices depending analytically on the background wave. Recent small-amplitude results by Berti, Corsi, Maspero and Ventura imply that these indices are nontrivial, and analyticity propagates their generic nonvanishing to arbitrary amplitude. We also provide, regardless of the wave amplitude, an accompanying detailed description of the shape of the high-frequency spectrum, implying the generic presence of infinitely many instability bubbles. As a byproduct, we solve one of the few remaining open questions of the small-amplitude spectral analysis and prove that generic small-amplitude waves simultaneously exhibit all the infinitely many instability bubbles suggested by the careful numerical experiments of Deconinck and Oliveras, one associated with each nonzero collision of eigenvalues with opposite Krein signatures at zero amplitude.
\vspace{0.5em}


\vspace{0.5em}

\end{abstract} 
\maketitle 
\tableofcontents

\section*{Foreword}

Before delving into a more precise, but technical, introduction, we would like to provide a first, more informal, broader overview of what are the technical challenges at stake in the present work. 

The first point we would like to stress is that our spectral analysis does not fit into one of the most standard categories of nonlinear wave spectral studies. Indeed it does not proceed from a small-amplitude/near-constant analysis, nor a near-integrable computation, nor from a homotopy or monotonicity argument. By design the first category is restricted to small-amplitude waves and encompasses essentially all the water-wave spectral studies that we discuss in detail below. The second category arises typically in combined small-amplitude/long-wavelength or combined small-amplitude/short-wavelength asymptotics, as for instance in \cite{BJNRZ}. As for the third category it seems to be restricted to systems of relatively low complexity; see however \cite{JMMP_Klein-Gordon,FRYZ} for advanced instances. As a rule of thumb, in complex non-integrable dynamics, the mathematical analysis of nonlinear wave spectral stability is usually restricted to perturbative regimes. From this point of view the present analysis stands out.

The path we follow is, for any (non-extremal)  
wave, to investigate stability in the high-frequency\footnote{We warn the reader that the term \emph{high} frequency has sometimes been loosely  
used to mean \emph{not small} frequency whereas we use it here in the strict sense of \emph{large} frequency.} regime. Studying such a regime is extremely common when proving  either local-in-time well-posedness or ill-posedness, in particular when designing a suitable paralinearization or an adapted parametrix; see for instance \cite{AM_paralin} and \cite[Chapter~7, Section~13]{Taylor-book-P2}. Let us stress however that the large-time stability issues require a much more detailed spectral description than usual local well-posedness studies. There are at least two compelling reasons explaining why high-frequency stability for waves of Hamiltonian PDEs has been much less studied.

To expound the first reason, let us first note that, when endowed with a suitable functional setting, (most of) the classical Hamiltonian dynamics are associated with linearized generators whose leading-order high-frequency part are skew-adjoint. As a consequence the possible high-frequency instability must emerge perturbatively. Yet the Hamiltonian structure imposes a strong form of rigidity on the perturbative transitions from stability to instability. They require not only multiple eigenvalues but also, as we recall below, a signature condition on a suitable quadratic form. Such a scenario is impossible for the two classes of Hamiltonian PDEs that have guided the majority of Hamiltonian studies. Indeed, for equations of Korteweg-de Vries type high-frequency eigenvalues are simple, whereas for equations of Schr\"odinger type the relevant signatures imply high-frequency stability. We refer the reader to \cite{ARS-KdV,GH_spectral} for two examples of studies where the foregoing properties are crucially used. 

Before expounding the second reason, let us explain why one could expect to find the relevant high-frequency structure near any gravity water wave (regardless of its amplitude). On one hand it follows from a, by now well-known, elementary Fourier computation that such a scenario is found in the linearization about any constant solution to the gravity water-wave system. On the other hand one may expect that the high-frequency part of the generator of the dynamics linearized about an arbitrary periodic wave could be conjugated, up to arbitrarily negative order, to a constant-coefficient operator, through a suitable combination of pseudodifferential computations identifying a high-frequency expansion in terms of tensorized operators (following the frozen-coefficient rule of thumb) and some generalization of the Floquet theory for linear ODEs that converts periodic dynamics into constant-coefficient dynamics. Our initial expectation was that the constant-coefficient operator derived in this way, though it does not coincide with any linearization about a constant state, would still exhibit the required high-frequency structure (multiplicity and signature). Turning these informal expectations into a sound analysis, precise enough to conclude, is the technical core of the present work. 

The second reason why high-frequency Hamiltonian stability studies could be impractical to carry out is that, when, as here, the background wave is analytic, one expects the sought instability to be exponentially small with some power of the frequency label. The rationale behind this expectation is that the wave profile must couple two eigenfunctions of a skew-adjoint constant-coefficient operator, thus two trigonometric monomials of distinct frequencies and the profile does so through Fourier coefficients of frequency equal to the eigenfunction frequency gap. The foregoing coefficients decay exponentially fast with respect to this gap when the wave profile is analytic. Therefore a direct spectral analysis is likely to require an exponentially precise pseudodifferential calculus\footnote{This is, in principle, possible by adopting the analytical pseudodifferential framework, in the spirit of \cite{HS_analytic-microlocal}.}, whereas standard pseudodifferential calculus provides at best algebraic precision. The key observation is that these algebraically precise approximations are nevertheless enough to construct exact two-dimensional spectral subspaces for the full linearized operator and prove that the required multiplicity/signature scenario is in force. In the final part of the argument, instead of directly resolving the expected exponentially small spectral instability splitting, we crucially exploit the Hamiltonian structure to introduce the aforementioned infinitely many \textit{sharp} instability indices and use their analyticity with respect to the wave profiles to conclude the generic spectral instability. Designing and following this Hamiltonian shortcut considerably reduces the expected technical cost, making it of practical use even in the present intrinsically complex dynamics. Somewhat surprisingly, our analysis is also sufficient to provide a detailed description of the \emph{shape} of the accompanying unstable spectrum, by performing indirect expansions, namely by obtaining expansions in terms of the instability indices themselves. Yet we do drop any hope (without much further work) to sharply characterize the \emph{sizes} of the instability indices, thus of the instability bubbles, proven here to be small beyond any algebraic order but indeed expected to be exponentially small with the frequency gap.

The final part of the argument, relying almost entirely on the Hamiltonian structure,  
shares similarities with many small-amplitude studies. Yet, in those, the derivation of a stability index is relatively straightforward, whereas the hard part of the computation is to prove that the index is not identically zero (which would make it useless otherwise). Here, the index derivation is dramatically more involved. Checking their non triviality from scratch would also be a highly nontrivial task. Yet we can deduce those by connecting our analysis to the small-amplitude literature. Explicitly, \cite{berti-highfreq} already proves that generically for any fixed frequency label of crossing a nearby instability occurs for waves of sufficiently small amplitude, the required smallness depending\footnote{Reciprocally, as a byproduct, our analysis supplements the small-amplitude analysis of \cite{berti-highfreq} by supplying 
frequency uniformity. See the discussion on page~\pageref{combined-small}.} on the frequency level.
 
Even after the highly nontrivial identification of a leading-order operator that is conjugated to a constant-coefficient operator, the final part of the argument still differs in some substantial ways from small-amplitude studies. Indeed, to carefully avoid relying on any form of inconclusive expansion, we aim at necessary and sufficient instability criteria whereas those typically rely on sufficient conditions. To achieve this goal, we notice first that, on each of the exact two-dimensional spectral subspaces, positivity of the discriminant is equivalent to instability of the associated spectrum. Then we prove two crucial local properties of those discriminants, namely
\begin{enumerate}
\item On each of the relevant intervals of Floquet exponents\footnote{Which, as we recall below, is the relevant frequency-type number locally parameterizing the spectrum.} the discriminant is nonnegative at a certain Floquet exponent near a sufficiently accurate approximate crossing.
\item On each of those Floquet intervals the discriminant is strictly concave with respect to the Floquet parameter and negative at the endpoints of the interval.
\end{enumerate}
Small-amplitude studies do contain a counterpart to the first point. But, typically, they only use as a sufficient instability index a coefficient of the Taylor expansion, with respect to the amplitude, of the value of the discriminant at the chosen Floquet exponent where nonnegativity is proved. Thus they fundamentally hinge on the fact that small-amplitude instabilities do depend algebraically---and not exponentially---on the amplitude. In turn, with the above properties in hand, for each of the sufficiently large frequency gaps we directly use as an instability index the maximal value of the discriminant on the relevant Floquet interval. Using sharp indices also facilitates an effortless deduction of their nontriviality from the small-amplitude results of \cite{berti-highfreq} without the need to match our indices with theirs, thus without proving a computational agreement with the corresponding heavy formulas.

To conclude this preamble, we stress that the uniformity of our high-frequency estimates yields not only generic instability but also the stronger\footnote{A result that was unproved even in the small-amplitude regime.} result that generic smooth Stokes waves of arbitrary amplitude exhibit, \emph{simultaneously, infinitely many} instability bubbles.

After these preliminary observations we provide a more classical form of step-by-step introduction.

\section{Introduction}

\subsection{Equations}

\subsubsection*{Free-boundary formulation}

We begin by recalling the fluid dynamical form of the equations. To do so, we introduce a piece of notation for strip-like domains with flat horizontal bottoms
\be\label{def:Omega}
\Omega_{\zeta}:=\big\{(x,z)\,;\,x\in \mR,\,-h<z<\zeta(x)\big\}
\ee
where $h>0$ is a fixed finite constant and $\zeta$ parametrizes the free surface. We study two-dimensional inviscid irrotational gravity water waves over a horizontal flat bottom and the fluid of interest is described by its time-dependent surface $\zeta$ and velocity field $(u,v)$, defined at time $t$ on the closure $\overline{\Omega_{\zeta(t,\cdot)}}$. Therefore the governing equations are given: inside the domain, by the incompressible Euler equations
\begin{subequations}\label{eqns:ww;1}
 \begin{align}
     \left\{\begin{aligned}(\p_t + u\p_x+v\p_z)u(t,\cdot)+\p_x P(t,\cdot)&=0\\
        (\p_t + u\p_x+v\p_z)v(t,\cdot) +\p_z P(t,\cdot) +g&=0\\
        (\p_x u + \p_z v)(t,\cdot)&= 0\end{aligned}\,\right. &\hspace{2cm}\text{in $\Omega_{\zeta(t,\cdot)}$,}\label{o-in}
\intertext{along with the irrotational condition}
(\p_z u - \p_x v)(t,\cdot)=0\hspace{0.11cm}& \hspace{2cm}\text{in $\Omega_{\zeta(t,\cdot)}$;}\label{curl-condition}
\intertext{on the free surface, by the pressure continuity and the kinematic condition}
P(t,\cdot,\zeta(t,\cdot))=0\,,\qquad \p_t \zeta(t,\cdot) +u(t,\cdot,\zeta(t,\cdot))\, &\p_x \zeta(t,\cdot) -v(t,\cdot,\zeta(t,\cdot))=0\label{o-sur}\,,\qquad\text{ on }\mR\,;
\intertext{
and, at the horizontal bottom, by the no penetration condition}
v(t,\cdot,-h)=0\,,\qquad\text{ on }\mR\,.\hspace{0.11cm}&\hspace{2cm}\label{o-botm}
\end{align}
\end{subequations}
In the above $g$ denotes the gravitational constant and $P$ denotes the pressure field, whereas---without loss of generality---the constant atmospheric pressure has been set to zero.

\subsubsection*{The Zakharov/Craig--Sulem formulation} \cite{Zakharov1968,CraigSulem1993}

Exactly as in \cite{JRSY-cmp}, we carry out our analysis through one of the classical reformulations expressed at the free surface, that we recall now. 

One may combine \eqref{curl-condition}-\eqref{o-botm} and the incompressible condition in \eqref{o-in} to replace $(u,v)(t,\cdot)$ defined on $\overline{\Omega_{\zeta(t,\cdot)}}$ with a function $\varphi(t,\cdot)$ on $\mR$. Then, the velocity is recovered from the unique\footnote{We would need to specify functional spaces to make this fully rigorous. We omit this standard discussion at this introductory level.} solution $\phi(t,\cdot)$ to
\begin{align*}
\Delta\phi(t,\cdot)&=0\textrm{ in }\Omega_{\zeta(t,\cdot)}\,,&\p_z\phi(t,\cdot,-h)&=0\text{ on }\mR\,,&
\phi(t,\cdot,\zeta(t,\cdot))&=\varphi(t,\cdot)\text{ on }\mR\,,&
\end{align*}
through $(u,v)(t,\cdot)=(\p_x\phi,\p_z\phi)(t,\cdot)$. By definition, $\phi$ is a velocity potential and $\varphi$ is its trace at the surface. As an intermediate step, note that the pressure continuity and the rest of \eqref{o-in} are then jointly reduced to 
\[
\big(\p_t \phi+\tfrac12((\p_x\phi)^2+(\p_z\phi)^2)\big)(\cdot,\zeta(\cdot))+g\, \zeta =B(t)\quad\text{on }\mR\,,
\]
for some spatially constant function $B$ of time.

To genuinely reformulate the rest of the system we introduce the Dirichlet--Neumann operator 
\begin{align}
G[\zeta]\vp&:=\p_z\phi(\cdot,\zeta(\cdot))-\p_x\zeta\,\p_x\phi(\cdot,\zeta(\cdot))
\,=\,(1+(\p_x\zeta)^2)\p_z\phi(\cdot,\zeta(\cdot))-\p_x\zeta\,\p_x\vp\label{DN-operator}
\end{align}
with $\phi$ solving
\begin{align*}
\Delta\phi&=0\textrm{ in }\Omega_{\zeta}\,,&\p_z\phi(\cdot,-h)&=0\text{ on }\mR\,,&
\phi(\cdot,\zeta(\cdot))&=\vp\text{ on }\mR\,.&
\end{align*}
To enhance the concrete intuition of the nature of $G[\zeta]$, we recall that $G[0_{\mR}]$ is a Fourier multiplier operator, $G[0_{\mR}]=|\p_x|\tanh(h|\p_x|)$. Then the kinematic equation is readily expressed as
\begin{align}
\p_t \zeta&=G[\zeta]\vp\,,\label{eq:kin}
\end{align}
and, after a few computations, the last dynamical equation is seen to be
\begin{align}
\p_t \vp=-\f{1}{2} (\p_x\vp)^2+\f{1}{2} \f{\big(G[\zeta]\vp+\p_x\zeta\,\p_x\vp\big)^2}{1+(\p_x\zeta)^2}-g\zeta+B(t)\,.\label{eq:ber}
\end{align}
Though one may eliminate $B$ by adding a suitable time-dependent spatially constant function to the velocity potential, it is expedient for our purposes to retain it. For periodic traveling waves, we use Galilean invariance to choose a frame in which the velocity potential $\phi$ is spatially periodic.

\subsubsection*{Nondimensionalization}

By definition, traveling waves are time-stationary solutions in a frame moving with some constant speed $c$. It is expedient to study those in their associated frame, that is, to replace $(t,x)$ with $(\tilde{t},\tilde{x}):=(t,x-tc)$ (but drop tildes). Moreover, afterwards, it is also convenient to use scalings in order to reduce the number of parameters. Here we introduce 
\be\label{changeofvarible}
(\tilde{t},\tilde{x},\tilde{\zeta},\tilde{\vp},\tilde{B}):=\left(\frac{ct}{h},\frac{x}{h},\frac{\zeta}{h},\frac{\vp}{c h},\frac{B}{c^2}\right)
\ee
(and drop tildes). As a result, the parameters $c$ and $h$ are set to unity and the gravitational constant $g$ is replaced with the dimensionless parameter
\be\label{def:gamma}
\gamma:= \frac{gh}{c^2}\,,
\ee
which is the inverse square of the Froude number. This dimensionless parameter $\gamma$ plays a fundamental role in the existence theory of Stokes waves. Consistently we study the dynamics near stationary solutions to 
\begin{align}\label{sur-mov-uni}
\p_t \zeta& =\p_x\zeta+ G[\zeta]\vp\,,& \qquad\p_t \vp&=\p_x\vp-\f{1}{2} (\p_x\vp)^2+\f{1}{2} \f{\big(G[\zeta]\vp+\p_x\zeta\,\p_x\vp\big)^2}{1+(\p_x\zeta)^2}-\gamma\zeta+B(t)\,.
\end{align}

At this stage, we are using crucially that necessarily $c\neq 0$. With the mean-free $u$-component normalization this is not an extra assumption. The situation is dramatically different when nonzero vorticity is allowed, see for instance \cite{CS-CPAM,EEW-SIMA,EW-ARMA}.

\subsection{Existence of Stokes waves}

\subsubsection*{Background}

In the present work, we call Stokes wave any member of a family of periodic traveling-wave solutions---corresponding to a time-stationary space-periodic solutions to \eqref{sur-mov-uni}---arising from a small amplitude wavetrain. As a preliminary, we recall some known results on the existence of Stokes waves.

For a long time the mathematical literature was restricted to the construction of small-amplitude periodic waves. A first proof was given by Struik \cite{Struik}, following pioneering existence proofs given in the 1920s by Nekrasov \cite{Nekrasov} and Levi-Civita \cite{Levi-Civita} for the infinite depth case. These authors used conformal mappings to reformulate the free-boundary problem as a nonlinear boundary value problem for a harmonic function---equivalent to a nonlinear integral equation---and built solutions as convergent power series in a small parameter through direct majorations. From a modern viewpoint, the small-amplitude theory can be understood as an application of local bifurcation theory---specifically of the Crandall--Rabinowitz theorem---as was later proved for instance in \cite{BM-BFins,BMV-analytic}. 

The construction of large-amplitude periodic waves is more delicate. Krasovskii \cite{Krasovskiui} first proved the existence of periodic waves of larger amplitude by replacing the underlying contraction-like fixed-point argument with a monotonicity-based fixed point, applied after establishing a bound on the inclination angle (the angle between the tangent to the surface and the horizontal). In the present work we are interested in results obtained by the approach globalizing the local bifurcation results. The first kind of those were obtained through topological arguments. Indeed Keady and Norbury \cite{Keady-Norbury} applied topological global bifurcation theory to Nekrasov's integral equation derived from the water-wave system and obtained Stokes waves arbitrarily close to the extreme wave (the wave of greatest height) thus also enlarging the range of waves from \cite{Krasovskiui}. This extreme wave was subsequently constructed by Toland \cite{Toland-PRSL,Plotnikov-Toland} in the infinite-depth case and by McLeod \cite{McLeod} in finite depth. Yet, for our purposes the topological bifurcation strategy gives insufficient control on the built family and we rely rather on the outcome of the global analytic results. Explicitly, later on, in the infinite depth case, Buffoni, Dancer and Toland \cite{BDT-subbif} 
 constructed a continuous global solution curve in the infinite-depth setting by applying Dancer's global real-analytic bifurcation theory \cite{Dancer} to a reformulation of the stationary equations due to Babenko \cite{Babenko}.
By design the real-analytic bifurcation framework produces a solution curve that admits a locally analytic reparametrization near each point. Both approaches have been extended to construct large-amplitude periodic waves in more general settings, for instance including rotational effects \cite{CSV-acta,Kozlov-Lokharu,Erik-Weber}.

\subsubsection*{Result}

For our purposes, we specialize  \cite{CSV-acta} to the zero-vorticity case and prove a few additional properties for the bifurcating waves. In doing so we benefit from the fact that there are no interior stagnation points nor critical layers in irrotational flows \cite{AT81,Varvaruca06}. 

To state the corresponding results, we introduce notation for periodic H\"older spaces. For any integer $k\geq 0$ and any $\alpha\in(0,1),$ we denote by $C_{T}^{k,\alpha}(\mR)$ the space of $C^k$ $T$-periodic functions on $\mR$ whose $k^{\rm th}$ derivative is H\"older continuous with exponent $\alpha$. We further denote by $C_{T,e}^{k,\alpha}$ and $C_{T,o}^{k,\alpha}$ the subspaces of $C_{T}^{k,\alpha}$ consisting of even and odd functions, respectively. Moreover we denote by $C_{T,e,{\rm conf}}^{k,\alpha}$ the subset of $\zeta\in C_{T,e}^{k,\alpha}$ such that there exists a $C^{1,\alpha}$ conformal map $(U_1,U_2)$ from $\Omega_{0_{\mR}}$ to $\Omega_{\zeta}$ such that $(\ux,\uz)\mapsto (U_1(\ux,\uz)-\ux,U_2(\ux,\uz))$ is $(T,0)$-periodic. This conformal condition encodes that all waves along the global bifurcation curve have the same conformal mean depth as the constant flow, namely $1$ in our dimensionless setting; see Appendix~\ref{appendix-existence} for further discussions.

\begin{theorem}[Constantin, Strauss, and V\u arv\u aruc\u a \cite{CSV-acta}]\label{thm-existence}
Fix a spatial wavenumber $\kappa>0$ and set 
\begin{align*}
T(\kappa)&:= \f{2\pi}{\kappa}\,,&  
\gamma_0(\kappa)&:=\dfrac{\kappa}{\tanh\kappa}\,,
\end{align*}
and  $\mathcal{Z}_T:=\mR\times C_{T,e,{\rm conf}}^{2,\alpha}(\mR)\times C_{T,o}^{2,\alpha}(\mR)$. There exists a continuous curve $\mathcal{K}$
\be\label{def:waveset}
\mR\to \mathcal{Z}_{T(\kappa)}\,,\qquad
s\mapsto (\gamma(\kappa,s), \zeta_{\kappa,s}(\cdot),\vp_{\kappa,s}(\cdot)) 
\ee
of steady solutions to \eqref{sur-mov-uni}, i.e., for each $s\in\mR$, the pair $(\zeta_{\kappa,s},\vp_{\kappa,s})(\cdot)$ solves System \eqref{sur-mov-uni} with $\gamma=\gamma(\kappa,s)$ and the associated Bernoulli constant $B=B(\kappa,s)$, satisfying the following properties.
\begin{itemize}[label=\upshape{(\roman*)}, leftmargin=2em,itemsep=2pt]
\item[\upshape{(i)}] The curve starts from the trivial flow: $\gamma(\kappa,0)=\gamma_0(\kappa)$, $\zeta_{\kappa,0}(\cdot)\equiv0$, $\vp_{\kappa,0}(\cdot)\equiv 0.$  \hfill \textup{(initialization)}
\item[\upshape{(ii)}] As $s\to0$, in the $C_{T(\kappa)}^{k,\alpha}$ topology \hfill \textup{(bifurcation expansion)}
\begin{align*}
\zeta_{\kappa,s}(x)&= s\,\sinh(\kappa)\cos(\kappa x) + \cO(s^2),&\varphi_{\kappa,s}(x)&= s\,\cosh(\kappa)\sin(\kappa x) + \cO(s^2),&\gamma(\kappa,s)&= \gamma_0(\kappa) + \cO(s^2),
\end{align*}

\item[\upshape{(iii)}] 
It holds that $1+2B(\kappa,s)-2\gamma(\kappa,s)\,\zeta_{\kappa,s}(x)>0$ for any $s, x\in\mR$.  \hfill  \textup{(absence of stagnation)}

\item[\upshape{(iv)}]
Near each of its points, the  
curve $\mathcal{K}$ admits a  
real-analytic reparametrization. \hfill  \textup{(real-analyticity)}

\item[\upshape{(v)}] 
It holds that\hfill \textup{(global dichotomy)}
\be\label{limitingdichotomy}
  \lim_{|s|\rightarrow+\infty}  \min \bigg\{ \f{1}{1+\|(\gamma(\kappa,s),\zeta_{\kappa,s},\vp_{\kappa,s})\|_{\mathcal{Z}_{T(\kappa)}}},\,\min_{x\in\mR} \big(1+2B(\kappa,s)-2\gamma(\kappa,s)\,\zeta_{\kappa,s}(x)\big)\bigg\}=0.
\ee
\end{itemize}
The curve $\mathcal{K}$ of solutions to \eqref{sur-mov-uni} with the properties (i)--(v) 
is unique up to reparametrization.
\end{theorem}

Let us make explicit that here and, throughout, the local real-analytic reparametrization property means that, near any $s_0$, there exists a local homeomorphism $\tau \mapsto S_{\kappa,s_0}(\tau)$ from a neighborhood of $0$ to a neighborhood of $s_0$ such that as a function of $\tau$ the objects of interest are real-analytic. The basic observation is that the set of roots of a nonzero function possessing local real-analytic reparametrization is discrete. 

Theorem~\ref{thm-existence} asserts that in $\mathcal{Z}_{T(\kappa)}$ a continuous and locally analytic solution curve of \eqref{sur-mov-uni} bifurcates from the trivial flow $(\gamma_0,0,0)$. This curve contains the unique branch of small-amplitude waves and extends to waves far from the bifurcation point. As $|s|\to\infty$, either the wave becomes unbounded in $\mathcal{Z}_{T(\kappa)}$ or a stagnation point appears on the free surface.

Theorem~\ref{thm-existence} corresponds to \cite[Theorem 5]{CSV-acta}, adapted to our formulation and specialized to the zero-vorticity case. In the original, more general, theorem, the surface parametrization may leave the graph-parametrization regime and two global alternatives appear: either \eqref{limitingdichotomy} holds, or the solution curve is closed (hence periodic in $s$). However the restriction to irrotational flows ensures the graph property \cite{Varvaruca_properties} and, combined with the nodal analysis in \cite{CSV-acta}, especially \cite[Theorem 13]{CSV-acta}, also excludes the closed‑curve alternative. In the more general case, even when the vorticity is constant, knowing how the family terminates is still the object of intensive research; see for instance \cite{CH-numerical-proof}.

The following proposition gathers a few further properties of the Stokes family---whose existence is provided by Theorem~\ref{thm-existence}---that are used in our stability analysis. 

\begin{proposition}\label{prop:additional-properties}
For the curve of Stokes waves given by Theorem~\ref{thm-existence}, denote the corresponding traces of the vertical and horizontal velocities on the free surface by
\be\label{def-UV}
V_{\kappa,s}:=
\f{G[\zeta_{\kappa,s}]\vp_{\kappa,s}+\p_x\zeta_{\kappa,s}\,\p_x\vp_{\kappa,s}}{1+|\p_x\zeta_{\kappa,s}|^2}, \quad \qquad U_{\kappa,s}:=
\p_x \vp_{\kappa,s}-V_{\kappa,s}\,\p_x\zeta_{\kappa,s}\,
\ee
which are respectively odd and even functions.
\begin{itemize}[label=\upshape{(\roman*)}, leftmargin=2em,itemsep=2pt]
\item[\upshape{(i)}] It holds that $1-U_{\kappa,s}(x)>0$ and $\gamma(\kappa,s)-(1-U_{\kappa,s}(x)) V_{\kappa,s}'(x)>0$ for any $s, x\in\mR$ and $\kappa>0$. 
\item[\upshape{(ii)}] 
For any $\kappa\in(0,\infty)$, the map
\[
\mR\to \mR\times C_{2\pi,e}^{\infty}(\mR)\times C_{2\pi,o}^{\infty}(\mR)
\,,\qquad
s\mapsto \left(\gamma(\kappa,s), \zeta_{\kappa,s}\left(\frac{\cdot}{\kappa}\right),\vp_{\kappa,s}\left(\frac{\cdot}{\kappa}\right)\right)
\]
is well-defined and continuous. Moreover, the parametrizations in Theorem~\ref{thm-existence} may be chosen so that, on any rectangle $\Omega_*:=[\kappa_*,\kappa^*]\times[-s_*,s_*]$ with $0<\kappa_*<\kappa^*$ and $s_*>0$, the families of coefficients $\ud_{\kappa,s}(\frac{\cdot}{\kappa})$, $\uw_{\kappa,s}(\frac{\cdot}{\kappa})$ defined through \eqref{def-uduw}, and their reciprocals, are bounded in $C^\infty_{2\pi}(\mR)$.
\item[\upshape{(iii)}] For any $\kappa\in (0,\infty)$, the local real-analytic reparametrizations $\tau\mapsto s_\kappa(\tau)$ of item (iv) of Theorem~\ref{thm-existence} also provide local joint real-analyticity for
\[
(\tau,x)\mapsto \left(\gamma(\kappa,s_\kappa(\tau)), \zeta_{\kappa,s_\kappa(\tau)}\left(\frac{x}{\kappa}\right),\vp_{\kappa,s_\kappa(\tau)}\left(\frac{x}{\kappa}\right)\right)\,.
\]
\end{itemize}
\end{proposition}

Explicit proofs of those extra properties are given in Appendix~\ref{appendix-existence} but let us mention that they arise merely as corollaries to Theorem~\ref{thm-existence}. Indeed, the condition on $1-U_{\kappa,s}$ follows readily from the absence of stagnation point---item (iii) of Theorem~\ref{thm-existence}---whereas the condition on $\gamma(\kappa,s)-(1-U_{\kappa,s}) V_{\kappa,s}'$ may be recognized as the Taylor sign condition (that holds for any smooth solution). Finally, the joint analyticity stems essentially from spatial analyticity proved in \cite{CE-analyticity}, and the classical Siciak theorem \cite{Siciak} about joint real analyticity.

The possibility and necessity to perform a change of variables so as to maintain analyticity in $s$ and the (at least apparent) impossibility to maintain analyticity in $(\kappa,s)$ reflect that secondary branching points may arise along the Stokes family and that the Newton-Puiseux Theorem dealing with zeros of analytic multivariate functions near bifurcation points is available in two variables but not (in the same form) in higher dimensions. Incidentally we point out that the latter is also responsible for the discrepancy between the dynamics about 1D periodic waves (as we study here in the Zakharov/Craig--Sulem formulation) and the dynamics about multiD periodic waves, with respect to both spectral regularity and the associated dispersive properties; see \cite{MR} for related detailed discussion and analysis.

\subsection{Our main result} 

We now linearize System \eqref{sur-mov-uni} about a periodic wave $(\zeta_{\kappa,s}, \vp_{\kappa,s})$ given by Theorem~\ref{thm-existence} with $\gamma=\gamma(\kappa,s)$ and $B=B(\kappa,s)$ held fixed. Implicitly using Lannes' shape derivative of the Dirichlet--Neumann operator with respect to the surface (see \cite[Theorem 3.2.1]{Lannes}), we obtain for $(\zeta,\vp)$, the surface elevation and the surface velocity potential perturbations, the linearized system
\begin{align*}
\left\{ \begin{array}{l}
     \displaystyle  \p_t \zeta= \p_x\big((1-U_{\kappa,s}) \zeta\big)+ G[\zeta_{\kappa,s}](\vp-V_{\kappa,s}\zeta),   \\ [5pt]
     \p_t \vp =(1-U_{\kappa,s})\p_x\vp+V_{\kappa,s}\,G[\zeta_{\kappa,s}](\vp-V_{\kappa,s}\zeta)-(\gamma+V_{\kappa,s}\,U_{\kappa,s}')\zeta\, ,
\end{array}\right.   
\end{align*}
where $(U_{\kappa,s},V_{\kappa,s})$ is as in \eqref{def-UV}. 

As is by now classical, and already used in \cite{JRSY-cmp}, to better highlight the structure of the linearized equations, it is convenient to parallel the local well-posedness analysis and introduce Alinhac's good unknowns \cite{Alinhac,AM_paralin} 
\begin{align*}
W_1&:=\zeta\,,&  
W_2&:=\vp-V_{\kappa,s}\zeta\,,&
\end{align*}
which yields the alternative form
\be\label{def-L}
\p_t W=
\fL_{\kappa,s} W, \qquad \qquad \fL_{\kappa,s}:= \left( \begin{array}{cc}
   \p_x\big((1-U_{\kappa,s})\cdot\big)  &  G[\zeta_{\kappa,s}]   \\[5pt]
 -  \gamma+(1-U_{\kappa,s})V_{\kappa,s}'& (1-U_{\kappa,s})\p_x
\end{array}\right).
\ee

Before describing its spectrum we need to give for $\fL_{\kappa,s}$ a more functional analytic definition. Explicitly we consider $\fL_{\kappa,s}$ acting on $L^2(\mR)\times H^{\frac12}(\mR)$  
with maximal domain
\[
D_{\kappa,s}\,=\,\left\{\,W\in L^2(\mR)\times H^{\frac12}(\mR) \,;\,\fL_{\kappa,s} W\in L^2(\mR)\times H^{\frac12}(\mR) 
\,\right\}\,.
\]
Note that the choice is consistent with the well-known linear local well-posedness, as contained in the linear part of the analysis in \cite[Chapter~4]{Lannes}, so that the spectral instability we prove is not an ill-posedness (due to a bad functional choice) in disguise. Let us stress however that since the waves we consider are noncharacteristic (as follows from the absence of stagnation point) any reasonable functional choice would lead to the same spectrum; in contrast we refer to \cite{JNRYZ,DR2,GR} for some detailed analysis on the spectral impact of characteristic points.

In brief, the main result of the present paper is as follows.

\begin{theorem}\label{thm-main} 
Let $s_*>0$ and $0<\kappa_*<\kappa^*$. Set $\Omega_*:=[\kappa_*,\kappa^*]\times[-s_*,s_*]$. There exists a finite set $\mB_{0,*}\subset [\kappa_*,\kappa^*]$ and for each $\kappa\notin \mB_{0,*}$ there exists a finite set $\mB_{*,\kappa}\subset [-s_*,s_*]$ such that with
\[
\mU_*:=(\mB_{0,*}\times[-s_*,s_*])\cup\bigcup_{\kappa\notin\mB_{0,*}}(\{\kappa\}\times \mB_{*,\kappa})
\] 
for any $(\kappa,s)\in \Omega_*\setminus\mU_*$, the spectrum of the linearized operator $\fL_{\kappa,s}$ satisfies
\begin{align*}
    \sigma(\fL_{\kappa,s})\cap \{\,z\in \mathbb{C}\,;\,\Re z >0\,\}\neq \varnothing\,.
\end{align*}
\end{theorem}

Actually we expect that one could set $\mU_*:=[\kappa_*,\kappa^*]\times \{0\}$ and that each $\mB_{*,\kappa}$ is reduced to $\{0\}$ because it is defined as the intersection of infinitely many finite sets that we think of as independent on $ [-s_*,s_*] \setminus \{0\}$. Yet our analysis is far from giving this. In Theorem~\ref{thm-shape} we supplement Theorem~\ref{thm-main} with a description of the shape of the high-frequency spectrum. A rough consequence of Theorem~\ref{thm-shape} is that if in Theorem~\ref{thm-main} one replaces the finite sets $\mB_{0,*}$ and  $(\mB_{*,\kappa})_{\kappa\notin\mB_{0,*}}$ with countable\footnote{\begin{samepage}With notation from Theorem~\ref{thm-shape}, these new $\tilde{\mB}_{0,*}$ and $\tilde{\mB}_{*,\kappa}$ are respectively
\begin{align*}
\bigcup_{\ell\in\mN\,,\ \ell\geq \ell_*}\mF_\ell&&\textrm{ and}&&
\bigcup_{\ell\in\mN\,,\ \ell\geq \ell_*}\mI_\ell(\kappa,\cdot)^{-1}(\{0\})\,,
\end{align*}
whereas the original $\mB_{0,*}$ and $\mB_{*,\kappa}$ are respectively
\begin{align*}
\bigcap_{\ell\in\mN\,,\ \ell\geq \ell_*}\mF_\ell&&\textrm{ and}&&
\bigcap_{\ell\in\mN\,,\ \ell\geq \ell_*}\mI_\ell(\kappa,\cdot)^{-1}(\{0\})\,.
\end{align*}\end{samepage}}---but a~priori infinite---sets $\tilde{\mB}_{0,*}$ and $(\tilde{\mB}_{*,\kappa})_{\kappa\notin\tilde{\mB}_{0,*}}$ then in the high-frequency regime all possible instabilities are simultaneously present. Those larger exceptional sets are not expected to be trivial since they are defined as the union of countably many finite sets.

To prepare the statement of Theorem~\ref{thm-shape}, we find it convenient to first provide one more piece of technical information. Since $\fL_{\kappa,s}$ is a periodic-coefficient operator, its spectrum is more conveniently analyzed through the spectra of its Bloch symbols, associated with the Floquet-Bloch transform. This is completely parallel to the way the spectrum of a constant-coefficient operator may be analyzed through the spectra of its Fourier symbols, associated with the Fourier transform. Explicitly there holds\footnote{The dependence of the operator $\fL_{\kappa,s,\xi}$ on $\xi$ is not $\kappa\mZ$-periodic but the dependence of its spectrum is.} 
\[
\sigma(\fL_{\kappa,s})\,=\,\bigcup_{\xi\in\mR/\kappa\mZ}
\sigma(\fL_{\kappa,s,\xi}) 
\]
with $\fL_{\kappa,s,\xi}$ acting on $L^2(\mR/T\mZ)\times H^{\frac12}(\mR/T\mZ)$ through
\[
\fL_{\kappa,s,\xi} W:=\e^{-\i\xi\,\cdot}\,\fL_{\kappa,s}(\e^{\i\xi\,\cdot}\,W)
\]
where here only $\fL_{\kappa,s}$ is interpreted in an algebraic rather than functional-analytic sense. Note that the spectrum of each Bloch symbol $\fL_{\kappa,s,\xi}$ is discrete, made of eigenvalues of finite multiplicity, depending continuously on the Floquet parameter $\xi$. Correspondingly the spectrum of $\fL_{\kappa,s}$ is locally described as a union of finitely many curves parametrized by the Floquet parameter $\xi$.

In the following theorem, implicitly we label instability zones by the frequency gap of the underlying constant-coefficient operator. Note also that it is sufficient to describe what happens for large \emph{positive} imaginary eigenvalues of Bloch symbols since, by real symmetry, $\overline{\sigma(\fL_{\kappa,s,\xi})}=\sigma(\fL_{\kappa,s,-\xi})$.

\begin{figure}[htbp]
\begin{center}
\includegraphics[scale=0.4]{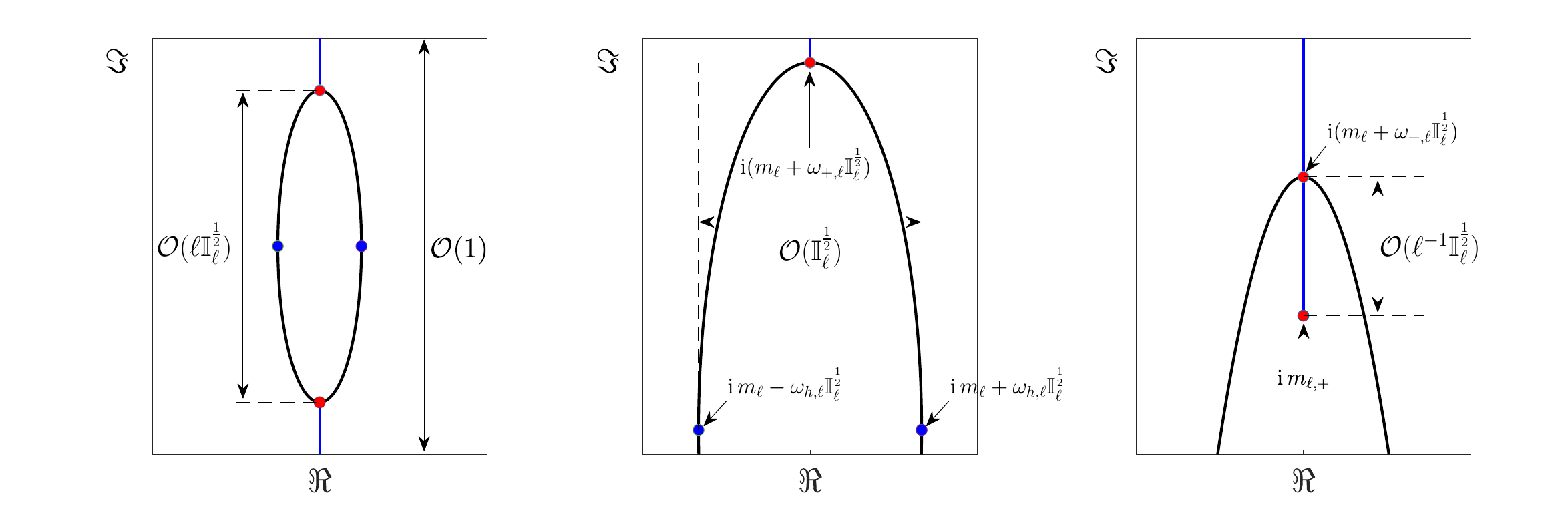}
\caption{{\bf Cartoon of the shape of the high-frequency instability bubbles.} Finer scales from left to right.}
\label{fig:cartoon}
\end{center}
\end{figure}

\begin{theorem}\label{thm-shape}
Let $s_*>0$ and $0<\kappa_*<\kappa^*$. Set $\Omega_*:=[\kappa_*,\kappa^*]\times[-s_*,s_*]$. There exist
\begin{itemize}
\item positive $\ell_*$, $\sigma_*$ and $\delta_*$;
\item for any $\ell\in\mN$ satisfying $\ell\geq \ell_*$, a finite set $\mF_\ell\subset [\kappa_*,\kappa^*]$ and a  function $\mI_\ell:\,\Omega_*\to[0,\infty)$ continuous in $s$ at fixed $\kappa$, such that for any $\kappa\in [\kappa_*,\kappa^*]$, $\mI_\ell(\kappa,\cdot)$ is real-analytic up to local reparametrization, not constantly zero if $\kappa\notin \mF_\ell$, and such that for any $N\in\mN$, uniformly in $(\kappa,s)\in \Omega_*$
\[
\mI_\ell(\kappa,s)\stackrel{\ell\to\infty}{=}\cO(\ell^{-N})\,;
\]
\item positive-valued functions on $\Omega_*$, $\omega_{\rm hor}$, $\omega_{\rm ver}$ and $m$, and for any $\ell\in\mN$, $\ell\geq \ell_*$, positive-valued functions on $\Omega_*,$ $\omega_{{\rm h},\ell}$, $\omega_{+,\ell}$, $\omega_{-,\ell}$ and $m_\ell$ 
such that, uniformly in $(\kappa,s)\in \Omega_*$
\begin{align*}
\omega_{{\rm h},\ell}(\kappa,s)&=\omega_{\rm hor}(\kappa,s)=\f12\,,&
\omega_{+,\ell}(\kappa,s)&\stackrel{\ell\to\infty}{=}\omega_{\rm ver}(\kappa,s)\,\ell+\cO(1)\,,&\\
m_\ell(\kappa,s)&\stackrel{\ell\to\infty}{=}m(\kappa,s)\,\ell^2+\cO(1)\,,&
\omega_{-,\ell}(\kappa,s)&\stackrel{\ell\to\infty}{=}\omega_{\rm ver}(\kappa,s)\,\ell+\cO(1)\,;&
\end{align*}
\end{itemize}
so that for any $(\kappa,s)\in \Omega_*$, there holds
\[
\sigma(\fL_{\kappa,s})\cap \{\,z\in \mC\,;\,\Im z \geq \sigma_*\,\}\setminus \bigcup_{\ell\in\mN\,,\ \ell\geq \ell_*} B_{\delta_*}(\i m_\ell(\kappa,s))
\,=\,\i[\sigma_*,\infty)\setminus \bigcup_{\ell\in\mN\,,\ \ell\geq \ell_*} B_{\delta_*}(\i m_\ell(\kappa,s))\,,
\] 
and for any $\ell\in\mN$, $\ell\geq \ell_*$, 
\begin{enumerate}
\item if $\mI_\ell(\kappa,s)=0$, then 
\[
\sigma(\fL_{\kappa,s})\cap B_{\delta_*}(\i m_\ell(\kappa,s))
\,=\,\i(m_\ell(\kappa,s)-\delta_*,m_\ell(\kappa,s)+\delta_*)\,,
\] 
\item if $\mI_\ell(\kappa,s)\neq0$, then $\sigma(\fL_{\kappa,s})\cap B_{\delta_*}(\i m_\ell(\kappa,s))$ is the union of two imaginary-axis intervals 
\begin{align*}
\i(m_\ell(\kappa,s)-\delta_*, m_{\ell,-}(\kappa,s)]&\quad\textrm{ for some }m_{\ell,-}(\kappa,s)\in ((m_\ell-\omega_{-,\ell}\mI_\ell^{\frac12})(\kappa,s),m_\ell(\kappa,s))\\
\i[m_{\ell,+}(\kappa,s),m_\ell(\kappa,s)+\delta_*)&\quad\textrm{ for some }m_{\ell,+}(\kappa,s)\in (m_\ell(\kappa,s),(m_\ell+\omega_{+,\ell}\mI_\ell^{\frac12})(\kappa,s))
\end{align*}
and an ellipse-like simple closed curve, symmetric with respect to the imaginary axis, with extremal horizontal points $(\i m_\ell\pm\omega_{{\rm h},\ell}\mI_\ell^{\frac12})(\kappa,s)$ and extremal vertical points $(\i m_\ell\pm\i\omega_{\pm,\ell}\mI_\ell^{\frac12})(\kappa,s)$ as in Figure~\ref{fig:cartoon}.
\end{enumerate}
In particular for any $(\kappa,s)\in \Omega_*\setminus \bigcap_{\substack{\ell\in\mN\,,\\\ell\geq \ell_*}} \mI_\ell^{-1}(\{0\})$ the corresponding wave is spectrally unstable. Moreover for any $(\kappa,s)\in \Omega_*$ such that $I_{\kappa,s}:=\{\ell\in\mN;\,\ell\geq\ell_*,\mI_\ell(\kappa,s)\neq0\}$ is infinite, then in the limit $\ell\to\infty$ with $\ell\in I_{\kappa,s}$, 
\begin{align*}
m_{\ell,\pm}(\kappa,s)&\stackrel{\ell\to\infty}{=}
(m_\ell\pm\omega_{\pm,\ell}\mI_\ell^{\frac12})(\kappa,s)+\cO\left(\frac{\mI_\ell(\kappa,s)^{\frac12}}{\ell}\right)\,,&
\end{align*} 
the range of Floquet exponents parametrizing the unstable part of $\sigma(\fL_{\kappa,s})\cap B_{\delta_*}(\i m_\ell(\kappa,s))$ has length $\cO(\ell\,\mI_\ell(\kappa,s)^{\frac12})$ 
and the scaled spectrum in $B_{\delta_*}(\i m_\ell(\kappa,s))$ 
\[
\left\{\,\frac{\Re(\lambda)}{(\omega_{\rm hor}\mI_\ell^{\frac12})(\kappa,s)}+\i\,\frac{\Im(\lambda)-m_\ell(\kappa,s)}{\ell\,(\omega_{\rm ver}\mI_\ell^{\frac12})(\kappa,s)}\,;\,
\lambda\in \sigma(\fL_{\kappa,s})\cap B_{\delta_*}(\i m_\ell(\kappa,s))\,\right\}
\]
converges\footnote{In the sense that convergence holds for the local Hausdorff topology. After compactification, this agrees with the convergence in Hausdorff distance in the Riemann sphere $\mCP^1$.} to 
\[
\i (-\infty,-1]\cup \i [1,\infty)\cup \left\{\,\lambda\in\mC\,;\,|\lambda|=1\,\right\}\,.
\]
\end{theorem}

Note that the dependence on $s_*$, $\kappa_*$ and $\kappa^*$ is essentially only in how large the frequency must be taken, that is, in how large $\ell_*$ and $\sigma_*$ are.

The functions $\mI_\ell$ are precisely the high-frequency indices repeatedly aforementioned. We expect (but do not prove) that $\mI_\ell(\kappa,s)\stackrel{\ell\to\infty}{=}\cO(\e^{-\theta_*\ell})$, for some $\theta_*>0$.

In order to place our results in the existing literature, we review now previous studies on the spectrum of the linearization about gravity Stokes waves.

\subsection{Literature on spectral instability of Stokes waves}

\subsubsection*{Small-amplitude modulational instability}

Due to their practical relevance, many of the mathematically rigorous results on Stokes waves stability were preceded and motivated by physically informed formal computations and, more recently, by numerical computations. A first instance of this phenomenon is provided by the studies of the spectrum of $\fL_{\kappa,s,\xi}$ near the origin when $0<|\xi|\ll 1$ (the so-called \emph{side-band} regime). Whitham developed an implicit formal description of the corresponding dynamics in terms of space-time modulation of wave parameters and formally derived some stability consequences in the small-amplitude regime \cite{Whitham-WW}, \cite[Chapter~13]{Whitham-book}. Since then, this spectral regime---small eigenvalue/small Floquet---has been customarily referred to as the modulational regime; see also \cite{ZO_beginning} for a historical account of related early contributions and for instance \cite{BHJ,BNR,BMR,AR} for related mathematical instances. Simultaneously, Benjamin and Feir \cite{benjamin1967disintegration} developed a direct formal approach to the small-amplitude modulational regime; the associated instability is now commonly referred to as the Benjamin--Feir instability. Let us stress that focusing directly on the latter enables one to use a different kind of formal derivation of reduced dynamics, through amplitude equations. See for instance \cite{Zakharov1968} for the derivation of a nonlinear Schr\"odinger equation in the infinite depth case and \cite[Part IV]{Schneider-Uecker} for a broader mathematical introduction. Incidentally we point out that the formal computations of \cite{Zakharov1968} were upgraded into a nonlinear instability result by Chen and Su \cite{Chen-Su}.

Motivated by \cite{Whitham-WW,benjamin1967disintegration}, the first mathematically rigorous foundation was laid by Bridges and Mielke \cite{BM-BFins}, who proved the Benjamin-Feir claims. Namely, there exists a threshold\footnote{Recall that we have scaled variables to enforce the reference height to be $1$.} $\kappa_*$ (defined by an explicit analytic equation and approximately equal to $1.36$) such that small-amplitude waves exhibit modulational instability when $\kappa>\kappa_*$ and do not when $\kappa<\kappa_*$. Moreover the corresponding instability growth rate scales as the square of the amplitude (which is maximal). The critical case $\kappa=\kappa_*$ was also settled in \cite{BMV-cmp}. The corresponding infinite-depth analysis was carried out only recently by Nguyen and Strauss \cite{Nguyen-Strauss}. 

Incidentally note that the comparison \cite{BM-BFins} /\cite{Nguyen-Strauss} shows an instance where the infinite-depth case presents stronger mathematical challenges than the finite-depth case. Yet this does not seem to be a general rule. Typically there is a balance between the fact that the functional framework of the infinite-depth case tends to be trickier to set and the fact that the finite-depth case is algebraically more involved and retains more parameters.

\subsubsection*{Small-amplitude non-modulational instability}

Even for small-amplitude waves the modulational studies left open the full spectral stability question when $\kappa<\kappa_*$. Various numerical studies, including \cite{McLean;infinite1,McLean;finite-depth,Nicholls}, have filled this gap but not until the work of Deconinck and Oliveras \cite{DO}---that uses an adaptation of the formulation in \cite{AFM_formulation} to produce global simulations of the spectrum---did one of those trigger a corresponding mathematically rigorous analysis. On those various numerical investigations let us refer to the introduction and references in \cite{DO}. The numerical outcome was the expectation that all Stokes waves of sufficiently small amplitude are unstable, with growth rate scaling as the square of the amplitude. \cite{DO} was later completed in \cite{CDT-highfreq} by more thorough numerics and careful formal asymptotics following \cite{McKS,DT_high}.

Whereas the modulational instability arises from the eigenvalue $0$ of $\fL_{\kappa,0,0}$ which has multiplicity four, the other instabilities stem from double nonzero eigenvalues. There are  infinitely many of them and whereas the modulational instability relies on a sign condition on an instability index, the other ones depend on the non vanishing of an index. The only such crossing that could yield a maximal growth instability was analyzed in \cite{Hur-Yang-ARMA} by Hur and the third author of the present paper. The outcome is that indeed except for a discrete set of wavenumbers $\kappa$ small-amplitude waves are subject to such maximal-growth instability. Numerics suggest that the exceptional discrete set is reduced to a singleton included in the interval $(\kappa_*,\infty)$. Yet a proof of the foregoing is still missing. See \cite{BMV_EMS} for the related infinite-depth case. 
  
\subsubsection*{Fine descriptions of the small-amplitude spectra}

The aforementioned refined numerics have also motivated a series of works proving some of the conjectured detailed geometric descriptions of the spectra. Notably both in deep water \cite{BMV-deep} and finite depth \cite{BMV-ARMA}---when modulational instability does occur---, Berti, Maspero, and Ventura proved that the Benjamin--Feir instability does appear as a figure‑$8$ centered at the origin. Moreover Berti, Corsi, Maspero, and Ventura \cite{berti-highfreq} not only prove that near each of the nonzero double crossings, except possibly for a discrete set of wavenumbers, waves of sufficiently small amplitude (with both the discrete set and the smallness constraint depending on the crossing) exhibit a spectral instability but they also prove that the corresponding unstable spectrum emerges in an elliptic-like shape centered on the imaginary axis with the nearby connected stable spectrum (lying on the imaginary axis) leaving a hole inside the ellipse (exactly as in item (ii) of Theorem~\ref{thm-shape}).

Combining\label{combined-small} Theorem~\ref{thm-shape} with the analyses of \cite{BMV-ARMA,berti-highfreq} provides a detailed description of $\sigma(\fL_{\kappa,s})$ when $s$ is sufficiently small, except for a discrete set of $\kappa$. Indeed, on the one hand, for any $0<\kappa_*<\kappa^*$ and, say, $s_*=1$, Theorem~\ref{thm-shape} yields a positive $\sigma_*$ and a description of $\sigma(\fL_{\kappa,s})\cap \{\,z\,;\,|\Im(z)|\geq \sigma_*\,\}$ when $\kappa\in [\kappa_*,\kappa^*]$ and $|s|\leq s_*$. On the other hand, from \cite{BMV-ARMA,berti-highfreq} one deduces, for the above choice of $\kappa_*$ and $\kappa^*$ and for any $\sigma_0>0$, the existence of a finite set $F_0$ and a description of $\sigma(\fL_{\kappa,s})\cap \{\,z\,;\,|\Im(z)|\leq \sigma_0\,\}$ when $\kappa\in [\kappa_*,\kappa^*]\setminus F_0$ and $|s|$ is sufficiently small  (depending on $\kappa$). Taking $\sigma_0\geq\sigma_*$ and recalling the generic nonvanishing of the high-frequency indices, we thus obtain, for any $\kappa\in[\kappa_*,\kappa^*]\setminus(F_0\cup\tilde{\mB}_{0,*})$ and any sufficiently small nonzero $s\notin\tilde{\mB}_{*,\kappa}$\footnote{For the definitions
of $\tilde{\mB}_{0,*}$ and $\tilde{\mB}_{*,\kappa}$,
see the footnote following Theorem~\ref{thm-main}.}, the final claim of the abstract.

In the small-amplitude regime the elliptic-like instabilities start with the minimal frequency-gap instability $\ell_0=2$. Though we do not delve into it here, the constructions of indices as in Theorem~\ref{thm-shape} may be extended to cover the foregoing crossings in the small-amplitude regime. In order to bridge the discrepancy in presentation, let us temporarily consider the corresponding $\mI_\ell$, $\ell\geq 2$. Let us also stress that instead of nonnegative indices, one may consider complex-valued indices $I_\ell$ such that $|I_\ell|^2$ plays a role similar to $\mI_\ell$. The frequency-gap argument mentioned in the foreword applies even more directly to the small-amplitude regime. Combined with the observation from the small-amplitude existence results (following Lyapunov-Schmidt approaches) that in wave profile expansions the $k$th frequency only appears at order $s^k$, one deduces that, at fixed $\ell$, $I_\ell(\kappa,s)\stackrel{s\to0}{=}\cO(|s|^\ell)$ and $\mI_\ell(\kappa,s)\stackrel{s\to0}{=}\cO(s^{2\ell})$. For elliptic-like instabilities \cite{Hur-Yang-ARMA,berti-highfreq} the instability indices in small-amplitude studies are directly analogous to $\p_s^\ell I_\ell(\kappa,0)$ or $\p_s^{2\ell} \mI_\ell(\kappa,0)$. To conclude comparisons of shape results, note that, consistently 
\begin{itemize}
\item when $\ell$ is fixed and $s\to 0$, the size of the $\ell$-instability is proved to be $\cO(|s|^\ell)$, whereas when $s$ is fixed and $\ell\to\infty$, it is proved to be beyond any algebraic order in $\ell$ (and expected to be exponentially small);
\item when $\ell$ is fixed and $s\to 0$, ellipses scale identically in horizontal and vertical directions, whereas when $s$ is fixed and $\ell\to\infty$, they become vertically elongated.
\end{itemize}

\subsubsection*{Transverse instability of small-amplitude waves}

Note that in the present paper and in the analytic references aforementioned the studied dynamics is 2D in the hydrodynamic formulation / 1D in the Zakharov/Craig--Sulem formulation. Since the waves we study have the corresponding symmetry, that is, they are constant in one of the horizontal directions, this makes perfect sense provided one restricts to perturbations that exhibit the same symmetry. Though it is not completely obvious (but intuitive enough), proving a spectral instability under extra restrictions on perturbations provides a stronger result than a spectral instability under general 3D perturbations.

Nevertheless, motivated by the small gap left by the concatenation of \cite{BM-BFins} and \cite{Hur-Yang-ARMA}, jointly with Jiao we proved in \cite{JRSY-cmp} that under general 3D perturbations \emph{all} small-amplitude waves exhibit a spectral instability of maximal growth rate. The proof proceeds by showing that in the 3D zero amplitude spectrum there are curves of double eigenvalues passing through the $0$ eigenvalue of multiplicity four of $\fL_{\kappa,0,0}$ and that all small-amplitude waves exhibit elliptic-type instabilities near these curves.

Some small-amplitude waves are spectrally stable when perturbations are restricted to be both 2D and co-periodic. Correspondingly one may wonder whether this spectral stability persists in 3D when perturbations are restricted to be co-periodic in the direction of propagation. Creedon, Nguyen, and Strauss \cite{CNS-deep,CNS-finite} answered negatively in both the infinite depth and the finite-depth except possibly for a discrete set of wavenumbers. The associated growth scales as the cube of the wave amplitude.

On 3D numerical spectral studies, we simply refer to \cite{OD_transverse} and references therein. We also mention that the recent preprint \cite{BMR_3D} also extends the detailed analytic description of the Benjamin-Feir spectrum of \cite{BMV-deep} to general 3D perturbations.

\subsubsection*{Large amplitude studies}

Let us go back now to the 2D literature. Recent numerical studies \cite{DHS,DDLS,DDS,BDS} have mostly focused on computations far from the small amplitude regime. Two of their lines of investigation are motivated by the elucidation of topological changes in the modulational zone as the amplitude varies and computing close to the extreme waves (which is reached in the $|s|\to\infty$ limit). On the latter note that since the extremal wave is both non-smooth and characteristic the numerics there are particularly challenging. On the former we point out that the computed fascinating oscillatory topological changes have already motivated the mathematical analysis by Dyachenko, Marangell and Pelinovsky \cite{DMP} providing a local spectral bifurcation normal form for all the observed topological changes.

We stress that the regimes studied by those numerical contributions are essentially disjoint from those covered by the present analysis. Indeed whereas numerical studies focus on compact zones of the spectral plane we aim here at the large frequency regime. Moreover our analysis is not uniform in the limit $|s|\to\infty$, our implicit high-frequency thresholds $\ell_*$ and $\sigma_*$ converging to $\infty$ in the extreme limit. 

However, the dramatic topological changes observed numerically in these fixed compact parts of the spectrum suggest that a large-amplitude instability analysis based on tracking these spectral structures would be difficult to carry out, if possible at all. In contrast our high-frequency analysis provides a simple uniform spectral description connecting large-amplitude waves to the small-amplitude regime.

\subsection{Further comments}

\subsubsection*{Perspectives}

We postpone the technical tour of our proof to the next 
section but provide now a short discussion of perspectives that our analysis opens and some problems that remain beyond the scope of our present analysis. 

To initiate the discussion let us stress that most of our method is insensitive to fine properties of the particular wave under study. Indeed, the high-frequency reduction may be carried out provided the wave has no stagnation point at the surface, which implies that it is smooth and satisfies 
\begin{align}\label{noncharac-talorsign} 
1-U(x)&>0\,,& \gamma-(1-U(x)) V'(x)&>0\,,&\textrm{ for any }x\in\mR\,.
\end{align}

In the present context going from spectral instability to linear instability is immediate. In a companion paper \cite{NL}, two of the authors of the present paper also prove the nonlinear instability of any spectrally unstable wave satisfying \eqref{noncharac-talorsign}, regardless of its amplitude or of its belonging to any particular wave family. A key ingredient of this related analysis is a proof of suitable high-frequency resolvent estimates that builds on the present high-frequency reduction. Incidentally, we point out that the instability proved there is sufficiently strong to match the relatively weak notion of stability, space-modulated stability, that is known to be sharp for periodic waves \cite{JNRZ,BdR}.

Our present work also leaves open the question of (in)stability of other families of periodic water waves. Note, in particular, that we study here a primary bifurcating branch, that is, the branch bifurcating from trivial flows, but it has also been proved that there exist infinitely many secondary branches, bifurcating off the primary branch; see \cite{Kozlov} for the finite-depth case and \cite{BDT-subbif} for infinite-depth. Our high-frequency analysis seems to be directly applicable to these other irrotational finite-depth families. Thus, to provide a counterpart to Theorems~\ref{thm-main} and~\ref{thm-shape} for these secondary branches, it would then be sufficient to know that they bifurcate from a Stokes wave that does not belong to the exceptional set where only finitely many indices are nonzero. Such a piece of information is missing for the moment.

Similarly we anticipate that our high-frequency analysis, though not directly applicable, could be adapted (with possibly 
some new technical insights) to nearby situations, such as waves with vorticity and infinite-depth waves and that the analysis of primary branches of those would be tractable.

In the opposite direction we mention that in the capillary-gravity case the high-frequency behavior is dramatically different. 
Consistently, already in the small-amplitude regime, it has been proved that instability is not generic and that there exists a nontrivial open set of stable waves \cite{SW-capillary,Hur-Yang-capillary}. Moreover, a slight adaptation of the high-frequency analysis carried out in \cite{SW-capillary} allows one to rule out high-frequency instabilities even for large-amplitude waves.

Besides, we emphasize that it is highly unclear to us whether anything from our high-frequency approach could survive when we consider extreme waves. Even if it is the case we expect that this would require considerable departures from the present analysis.

We also recall that even for the Stokes family, the primary non-extreme branch, studied here, a few interesting questions remain open, including
\begin{itemize}
\item for waves of arbitrary amplitude, the identification of an effective $\ell=\infty$ spectral problem that would allow for a more precise description of the indices $\mI_\ell$ when $\ell\to\infty$, including their sizes and the dimension of their zero level sets;
\item in the small-amplitude regime, 
\begin{itemize}
\item a complete proof of maximal-growth instability;
\item a determination of whether the zero level sets of the indices $\mI_\ell$ may accumulate to the zero amplitude when $\ell\to\infty$;
\end{itemize}
\item in the near-extreme regime, some form of uniformization of our high-frequency analysis.
\end{itemize}

\subsubsection*{Notation}

Though our notational conventions are detailed along the proof, already here we would like to warn the reader that
\begin{itemize}
\item As is standard in matrix analysis we identify vectors with columns.
\item For a reason expounded below, our quantization choice of pseudodifferential operators depends (mildly) on the wave under consideration.
\item For the sake of readability, the $(\kappa,s)$ dependencies are not explicitly marked during most of our analysis. 
\end{itemize}

\subsubsection*{Background literature}

To conclude this introduction, we provide the reader with a few general background references (on the various topics useful to the present work).
\begin{itemize}
\item \cite{Lannes} for water waves local wellposedness theory and properties of the associated Dirichlet-Neumann operator.
\item \cite{HI-book,Kielhofer,BT-book,Groves} for local bifurcation, global bifurcation and the wave existence theory, completed by \cite{KP-real-analytic} for real analytic analysis.
\item \cite{Kapitula-Promislow} for stability of general traveling waves and \cite{Haragus-Kapitula,AnguloPava,BHJ,BHM,GP-book} for the specialization to Hamiltonian systems.
\item \cite[Chapter~7]{Taylor-book-P2} or \cite{Taylor-PDObook,Zworski} for pseudodifferential calculus, completed by \cite{RT_torus} for its toroidal counterpart.
\item \cite{review} for a recent broad review on traveling water waves, complemented with \cite{Berti-icm} that presents the even more recent contributions of Berti and his collaborators.
\end{itemize}

\subsubsection*{Acknowledgment}

The authors thank 
\begin{itemize}
\item Jared Bronski for enlightening discussions about \cite{BHM}; 
\item Eleanor Byrnes and Bernard Deconinck for sharing various fascinating recent numerical experiments; 
\item Dmitry  Pelinovsky for interesting exchanges about \cite{DMP}; 
\item Mats Ehrnstr\"om and Erik Wahl\'en for very helpful discussions about the global bifurcation literature; 
\item and Nathan R\'eguer and San V\~u Ng\accentSan oc for microlocal discussions. 
\end{itemize}
L.M.R. and C.S. deeply thank the Academy of Mathematics and Systems Science, Chinese Academy of Sciences, for its warm hospitality during various stays along the years of preparation of the current work. L.M.R. also thanks the Institut Henri Poincaré for its hospitality during the \emph{Mathematical Developments in Geophysical Fluid Dynamics} trimester.

\section{Outline and technical walkthrough}\label{sec:outline}

We now provide a technical roadmap for the proofs of Theorems~\ref{thm-main} and~\ref{thm-shape}.

Since this reflects the technical structure of the proofs we begin by expounding the plan of the remaining parts of the paper. After the present 
section we gather general spectral preparations in Section~\ref{sec:formulation}. The core sections are articulated as follows.
\begin{itemize}
\item In Section~\ref{sec:conjugation}, we conjugate $\fL_{\kappa,s,\xi}$ to a diagonal constant-coefficient operator $\cL^{\rm cst}_{\kappa,s,\xi}$ up to a remainder of sufficiently negative order.
\item In Section~\ref{sec:spectralanalysis}, we study the spectrum of $\cL^{\rm cst}_{\kappa,s,\xi}$ and the eigenfunctions of $\cL^{\rm app}_{\kappa,s,\xi}$ that encodes the leading part of $\fL_{\kappa,s,\xi}$ and is exactly conjugated to $\cL^{\rm cst}_{\kappa,s,\xi}$ but not constant-coefficient.
\item In Section~\ref{sec:specoriginal}, we go back to the original spectrum of $\fL_{\kappa,s,\xi}$ and derive the instability indices $\mI_\ell(\kappa,s)$.
\item In Section~\ref{sec:HF}, we study those indices (analyticity, non-triviality) and conclude the proofs of Theorems~\ref{thm-main} and~\ref{thm-shape}.
\end{itemize}
In Appendix~\ref{appendix-existence} we explain how Theorem~\ref{thm-existence} is adapted from \cite[Theorem~5]{CSV-acta} and prove Proposition~\ref{prop:additional-properties}. In Appendix~\ref{Pseudo} we gather some classical elements of pseudodifferential calculus. Finally, in Appendix~\ref{appen-Egorov} we detail a technical part of the approximate conjugation to constant-coefficient operators, analogous to the classical Egorov theorem.

We now complete this rough outline with a more detailed step-by-step roadmap. We stress that along this technical walkthrough we are using pieces of notation that are consistent with those introduced later so that the reader could also use the walkthrough as a table of symbols. Most of our analysis is a fixed-wave analysis so that for the sake of notational readability we drop $(\kappa,s)$ indices until they are genuinely useful.

\textbf{Step 0. Preliminary transformations.} 

Our very first transformation aims at simplifying the Dirichlet-Neumann operator through a straightening conformal mapping, as in \cite[Appendix~A]{CV-arma}, or for instance \cite{CSV-acta,Pego-Sun,CNS-finite}. This transforms $\fL$, defined in \eqref{def-L}, into
\[
\mathscr{L}:=\bp \p_{\ux} (\ud\;\cdot)&G[0_{\mR}]\\-\uw&\ud\,\p_{\ux} \ep
\]
(acting on functions of the variable $\ux$) for some positive-valued $\ud$ and $\uw$.

As in the original $\fL$, the principal part of $\mathscr{L}$, given by $\I_2\,\ud\,\p_{\ux}$, is diagonal but not constant-coefficient. We fix this by performing the $T$-periodic change of variable $y=Y(\ux)$, where\footnote{Note that since we have scaled the original phase speed $c$ to $1$ we feel free to reuse the letter $c$ with a different meaning.}
\begin{align*}
Y(\ux)&:=c\int_0^{\ux}\frac{\d \tau}{\ud(\tau)}\,,&
c&:=\frac{T}{\int_0^T\frac{\d \tau}{\ud(\tau)}}\,,
\end{align*}
that transforms $\ud\,\p_{\ux}$ into $c\,\p_y$. After this coordinate change, $\mathscr{L}$ is transformed into $\frL$ which takes the pseudodifferential form
\[ 
\frL =\Op\left((y,\eta)\mapsto\bp  c\,\left(\i\eta+\frac{d'(y)}{2d(y)}\right)&b_{\rm DN}(y,\eta)\\-w(y)&c\,\left(\i \eta-\frac{d'(y)}{2d(y)}\right)
\ep\right)
\] 
for some positive-valued $d$, $w$ and some smooth $b_{\rm DN}$ of leading-order $(y,\eta)\mapsto c\,\eta\tanh(\eta)/d(y)$, and the quantization is done in the sense of Definition~\ref{def:PDOonR} that includes a nontrivial measure depending on the background wave. 

Note that the above identification of the diagonal part as the principal part uses that the underlying functional space is $L^2\times H^{1/2}$ and should become more readily apparent after the balancing of orders discussed below.

While, for the sake of flexibility, we have decided not to impose symplectic constraints on the successive conjugations we are performing subsequently, at this stage our unusual choice of quantization enables us to keep track of the symmetries afforded by the initial Hamiltonian formulation when going from $\fL$ to $\frL$. To comment further our pseudodifferential choice, let us make explicit that the aforementioned measure has density $\sqrt{X'(y)}=\sqrt{d(y)/c}$, with $X:=Y^{-1}$. It plays a role analogous to the introduction of the half-density formalism when tracking change of variables; see \cite[Chapter~9]{Zworski}. Note that the introduction of a weighted measure performs a change of equivalent norms thus does not alter functional spaces. We emphasize that, as a consequence, even in the final parts of the proof that hinge crucially on the Hamiltonian structure, once sufficient information on approximate double crossings has been obtained, we do not need to go back to the original $\fL$. It is sufficient to consider $\frL$.

At this stage we introduce the Floquet-Bloch transform and replace the study of $\frL$ with the study of its Bloch symbols $\frL_\xi$, defined by $\xi$-dependent symbols\footnote{Three notions of symbols coexist. There are some symbols associated with the Fourier transform which are functions and are transformed into operators on functions on $\mR$ by the quantization in Definition~\ref{def:PDOonR}. There are symbols associated with the Fourier transform which are functions and are transformed into operators on functions on $\mR/T\mZ$ by the quantization in Definition~\ref{def:toroidal-op}. At last there are symbols associated with the Floquet-Bloch transform which are operators on functions on $\mR/T\mZ$ and are transformed into operators on functions on $\mR$ by the inverse Bloch formula.} as toroidal pseudodifferential operators (in the sense of Definition~\ref{def:toroidal-op} that introduces the toroidal quantization $\Op_{\rm per}$). Incidentally we point out that it would be inconvenient to perform a coordinate change, similar to $\ux\to y$, after going to Bloch symbols.

All these preliminary manipulations are carried out in Section~\ref{sec:formulation}.

\textbf{Step 1. Approximate diagonalization.} 

As an intermediate step towards approximate conjugation to a constant-coefficient operator, we first carry out an approximate diagonalization. This is mostly performed at the symbolic level by successive conjugations and relies on the identification of a high-frequency spectral gap for matrix-valued symbols.

For the sake of precision, let us introduce the first conjugation. Setting
\[
\cT_{1,\xi}:=\Op_{\rm per}\left((y,\eta)\mapsto\diag\left(1,\sqrt{c^{-1}d(y)\,}\,(J^2+(\eta+\xi)^2)^{-1/4}\right)\right)
\]
(with $J$ constant, sufficiently large\footnote{To ensure at various places that the high-frequency invertibility of symbols is transferred into invertibility of the associated operators.}), we transform the operator $\frL_\xi$ acting on $L^2(\mR/T\mZ)\times H^{\frac12}(\mR/T\mZ)$ into the operator $\cT_{1,\xi}^{-1}\frL_\xi \cT_{1,\xi}$ acting on $L^2(\mR/T\mZ)\times L^2(\mR/T\mZ)$ as a toroidal pseudodifferential operator of symbol expanding as 
\[
(y,\eta)\mapsto
\i c\,\I_2 (\eta+\xi)+\bp0&\sqrt{\frac{c}{d(y)}}\\-\sqrt{\frac{c}{d(y)}}w(y)&0\ep \frac{(\eta+\xi)\tanh(\eta+\xi)}{(J^2+(\eta+\xi)^2)^{\frac14}}+\textrm{ order }0\,.
\]
We stress that all the scalar symbols are classical symbols, the diagonal symbols possessing asymptotic expansions in homogeneous symbols of order $1-n$, $n\in \mN$, whereas the off-diagonal symbols possess asymptotic expansions in homogeneous symbols of order $\frac12-n$, $n\in \mN$.

The leading-order part, of order $1$, is scalar and thus does not contribute to the sought spectral gap. In turn the subprincipal part of order $1/2$ does create a spectral gap. This is sufficient to carry out recursively an approximate diagonalization at any desired algebraic order. Note that the separation of consecutive eigenvalues of operators of order $1/2$ occurs at order $-1/2$. Therefore, in order to benefit from it in subsequent computations, we cannot stop before reaching remainders of order $-1$.

To control the separation between consecutive values of symbols restricted to $\eta\in \xi+\kappa\mZ$, we need to perform the almost diagonalization explicitly up to order $-\f12$.

This results in replacing $\frL_\xi$ acting on $L^2(\mR/T\mZ)\times H^{\frac12}(\mR/T\mZ)$ into an operator $\cL_{\xi}:=\cT_{\xi}^{-1}\frL_\xi \cT_{\xi}$ acting on $L^2(\mR/T\mZ)\times L^2(\mR/T\mZ)$ as a toroidal pseudodifferential operator whose symbol expands as 
\[
(y,\eta)\mapsto\diag\left(\Lambda_{\xi}^+(y,\eta), \Lambda_{\xi}^-(y,\eta)\right)+\textrm{ order }(-1)\,.
\] 
Here, the scalar symbols $\Lambda_{\xi}^{\pm}=\Lambda^{\pm}(\cdot,\cdot+\xi)$ expand as\footnote{The complete symbols are computed in the proof.}
\[
\Lambda^\pm(y,\eta)=
\i\,c\,\left(\eta \pm \sqrt{\frac{w(y)}{c\,d(y)}}\,\frac{\eta\,\tanh(\eta)}{(J^2+\eta^2)^{\frac14}}\right)
+\textrm{ order }0\,.
\]

\textbf{Step 2. Approximate conjugation to a constant-coefficient operator.}

To achieve the approximate conjugation to a constant-coefficient operator, it is then sufficient to almost conjugate to constant-coefficient operators the scalar operators $\Op_{\rm per}\left(\Lambda_{\xi}^{\pm}\right)$ appearing in the leading-order diagonal part.

This step may be thought of as a generalization of the classical Floquet theory for periodic ordinary differential equations. To precise the analogy, consider a $T$-periodic function $\alpha$. Then $\alpha-T^{-1}\int_0^T\alpha$ possesses $T$-periodic antiderivatives. Picking one of those, denoted $\beta$, one may then conjugate $\p_y+\i\alpha$ to a constant-coefficient operator through
\[
\e^{\i \beta}\,(\p_y+\i\alpha)\,\left(\e^{-\i \beta}\cdot\right)=\p_y+\i\frac{1}{T}\int_0^T\alpha\,.
\]

To extend the above computations to the pseudodifferential framework, we prove a form of the Egorov theorem. Explicitly, we design toroidal pseudodifferential operators $A_{\xi}^{\pm}$ of order $1/2$ (whose symbols expand with homogeneous symbols of half-integer order) such that $\e^{-\i A_{\xi}^{\pm}}\Op_{\rm per}\left(\Lambda_{\xi}^{\pm}\right)\, \e^{\i A_{\xi}^{\pm}}$ become toroidal pseudodifferential operators with symbols expanding as 
\[
(y,\eta)\mapsto \Lambda_{{\rm cst},\xi}^\pm(\eta)+\textrm{ order }(-1)
\]
with $\Lambda_{{\rm cst},\xi}^\pm=\Lambda_{{\rm cst}}^\pm(\cdot+\xi)$ for some smooth purely-imaginary-valued $\Lambda_{{\rm cst}}^\pm$. We do not constrain $A_{\xi}^{\pm}$ to be exactly self-adjoint but they differ from self-adjoint operators only by bounded operators so that $\i\,A_{\xi}^{\pm}$ do generate strongly continuous one-parameter groups of linear bounded operators.

The outcome is 
\begin{align*}
\cL_{\xi}&=\cL^{\rm app}_{\xi}+\cR_{\xi},&\cL^{\rm app}_{\xi}&:=\cP_{\xi}\cL^{\rm cst}_{\xi}\cP_{\xi}^{-1},&
\end{align*}
with $\cR_{\xi}$ being a toroidal pseudodifferential operator of order $-1$ and 
\begin{align*}
\cP_{\xi}&:=\diag\left(\e^{\i A_{\xi}^{+}},\e^{\i A_{\xi}^{-}}\right),&
\cL^{\rm cst}_{\xi}&:=
\Op_{\rm per}\left((y,\eta)\mapsto \diag\left(\Lambda_{{\rm cst},\xi}^+(\eta),\Lambda_{{\rm cst},\xi}^-(\eta)\right)\right).
\end{align*}
Note that we show here the lowest order useful expansion but this may be achieved at any half-integer order. Let us warn the reader that $\cL^{\rm cst}_{\xi}$ has a symbol independent of the spatial variable $y$ but, due to our weighted quantization convention, is not genuinely constant-coefficient. It is however conjugated to the constant-coefficient operator $\diag\left(\Lambda_{{\rm cst},\xi}^+(-\i\,\p_y),\Lambda_{{\rm cst},\xi}^-(-\i\,\p_y)\right)$ by multiplication by $\sqrt{X'}$ and thus we shall still refer to it as a constant-coefficient operator.

Steps $1$ and $2$ are carried out in Section~\ref{sec:conjugation}.

\textbf{Step 3. Spectral study of the constant-coefficient operator.}

Fourier series decomposition directly implies that the spectrum of the constant-coefficient operator $\cL^{\rm cst}_{\xi}$ is given by eigenvalues $\Lambda_{{\rm cst}}^+(\kappa k+\xi)$, $\Lambda_{{\rm cst}}^-(\kappa k+\xi)$, $k\in\mZ$, with respective eigenfunctions 
\begin{align*}
y&\mapsto \bp \frac{\e^{\i\kappa ky}}{\sqrt{X'(y)}}\\0\ep\,,& 
y&\mapsto \bp 0\\\frac{\e^{\i\kappa ky}}{\sqrt{X'(y)}}\ep\,.
\end{align*}

It is at this stage that we introduce a frequency gap parameter $\ell\in\mN$. Accordingly we prove that for sufficiently large $\ell$ there exists a unique pair $(\eta^+_\ell,\eta_\ell^-)$ of positive real numbers such that 
\begin{align*}
\Lambda_{{\rm cst}}^+(\eta_\ell^+)&=\Lambda_{{\rm cst}}^-(\eta_\ell^-)\,,&
\eta_\ell^--\eta_\ell^+&=\kappa\,\ell\,.
\end{align*}
Then we set $\sigma_\ell:=\Im(\Lambda_{{\rm cst}}^+(\eta_\ell^+))$ and the corresponding Floquet exponent $\xi_\ell\in\mR/\kappa\mZ$ is recovered by requiring $\eta_\ell^+-\xi_\ell\in\kappa\mZ$, or equivalently $\eta_\ell^--\xi_\ell\in\kappa\mZ$. 

We also ensure that the double eigenvalue $\i\sigma_\ell$ is uniformly separated from the rest of the spectrum of $\cL^{\rm cst}_{\xi_\ell}$. To quantify it, we identify uniform\footnote{That is, independent of $\ell$ and of the wave when the wave parameters are restricted to a compact set $\Omega_*$ as in Theorem~\ref{thm-shape}.} positive numbers $\delta$ and $\iota$ such that for any $\xi\in\mR/\kappa\mZ$ satisfying $|\xi-\xi_\ell|\leq \iota$,  the operator $\cL^{\rm cst}_{\xi}$ has exactly two eigenvalues in $B_\delta(\i\sigma_\ell)$, counted with multiplicity, $\Lambda_{{\rm cst}}^+(\eta_\ell^++\xi-\xi_\ell)$ and $\Lambda_{{\rm cst}}^-(\eta_\ell^-+\xi-\xi_\ell)$.

Note that here we focus on the description of the unstable bubbles but the approximate conjugation to constant-coefficient operators is also used to describe the stable high-frequency spectrum.

\textbf{Step 4. Spectral study of the leading-order operator.}

The spectrum of $\cL^{\rm app}_{\xi}$ agrees with that of $\cL^{\rm cst}_{\xi}$ but their eigenfunctions differ and we need to study the corresponding eigenfunctions
\begin{align*}
\vp_{{\rm app},\ell}^{+}(\cdot,\xi)&:=\cP_{\xi}\bp \frac{\e^{\i(\eta_{\ell}^+-\xi_\ell)\,\cdot}}{\sqrt{X'}}\\0\ep\,,&
\vp_{{\rm app},\ell}^{-}(\cdot,\xi)&:=\cP_{\xi}\bp 0\\\frac{\e^{\i(\eta_{\ell}^--\xi_\ell)\,\cdot}}{\sqrt{X'}}\ep\,.
\end{align*}
To do so we use that $\eta_{\ell}^\pm$ grow as $\ell^2$ and, through high-frequency oscillations, convert the preceding symbolic expansions in terms of homogeneous symbols of half-integer orders into decaying expansions in terms of integer powers of $\ell$.

Steps $3$ and $4$ are carried out in Section~\ref{sec:spectralanalysis}.

\textbf{Step 5. Generalized eigenspaces of complete operators.} 

Having extracted enough spectral information on approximate operators, we return to the full operator 
$\frL_\xi$.

Let us stress that it is only when they are applied to rapidly oscillating functions that $\cL^{\rm app}_{\xi}$ may be thought as close\footnote{Yet we could have slightly increased the visibility of this proximity by relying on a semiclassical quantization.} to $\cL_\xi$, or in other words that $\cR_\xi$ is small. Obviously this makes the application of classical perturbation theory less straightforward than in small-amplitude studies.

To discuss this more concretely we introduce the general resolvent notation $R_\lambda[L]:=(\lambda\Id-L)^{-1}$. The key observation that we prove and that opens the way to spectral perturbations is that when $|\xi-\xi_\ell|\leq \iota$ and $|\lambda-\i\sigma_\ell|=\delta$, the leading order part of $R_\lambda[\cL^{\rm app}_{\xi}]$ in the limit $\ell\to\infty$ is indeed valued in functions oscillating at frequencies of order $\cO(\ell^2)$ so that $\cR_\xi\,R_\lambda[\cL^{\rm app}_{\xi}]$ tends to zero when $\ell\to\infty$. This is sufficient to conclude that when $|\xi-\xi_\ell|\leq \iota$ and $\ell$ is sufficiently large the Riesz spectral projector
\begin{align*}
\Pi_\ell[\cL_\xi]:=\f{1}{2\i\pi} \oint_{\p B_{\delta}(\i \sigma_\ell)} R_\lambda[\cL_\xi]\d \lambda
\end{align*}
on the spectral subspace of $B_{\delta}(\i \sigma_\ell)$---namely, the sum of generalized eigenspaces associated with eigenvalues inside $B_{\delta}(\i \sigma_\ell)$---is well-defined and has rank $2$ and to derive an expansion in powers of $\ell$ in the limit $\ell\to\infty$ starting from $\Pi_\ell[\cL^{\rm app}_{\xi}]$.

Then, under the same conditions, we also check that $\Pi_\ell[\cL_\xi](\vp_{{\rm app},\ell}^{+}(\cdot,\xi))$ and $\Pi_\ell[\cL_\xi](\vp_{{\rm app},\ell}^{-}(\cdot,\xi))$ are independent and thus may be used as a basis for the range of $\Pi_\ell[\cL_\xi]$.

This is readily transferred to $\frL_\xi=\cT_\xi\cL_\xi\cT_\xi^{-1}$ and its spectral projector $\Pi_\ell[\frL_\xi]=\cT_\xi\Pi_\ell[\cL_\xi]\cT_\xi^{-1}$. Correspondingly we introduce
\begin{align*}
\vp_\ell^{+}(\cdot,\xi)&:=\cT_\xi\Pi_\ell[\cL_\xi]\left(\vp_{{\rm app},\ell}^{+}(\cdot,\xi)\right)\,,&
\vp_\ell^{-}(\cdot,\xi)&:=\cT_\xi\Pi_\ell[\cL_\xi]\left(\vp_{{\rm app},\ell}^{-}(\cdot,\xi)\right)\,.
\end{align*}

\textbf{Step 6. Krein signatures and the representation matrix.} 

Now we want to introduce a $2\times 2$ matrix encoding the action of $\frL_\xi$ on the range of $\Pi_\ell[\frL_\xi]$ which is the same as the linear space spanned by $\vp_\ell^{+}(\cdot,\xi)$ and $\vp_\ell^{-}(\cdot,\xi)$. This is the stage where we crucially use the Hamiltonian symmetries to impose structural constraints on the basis we use to do so.

Let 
\[
\cJ=\bp 0&-\Id\\ \Id&0\ep
\]
be the skew-adjoint operator encoding the relevant symplectic structure with respect to the\\$L^2(\mR/T\mZ;X'(y)\d y)^2$ scalar product. Let $(\psi_\ell^{+}(\cdot,\xi),\psi_\ell^{-}(\cdot,\xi))$ be obtained from $(\vp_\ell^{+}(\cdot,\xi),\vp_\ell^{-}(\cdot,\xi))$ by orthogonalization for the symmetric quadratic form $\langle \cdot;\i\cJ\, \cdot\rangle_{L^2(X'(y)\d y)}$ so that
\[
\langle \i\cJ\,\psi_\ell^{+}(\cdot,\xi);\psi_\ell^{-}(\cdot,\xi)\rangle_{L^2(X'(y)\d y)}=0
\]
and
\begin{align*}
\gamma_\ell^+(\xi)&:=\langle \i\cJ\,\psi_\ell^{+}(\cdot,\xi);\psi_\ell^{+}(\cdot,\xi)\rangle_{L^2(X'(y)\d y)}\in\mR\,,&
\gamma_\ell^-(\xi)&:=\langle \i\cJ\,\psi_\ell^{-}(\cdot,\xi);\psi_\ell^{-}(\cdot,\xi)\rangle_{L^2(X'(y)\d y)}\in\mR\,.&
\end{align*}
The signature of $\langle \cdot;\i\cJ\, \cdot\rangle_{L^2(X'(y)\d y)}$ on the range of $\Pi_\ell[\frL_\xi]$, which is read on the signs of $\gamma_\ell^+(\xi)$ and $\gamma_\ell^-(\xi)$, is precisely the Krein signature. In particular an important point towards instability is to prove that we are in the opposite Krein signature case, that is, that when $\ell$ is large and $|\xi-\xi_\ell|\leq \iota$, $\gamma_\ell^+(\xi)\gamma_\ell^-(\xi)<0$. Indeed we prove that both $\gamma_\ell^+(\xi)$ and $\gamma_\ell^-(\xi)$ are asymptotically exactly of size $\ell^{-1}$, and opposite, in the sense that  $\gamma_\ell^+(\xi)/\gamma_\ell^-(\xi)$ converges to $-1$ as $\ell\to\infty$.

Then it follows from the Hamiltonian structure that in the basis $(\psi_\ell^{+}(\cdot,\xi),\psi_\ell^{-}(\cdot,\xi))$ the action of $\frL_\xi$ on the range of $\Pi_\ell[\frL_\xi]$ is given by the matrix
\begin{align*}
\bD_\ell(\xi)&=\bp d_\ell^{++}(\xi)&d_\ell^{+-}(\xi)\\
d_\ell^{-+}(\xi)&d_\ell^{--}(\xi)\ep\\
&:=\bp  \frac{1}{\gamma_\ell^+(\xi)}\langle \i\cJ\,\psi_\ell^{+}(\cdot,\xi);\frL_\xi\psi_\ell^{+}(\cdot,\xi)\rangle_{L^2(X'(y)\d y)}&
\frac{1}{\gamma_\ell^+(\xi)}\langle \i\cJ\,\psi_\ell^{+}(\cdot,\xi);\frL_\xi\psi_\ell^{-}(\cdot,\xi)\rangle_{L^2(X'(y)\d y)}\\
\frac{1}{\gamma_\ell^-(\xi)}\langle \i\cJ\,\psi_\ell^{-}(\cdot,\xi);\frL_\xi\psi_\ell^{+}(\cdot,\xi)\rangle_{L^2(X'(y)\d y)}&
\frac{1}{\gamma_\ell^-(\xi)}\langle \i\cJ\,\psi_\ell^{-}(\cdot,\xi);\frL_\xi\psi_\ell^{-}(\cdot,\xi)\rangle_{L^2(X'(y)\d y)}
\ep
\end{align*}
and 
\[
d_\ell^{\flat\sharp}(\xi)=-\i\frac{1}{\gamma_\ell^\flat(\xi)}\langle\psi_\ell^{\flat}(\cdot,\xi);\cA_\xi\psi_\ell^{\sharp}(\cdot,\xi)\rangle_{L^2(X'(y)\d y)}
\]
for some $\cA_\xi$ that is self-adjoint with respect to the $L^2(X'(y)\d y)$ scalar product. In particular,
\begin{align*}
d_\ell^{++}(\xi)&\in\i\mR\,,&
d_\ell^{--}(\xi)&\in\i\mR\,,&
d_\ell^{+-}(\xi)&=-\,\frac{\gamma_\ell^-(\xi)}{\gamma_\ell^+(\xi)}\,\overline{d_\ell^{-+}(\xi)}\,.
\end{align*}

Incidentally we point out that if we were in the same-sign Krein signature case (as in the high-frequency regime of Schr\"odinger equations), that is, if we had $\gamma_\ell^+(\xi)\gamma_\ell^-(\xi)>0$ then we could scale $\bD_\ell(\xi)$ to ensure skew-Hermitian, hence checking that its spectrum lies on the imaginary axis.

The eigenvalues of $\bD_\ell(\xi)$ are
\[
\lambda_\ell^{\pm}(\xi):=\i m_{\ell,\xi}\pm\frac12\sqrt{\Delta_{\ell,\xi}}\,,
\]
with
\begin{align*}
m_{\ell,\xi}&:=\f{1}{2\,\i}\left(d_\ell^{++}+d_\ell^{--}\right)(\xi)\in\mR\,,&
\Delta_{\ell,\xi}&:=\left(\left(d_\ell^{++}-d_\ell^{--}\right)^2-4\frac{\gamma_\ell^-}{\gamma_\ell^+}|d_\ell^{-+}|^2\right)(\xi)\in\mR\,.
\end{align*}
Note that on the one hand $d_\ell^{++}$, $d_\ell^{--}$, $\gamma_\ell^+$, $\gamma_\ell^-$ have nontrivial algebraic expansions in powers of $\ell$ whereas on the other hand $d_\ell^{-+}$ is small beyond any algebraic order (and is expected to be exponentially small). It is possible then to simply set
\[
\mI_\ell:=\max_{|\xi-\xi_\ell|\leq\iota} \Delta_{\ell,\xi}\,.
\]
Such indices are obviously sharp but none of the other useful properties are readily apparent, not even their nonnegativity.

Steps 5 and 6 are carried out in Section~\ref{sec:specoriginal}.

\textbf{Step 7. Fine properties of instability indices.}

To prove nonnegativity we prove that there exists a unique $\xi_\ell^{\rm cross}$ such that $|\xi_\ell^{\rm cross}-\xi_\ell|\leq \iota$ and 
\[
d_\ell^{++}(\xi_\ell^{\rm cross})=d_\ell^{--}(\xi_\ell^{\rm cross})\,.
\]
If we were to follow more closely \cite{NRS-EP,JRSY-cmp}, we would be using $I_\ell=d_\ell^{+-}(\xi_\ell^{\rm cross})$ as a complex-valued index, with $|I_\ell|^2$ playing the role of $\mI_\ell$. Our index choice that is less explicit, but more apparently sharp, is mostly motivated by the fact that it is defined from a discriminant, thus in an intrinsic way, independent from any particular choice of basis.

Nevertheless, to prove the regularity of $\mI_\ell$ with respect to the background wave, we do reexpress it in a slightly more explicit way. To do so, we prove that $\xi\mapsto \Delta_{\ell,\xi}$ is strictly concave on the interval of interest and negative on its boundaries. Combined with the observation that $\Delta_{\ell,\xi_\ell^{\rm cross}}\geq0$, these imply that there exists a unique $\xi_\ell^{\rm max}$ such that $|\xi_\ell^{\rm max}-\xi_\ell|\leq \iota$ and $\mI_\ell=\Delta_{\ell,\xi_\ell^{\rm max}}$. At this stage we restore the $(\kappa,s)$-dependence and check that the foregoing arguments are sufficient to prove the claimed regularity.

Step~7 is carried out in Section~\ref{sec:HF} and the rest of the section is devoted to proving that the gathered elements are sufficient to conclude the proofs of Theorems~\ref{thm-main} and~\ref{thm-shape} when combined with the small-amplitude results in  \cite{berti-highfreq}.

\section{Structure of the spectral problem}\label{sec:formulation}

In the present section we perform a few changes of variables. For the sake of clarity, let us introduce an abstract piece of notation for pullbacks: $Y^{\#}$ to denote the pullback of functions by a $1$-dimensional map $Y$, $Y^{*}$ to denote the pullback of densities of $1$-forms by the same $Y$, explicitly 
\begin{align*}
Y^{\#} f&:=f\circ Y\,,&Y^{*} f:= Y'\,f\circ Y\,.
\end{align*}

\subsection{Conformal flattening}\label{s:conform}

The proof of Theorem~\ref{thm-existence}, in its original form of \cite[Theorem~5]{CSV-acta}, provides an invertible conformal mapping $(\ux,\uz)\mapsto (U_1(\ux,\uz),U_2(\ux,\uz))$ from $\Omega_{0_{\mR}}$ onto $\Omega_{\zeta}$ such that $\rho:=U_1(\cdot,0)$ is odd and has a $T$-periodic positive-valued derivative with mean $1$ over a period $T$. See Appendix~\ref{appendix-existence} for more details on the connection with \cite{CSV-acta}. The key observation here is that 
\begin{align}\label{changeDN}
\rho^{*}G[\zeta]&=G[0_{\mR}]\rho^{\#}\,,&
\rho^{*}\p_x&=\p_{\ux}\,\rho^{\#}\,,
\end{align}
where the variables $x$ and $\ux$ are implicitly connected through $x=\rho(\ux)$.

Replacing $W=(W_1,W_2)$ with $\widetilde{W}:=(\rho^{*}W_1,\;\rho^{\#}W_2)$, we deduce, as in \cite{Pego-Sun,CNS-finite}, that the linearized system \eqref{def-L} is equivalent to 
\be\label{Loperator0}
(\p_t-\mathscr{L})\widetilde{W}=0, \qquad \mathscr{L}:=\bp \p_{\ux} (\ud\;\cdot)&G[0_{\mR}]\\-\uw&\ud\,\p_{\ux} \ep,
\ee 
where  $\ud$ and $\uw$ are given by
\begin{align}\label{def-uduw}
    \ud&:=\f{1-\rho^{\#}U}{\rho'}\,,&\uw&:=\f{\gamma-(1-\rho^{\#}U)\rho^{\#}V'}{\rho'}\,.
\end{align}
Both $\ud$ and $\uw$ are even, T-periodic, and positive-valued by Proposition~\ref{prop:additional-properties}.

The operator $\mathscr{L}$ acts on $L^2(\mR)\times H^{\frac12}(\mR)$ with maximal domain.

\subsection{Homogenization of the principal part}
\label{sec-sectrans}
We perform a further change of variables so that the leading part of the operator becomes constant-coefficient. Define $y=Y(\ux)$ by 
\begin{align}\label{ycoordinates}
Y(\ux)&:=c\int_0^{\ux}\frac{\d \tau}{\ud(\tau)}\,,&
c&:=\frac{T}{\int_0^T\frac{\d \tau}{\ud(\tau)}}\,.
\end{align}
It transforms $\ud\,\p_{\ux}$ into $c\,\p_y$ in the sense that
\[
\ud\,\p_{\ux}\,Y^{\#}\,=\,Y^{\#}\,c\,\p_y\,.
\]
Note that $Y$ is odd and has a $T$-periodic positive-valued derivative with mean $1$.

With $X:=Y^{-1}$, this transforms $\mathscr{L}$ into 
\be \label{Loperator1}
\frL:=X^{\#}\mathscr{L} Y^{\#} 
=\bp c\left(\p_y+\frac{d'}{d}\right)&X^{\#} G[0_{\mR}]Y^{\#}\\-w&c\p_y\ep\,,
\ee 
where 
\begin{align} \label{def-dsws}
d&:=X^{\#}\ud\,,& w&:=X^{\#}\uw\,.
\end{align}
We still need to compute more explicitly $X^{\#} G[0_{\mR}]Y^{\#}$. To do so we find it convenient to introduce a pseudodifferential calculus adapted to $X$ so as to preserve symmetry, and to use amplitude representation instead of symbolic representation so as to obtain very explicit exact representations instead of implicit or asymptotically exact representations. The price to pay when using amplitudes is that two different amplitudes may encode the same operator.

To motivate our choices let us initiate the computation. First, we introduce $\mathfrak{m}$, a positively-valued, symmetric function, defined by
\be\label{def:bs}
\mathfrak{m}(y,z):=\int_0^1X'\left(\tau y+(1-\tau) z\right)\d \tau\,,
\ee 
so that for any $(y,z)$, $X(y)-X(z)=(y-z)\,\mathfrak{m}(y,z)$. Then performing the successive changes of variables $z=Y(\tilde{x})$, $\eta=\mathfrak{m}(y,z)\tilde{\eta}$, we derive
\ba\label{DN-op}
X^{\#}&(G[0_{\mR}]f)(y)=\frac{1}{2\pi}\int_{\mR}\int_{\mR} \e^{\i(X(y)-\tilde{x})\tilde{\eta}}\,\tilde{\eta}\,\tanh(\tilde{\eta})\,f(\tilde{x})\,\d\tilde{x}\,\d \tilde{\eta}\\
&=\frac{1}{2\pi}\int_{\mR}\int_{\mR} \e^{\i(y-z)\mathfrak{m}(y,z)\tilde{\eta}}\tilde{\eta}\,\tanh(\tilde{\eta})X^{\#}(f)(z)\,X'(z)\,\d z\,\d \tilde{\eta}\\
&=\frac{1}{2\pi}\int_{\mR}\int_{\mR} \e^{\i(y-z)\eta}\frac{\eta}{\mathfrak{m}(y,z)}\,\tanh\left(\frac{\eta}{\mathfrak{m}(y,z)}\right)\frac{\sqrt{X'(y)X'(z)}}{\mathfrak{m}(y,z)}X^{\#}(f)(z)\,\sqrt{\frac{X'(z)}{X'(y)}}\,\d \eta\,\d z \,.
\ea
The final convoluted form is designed to identify a symmetric amplitude reflecting the symmetry of $G[0_{\mR}]$.

Our explicit pseudodifferential calculus is as follows.
\begin{definition}[Pseudodifferential operators with density]\label{def:PDOonR}$ $\\
{\bf Symbolic and amplitude classes.} For $m\in\mR$, define 
\begin{align*}
 A^m(\mR^3)&:=\Big\{a\in C^\infty(\mR^3)\,;\; \forall\,(\alpha,\beta,\gamma)\in\mN^3,\;
\|a\|_{\alpha,\beta,\gamma}:=\sup_{y,z,\eta}\langle\eta\rangle^{-m+\gamma}|\p_y^\alpha\p_z^\beta\p_\eta^\gamma a(y,z,\eta)|<\infty\Big\},\\
 S^m(\mR^2)&:=\Big\{b\in C^\infty(\mR^2)\,;\; \forall\,(\alpha,\gamma)\in\mN^2,\;
\|b\|_{\alpha,\gamma}:=\sup_{y,\eta}\langle\eta\rangle^{-m+\gamma}|\p_y^\alpha\p_\eta^\gamma b(y,\eta)|<\infty\Big\},
\end{align*}
where $\langle\cdot\rangle$ is the Japanese bracket, $\langle\eta\rangle:=(1+|\eta|^2)^{1/2}$. Then $ A^m(\mR^3)$ (resp. $ S^m(\mR^2)$) is endowed with the topology associated with the countable family of seminorms $\{\|\cdot\|_{\alpha,\beta,\gamma}\}$ (resp. $\{\|\cdot\|_{\alpha,\gamma}\}$), making it a Fr\'echet space. Elements of $ A^m(\mR^3)$ (resp. $ S^m(\mR^2)$) are called \emph{amplitudes} (resp. \emph{symbols}) of order $m$. The smoothing classes are
\bes
A^{-\infty}(\mR^3):=\bigcap_{N\geq0}A^{-N}(\mR^3),
\qquad
S^{-\infty}(\mR^2):=\bigcap_{N\geq0}S^{-N}(\mR^2).
\ees
{\bf Quantization with density.} With $a\in A^m(\mR^3)$, $m\in\mR\cup\{-\infty\}$, we associate a pseudodifferential operator with respect to the absolutely continuous measure $\sqrt{X'(z)}\,\d z$ denoted either $\Op_X(a)$ or simply $\Op(a)$ through
\be\label{def:Opmeasure}
[\Op(a)f](y):=\frac{1}{2\pi}\int_{\mR}\int_{\mR} \e^{\i(y-z)\eta}a(y,z,\eta)\,f(z)\,\sqrt{\frac{X'(z)}{X'(y)}}\,\d z\,\d\eta,
\ee
interpreted as an oscillatory integral. Likewise with $b\in S^m(\mR^2)$, $m\in\mR\cup\{-\infty\}$ we associate an operator denoted $\Op_X(b)$ or $\Op(b)$ through the same formula with $b$ in place of $a$. The space of all such operators is denoted 
\be\label{def:PsiR}
\Psi^m(\mR):=\{\Op(a);a\in  A^m(\mR^3)\}=\{\Op(b);b\in  S^m(\mR^2)\}.
\ee
\end{definition}
Our classes of amplitudes and symbols are the most standard ones. We recover a classical quantization when $X=\Id_{\mR}$. Note moreover that by definition
\[
\Op_X(a)(f)\,=\, \frac{1}{\sqrt{X'}}\Op_{\Id_{\mR}}(a)(\sqrt{X'}f)\,,
\]
and that the identity operator is always associated with the amplitude constantly equal to $1$. We collect some elements of pseudodifferential calculus for pseudodifferential operators with density in Appendix~\ref{Pseudo}. 

We may now reformulate $X^{\#} G[0_{\mR}]Y^{\#}$ in our pseudodifferential form.
\begin{proposition}[Transformed Dirichlet--Neumann operator]\label{DN-pseudo-representation} $ $\\
The transformed Dirichlet--Neumann operator $X^{\#} G[0_{\mR}]Y^{\#}$ is self-adjoint on $L^2(\mR; X'(y)\,\d y)$ with domain $H^1(\mR)$, and may be identified with $\Op (a_{\rm DN})=\Op(b_{\rm DN})$ where $a_{\rm DN}$ is defined by
\be\label{DNamplitude}
a_{\rm DN}(y,z,\eta):=\frac{\eta}{\mathfrak{m}(y,z)^2}\,\tanh\left(\frac{\eta}{\mathfrak{m}(y,z)}\right)\sqrt{X'(y)X'(z)}
\ee
and, correspondingly, $b_{\rm DN}$ is defined by the oscillatory integral
\be \label{DNsymbol}
b_{\rm DN}(y,\eta)=\f{1}{2\pi}\int_\mR\int_\mR a_{\rm DN}(y,z,\xi)\,\e^{\i(y-z)(\xi-\eta)}\,\d z\,\d\xi  
\ee
Furthermore, $a_{\rm DN}\in A^1(\mR^3)$ is symmetric in $(y,z)$, $(T,T)$-periodic\footnote{That is $a_{\rm DN}(y,z,\eta)$ is invariant under the simultaneous translation $(y,z)\mapsto (y+T,z+T)$.}, whereas $b_{\rm DN}\in S^1(\mR^2)$ is $T$-periodic in $y$ and satisfies the asymptotic expansion
\be \label{exp-b}
b_{\rm DN}(y,\eta)\,=\,\f{\eta\tanh\big(\eta\big)}{X'(y)}+\i\frac{X''(y) \tanh(\eta)}{2X'(y)^2}+r(y,\eta)\,,\qquad 
\textrm{ with }r\in  S^{-\infty}(\mR^2)\,.
\ee
\end{proposition}

Note that the notion of spectrum depends on the topology but not on the particular choice of equivalent norms, in contrast, the notion of Hilbert adjoint (as opposed to Banach adjoint), thus of symmetry and self-adjointness, depends on the particular scalar product encoding the topology. Thus we distinguish between $L^2(\mR; X'(y)\,\d y)$ and $L^2(\mR)$ when discussing the latter but do not when discussing the former, and similarly for related $L^2$-based spaces.

\begin{proof}
The claimed self-adjointness is directly inherited from the self-adjointness of $G[0_{\mR}]$ on $L^2(\mR)$ with domain $H^1(\mR)$. The identification with $\Op(a_{\rm DN})$ follows from our preliminary computation \eqref{DN-op}. The verifications on $a_{\rm DN}$ are straightforward. Proposition~\ref{prop-exp-amplitude} provides the corresponding unique symbol $b_{\rm DN}\in  S^1(\mR^2)$ with formula given by \eqref{DNsymbol}. Checking periodicity of $b_{\rm DN}$ is immediate. 

To expand $b_{\rm DN}$ we rely on \eqref{expansionofsymbol}. Note that $(y,z,\eta)\mapsto \eta\tanh(\eta/\mathfrak{m}(y,z))-\eta\tanh(\eta)$ is a smoothing amplitude, that differentiating $(y,z,\eta)\mapsto \tanh(\eta/\mathfrak{m}(y,z))$ produces a smoothing amplitude and that differentiating $\eta\mapsto \eta$ more than once produces constantly zero. Therefore \eqref{exp-b} follows from \eqref{expansionofsymbol} and 
\begin{align*}
\frac{\sqrt{X'(y)}}{\mathfrak{m}(y,y)^2}&\,=\,\frac{1}{X'(y)^{\frac32}}\,,&
\p_z\left((y,z)\mapsto \frac{\sqrt{X'(z)}}{\mathfrak{m}(y,z)^2}\right)(y,y)&=-\frac12\frac{X''(y)}{X'(y)^{\frac52}}\,.
\end{align*}
\end{proof}

To recast the remaining entries of $\frL$ in \eqref{Loperator1} to pseudodifferential form, we compute 
\[
\p_yf=\p_y\left(\frac{\sqrt{X'}\,f}{\sqrt{X'}}\right)\,=\,\frac{1}{\sqrt{X'}}\left(\p_y-\frac12\frac{X''}{X'}\right)(\sqrt{X'}\,f)
\,=\,\Op\left((y,\eta)\mapsto \i\eta-\frac12\frac{d'}{d}\right)(f)\,.
\]
As a consequence the operator $\frL$ defined in \eqref{Loperator1} may be expressed as
\be 
 \label{Loperator2}\frL =\Op\left((y,\eta)\mapsto\bp c\,\left(\i\eta+\frac{d'(y)}{2d(y)}\right)&b_{\rm DN}(y,\eta)\\-w(y)&c\,\left(\i \eta-\frac{d'(y)}{2d(y)}\right)
\ep \right)
\ee 
with quantization in the sense of Definition~\ref{def:PDOonR}.

\subsection{The Bloch symbols}
\label{subsec-bloch}

In the present section we introduce the Bloch symbols $\frL_\xi$. The starting point is the observation that with\footnote{As usual for Fourier-type transforms, formulas directly make sense for Schwartz functions, and are then extended by density and duality, using isometry on $L^2$-based spaces.} $f$ defined on $\mR$ is associated $\cB(f)$ defined on $\mR/T\mZ\times\mR$ by 
\be\label{def-blochtran}
\cB(f)(z,\xi)\ :=\ 
\sum_{j\in\mZ} \e^{\i\,j\,\kappa\,z}\ \widehat{f}(\kappa\,j+\xi)
\,=\,\frac{1}{\kappa}\sum_{k\in \mZ} \e^{-\i \xi(z+kT)}f(z+kT)\,,
\ee
where $\widehat{f}$ is the Fourier transform normalized by
\[
\widehat{f}(\eta)\ :=\ \frac{1}{2\pi} 
\int_{\mR} \e^{-\i\,\eta\,y} f(y)\ \d y\,,
\]
and one recovers $f$ from $\cB(f)$ through
\[
f(y)\ =\ \int_{-\frac{\kappa}{2}}^{\frac{\kappa}{2}}\e^{\i\,\xi\,y}\ \cB(f)(y,\xi)\ \d \xi\,.
\]
To make explicit in which sense the transform $\cB$ diagonalizes the action of $\frL$ with respect to the Floquet exponent $\xi$ we find it convenient to introduce a notion of pseudodifferential operator acting on $T$-periodic functions.

For the sake of concision we first set $\mT:=\mR/T\mZ$.

\begin{definition}[Toroidal pseudodifferential operators with density]\label{def:toroidal-op}$ $\\
For any $m\in\mR\cup\{-\infty\}$, we denote $S^m(\mT\times\mR)$ the set of symbols in $S^m(\mR^2)$ that are $T$-periodic in the spatial variable $y$.\\
With any $b\in S^m(\mT\times\mR)$, $m\in\mR\cup\{-\infty\}$, we may associate an operator, denoted either $\Op_{\kappa,X,{\rm per}}(b)$ or simply $\Op_{\rm per}(b)$, acting on $T$-periodic functions through
\be \label{pseudo-T}
\Op_{\rm per}(b)(f)(y)
:= \f{1}{\sqrt{X'(y)}}\sum_{j\in\mZ}\frac{1}{T}\int_0^T \e^{i\kappa j(y-z)} b(y,\kappa j) f(z)\sqrt{X'(z)}\,\d z\,.
\ee
The space of all such operators is denoted
\[
\Psi^m(\mT):=\left\{\Op_{\rm per}(b)\,;\, b\in S^m(\mT\times\mR)\right\}.
\]
Moreover with any $b\in S^m(\mT\times\mR)$, $m\in\mR\cup\{-\infty\}$, and $\xi\in\mR$, we denote either $\Op_{\kappa,X,{\rm per},\xi}(b)$ or simply $\Op_{{\rm per},\xi}(b)$, a $\xi$-shifted version defined by 
\be \label{pseudo-T-xi}
\Op_{{\rm per},\xi}(b):=\Op_{\rm per}(b(\cdot,\cdot+\xi))\,.
\ee
\end{definition}

The operator $\Op_{\rm per}(b)$ depends on $b$ in a highly non injective way since it only depends on $b_{|\mT\times \kappa\mZ}$. Yet the symbols of toroidal pseudodifferential operators we consider naturally arise in this form. Incidentally we point out that there is no loss of generality in doing so since it is always possible to perform the underlying extension and that this is indeed useful in practice; see \cite[Section~4.5]{RT_torus}.

We also provide elements of toroidal pseudodifferential calculus with density in Appendix~\ref{Pseudo}.

A straightforward computation gives
\[
\cB(\Op(b)(f))(\cdot,\xi)\,=\,\Op_{{\rm per},\xi}(b)\,\cB(f)(\cdot,\xi)\,,
\]
for any $b\in S^m(\mT\times\mR)$, $m\in\mR\cup\{-\infty\}$. When acting on $L^2$-based spaces with an operator of non-characteristic principal symbol, going from this diagonalization to a spectral decomposition follows from a by now classical argument, relying on the isometry of $\cB$ on $L^2$-based spaces and the continuity in $\xi$ of associated resolvent operators. We refer the reader to \cite{Scarpellini} for a detailed analysis and to either \cite[p.30-31]{R} or \cite[Appendix~A.2]{MR} for a short overview of the argument.

As a result,
\[
\sigma(\frL)\,=\,\bigcup_{\xi\in\mR/\kappa\mZ}\sigma(\frL_{\xi}) 
\]
with 
\[
\frL_{\xi}\,:=\,\Op_{{\rm per},\xi}\left(
(y,\eta)\mapsto\bp c\,\left(\i\eta+\frac{d'(y)}{2d(y)}\right)&b_{\rm DN}(y,\eta)\\-w(y)&c\,\left(\i \eta-\frac{d'(y)}{2d(y)}\right)
\ep
\right)
\]
acting on $L^2(\mT)\times H^{\frac12}(\mT)$ with domain $H^1(\mT)\times H^{\frac32}(\mT)$. Note that each $\frL_\xi$ has compact resolvents hence its spectrum consists of isolated eigenvalues of finite multiplicity. We point out that indeed $\sigma(\frL_{\xi})$ depends $\kappa$-periodically on $\xi$ since for any $\xi\in\mR$ and $n\in\mZ$, $\frL_{\xi+n\kappa}$ and $\frL_\xi$ are conjugated through 
\[
\frL_{\xi+n\kappa}f\,=\,\e^{-\i\,n\,\kappa\,\cdot}\,\frL_\xi\,(\e^{\i\,n\,\kappa\,\cdot}\,f)\,.
\]

On a related note, let us observe that if some operators $B_\xi$, $\xi\in\mR$, arise as $\Op_{{\rm per},\xi}(b)$ for some $b\in S^m(\mT\times\mR)$, $m\in\mR\cup\{-\infty\}$, one may recover $b$ by setting for $j\in\mZ$ and $\xi\in\mR$
\be\label{recover-symbol}
b(y,\kappa\,j+\xi):=\sqrt{X'(y)}\,\e^{-\i \kappa j\,y}\,B_\xi\left(\frac{\e^{\i \kappa j\,\cdot}}{\sqrt{X'}}\right)(y)\,.
\ee
The consistency of the latter is ensured by the fact that such a family of operators satisfies for any $\xi\in\mR$ and $n\in\mZ$,
\be\label{xi-algebra}
B_{\xi+n\kappa} f\,=\,\e^{-\i\,n\,\kappa\,\cdot}\,B_\xi\,(\e^{\i\,n\,\kappa\,\cdot}\,f)\,.
\ee
This is the only algebraic\footnote{We do not detail the obvious analytic constraints.} obstruction to possess a $\xi$-shifted pseudodifferential representation.

\subsection{Hamiltonian Structure}\label{s:Ham}

The Bloch symbols inherit some symmetries from the initial Hamiltonian structure. Explicitly 
\be\label{Hamiltonian}
\frL_\xi\,=\,\cJ\cA_\xi\,,
\ee
with 
\begin{align*}
\cJ&:=\bp 0&-\Id\\ \Id&0\ep\,,&
\cA_\xi:=&\,\Op_{{\rm per},\xi}
\left(
(y,\eta)\mapsto\bp -w(y)&c\,\left(\i \eta-\frac{d'(y)}{2d(y)}\right)\\
-c\,\left(\i\eta+\frac{d'(y)}{2d(y)}\right)&-b_{\rm DN}(y,\eta)
\ep
\right)\,.
\end{align*}
The operator $\cJ$ (resp. $\cA_\xi$) may be thought as a skew-adjoint (resp. self-adjoint) operator on $L^2(\mT;X'(y)\d y)^2$. The self-adjointness may be derived from the original symmetries of the initial Hamiltonian formulation (as for $X^{\#} G[0_{\mR}]Y^{\#}$ in the proof of Proposition~\ref{DN-pseudo-representation}).

Since $\frL_\xi$ acts on $L^2(\mT)\times H^{\frac12}(\mT)$ (and not on $L^2(\mT)^2$), those symmetries are not immediately in force. There are at least two ways to bypass this apparent difficulty. On the one hand one may rely on the fact that $\frL_\xi$ has compact smoothing resolvents to deduce that the spectrum of $\frL_\xi$ is essentially independent of the functional choice and thus consider $\frL_\xi$ as acting on $L^2(\mT)^2$. This argument is used almost systematically, including in \cite{JRSY-cmp}. When doing so, the key observation is that the adjoint of $\frL_\xi$ on $L^2(\mT;X'(y)\d y)^2$ is directly seen to be $-\cA_\xi\,\cJ=-\cJ^{-1}\,\frL_\xi\,\cJ$. An immediate consequence is that the spectrum of $\frL_\xi$ is symmetric with respect to the imaginary axis. A deeper consequence is that if $\vp_1(\cdot,\xi)$, $\cdots$, $\vp_N(\cdot,\xi)$ span a spectral subspace of $\frL_\xi$ associated with a set of eigenvalues symmetric with respect to the imaginary axis, then $-\i\cJ^{-1}\vp_1(\cdot,\xi)$, $\cdots$, $-\i\cJ^{-1}\vp_N(\cdot,\xi)$ span the associated spectral subspace of its $L^2(\mT;X'(y)\d y)^2$ adjoint. Thus, if $\psi_1(\cdot,\xi)$, $\cdots$, $\psi_N(\cdot,\xi)$ are linear combinations of $\vp_1(\cdot,\xi)$, $\cdots$, $\vp_N(\cdot,\xi)$ diagonalizing the symmetric quadratic form $\langle -\i\cJ^{-1}\cdot;\cdot\rangle_{L^2(X'(y)\d y)}$ in the sense that for some nonzero real $\gamma_1(\xi)$, $\cdots$, $\gamma_N(\xi)$,
\[
\langle -\i\cJ^{-1}\psi_j(\cdot,\xi);\psi_\ell(\cdot,\xi)\rangle_{L^2(X'(y)\d y)}
=\delta_{j,\ell}\,\gamma_\ell(\xi)
\]
then the action of $\frL_\xi$ on this spectral subspace is given in the basis $\psi_1(\cdot,\xi)$, $\cdots$, $\psi_N(\cdot,\xi)$ by the matrix
\[
\left(\frac{1}{\gamma_j(\xi)}\langle -\i\cJ^{-1}\psi_j(\cdot,\xi);\frL_\xi\psi_\ell(\cdot,\xi)\rangle_{L^2(X'(y)\d y)}\right)_{j,\ell}
\,=\,
\left(\frac{-\i}{\gamma_j(\xi)}\langle \psi_j(\cdot,\xi);\cA_\xi\psi_\ell(\cdot,\xi)\rangle_{L^2(X'(y)\d y)}\right)_{j,\ell}
\,.
\]
This is precisely the structure used in the part of the proof of Theorems~\ref{thm-main} and~\ref{thm-shape} described as {\bf Step 6} in Section~\ref{sec:outline}.

Let us show now another way to derive the same conclusions without changing the underlying functional space. To begin with let $\Sigma$ be the invertible self-adjoint operator\footnote{It is explicitly given by $\Sigma (\widetilde{W}_1,\widetilde{W}_2):=\left(\frac{1}{X'}\widetilde{W}_1,\frac{1}{X'}(1+|\p_y|)\widetilde{W}_2\right)$ but its exact shape is irrelevant.} on $L^2(\mT;X'(y)\d y)^2$ associated with the quadratic form $\langle\cdot;\cdot\rangle_{L^2\times H^{\frac12}}$ by the Friedrichs extension process. By design,
\[
\langle\psi;\vp\rangle_{L^2\times H^{\frac12}}\,=\,
\langle \psi;\Sigma\vp\rangle_{L^2(X'(y)\d y)}\,.
\]
Then the adjoint of $\frL_\xi$ on $L^2(\mT)\times H^{\frac12}(\mT)$ is computed to be $-\Sigma^{-1}\cA_\xi\,\cJ\Sigma=-(\cJ\Sigma)^{-1}\,\frL_\xi\,\cJ\Sigma$. This recovers immediately the symmetry with respect to the imaginary axis. Moreover the quadratic form to diagonalize is identical to the one introduced above since 
\[
\langle -\i(\cJ\Sigma)^{-1}\psi;\vp\rangle_{L^2\times H^{\frac12}}
=\langle -\i\cJ^{-1}\psi;\vp\rangle_{L^2(X'(y)\d y)}\,.
\]
Likewise the resulting matrix is unaltered since 
\[
\langle -\i(\cJ\Sigma)^{-1}\psi;\frL_\xi\vp\rangle_{L^2\times H^{\frac12}}
\,=\,-\i\langle \psi;\cA_\xi\vp\rangle_{L^2(X'(y)\d y)}\,.
\]
Hence the claim.

\section{Leading-order reduction by conjugation}\label{sec:conjugation}

In this section we identify in $\frL_\xi$ a leading-order part $\cL^{\rm app}_\xi$ that is conjugated to a constant-coefficient operator $\cL^{\rm cst}_\xi$. The process shares many similarities with the construction of parametrices; see for example \cite[Chapter~7, Section~13]{Taylor-book-P2}.

\subsection{Approximate diagonalization}\label{sec-diagonal}

We begin with the almost diagonalization. This corresponds to {\bf Step 1} in Section~\ref{sec:outline}. It is carried out successively by transforming symbols of $\xi$-shifted toroidal operators. In particular, the Floquet $\xi$ plays a passive role and, thanks to the pseudodifferential calculus, computations are mostly of linear algebraic nature. In this sense they are parallel to those carried out for local operators on the associated spectral dynamics reformulations; see for instance \cite{JNRYZ,ARS-KdV}. 

As a preliminary, from Proposition~\ref{DN-pseudo-representation} we deduce that the $\xi$-shifted symbol of $\frL_\xi$ expands as 
\begin{align*}
(y,\eta)\mapsto\,\bp \i c\,\eta &\frac{c \,\eta\tanh(\eta)}{d(y)}\\0&\i c\,\eta\ep\,+\bp \frac{c\,d'(y)}{2d(y)}&\f{\i c\,d'(y)\tanh(\eta)}{2d(y)^2}\\-w(y)& -\frac{c\,d'(y)}{2d(y)}\ep+\bp 0&r\\0&0\ep\,, 
\qquad r\in S^{-\infty}(\mT\times\mR).
\end{align*}

Before starting the actual computations, let us introduce a one-parameter Japanese bracket: for $J>0$, $\langle\cdot\rangle_J$ is defined by
\be \label{def:a}
\langle \eta\rangle_J:=(J^2+|\eta|^2)^{\f12}
\ee
Note that for any $m\in\mR$, $\langle\cdot\rangle_J^m\in S^{m}(\mT\times\mR)$. The parameter $J$ is intended to be taken sufficiently large (at a finite number of places). For the sake of concision, we drop the specification of domains on the space of symbols, amplitudes, operators, \emph{etc.} In particular, we shall write $b_1=b_2+S^m$ to mean that $b_1=b_2+r_{1,2}$ for some $r_{1,2}\in S^m(\mT\times \mR)$, and likewise for operators. 

As described in Section~\ref{sec:outline}, we begin by balancing the orders of the off-diagonal terms. The $\xi$-quantization of the elliptic symbol $(y,\eta)\mapsto \sqrt{c^{-1}d(y)\,}\,\langle \eta\rangle_J^{-\f12}\in  S^{-\f{1}{2}}$ is readily checked to be invertible and the $\xi$-symbol of its inverse expands as
\[
(y,\eta)\mapsto\sqrt{\f{c}{d(y)}}\,\langle \eta\rangle_J^{\f12}+\f{\i d'(y)}{4d(y)}\sqrt{\f{c}{d(y)}}\tanh(\eta)\langle \eta\rangle_J^{-\f12}+ S^{-\f32}.
\]
Correspondingly the operator
\be \label{def:T1}
\cT_{1,\xi}:=\Op_{{\rm per},\xi}\left((y,\eta)\mapsto{\diag}\left(1,\sqrt{\frac{d(y)}{c}\,}\,\langle \eta\rangle_J^{-\f12}\right)\right)
\ee 
is equally invertible and a straightforward computation shows that the $\xi$-symbol of $\cT_{1,\xi}^{-1}\frL_{\xi}\,\cT_{1,\xi}$ expands as
\begin{align}\label{diagonalization1}
(y,\eta)&\mapsto
\i c\,\I_2 \eta
+\sqrt{\frac{c}{d(y)}\,}\bp0&1\\-w(y)&0\ep \frac{\eta}{\langle \eta\rangle_J^{\f12}} \tanh(\eta)
+\frac{c\,d'(y)}{2d(y)}\bp 1&0\\0&0\ep\,\\
&\qquad
+\frac{\i w(y)}{2}\sqrt{\frac{c}{d(y)}\,}\bp 0 &0 \\ \frac{w'(y)}{w(y)}-\f{d'(y)}{2d(y)}& 0 \ep \tanh(\eta) \langle \eta\rangle_J^{-\f12}+S^{-1}. \nonumber
\end{align}
Note that $\cT_{1,\xi}^{-1}\frL_{\xi}\cT_{1,\xi}$ and the subsequent operators appearing below act on $L^2(\mT)^2$ whereas $\frL_\xi$ acts on $L^2(\mT)\times H^{\frac12}(\mT)$. 

The next stage diagonalizes the subprincipal part, of order $\f12$. Let
\be\label{def:T2}
\cT_{2}:=\Op_{{\rm per},\xi}\left((y,\eta)\mapsto
\bp1 & 1\\\i \sqrt{w(y)}&-\i \sqrt{w(y)}\ep\right)
\ee
and note that $\cT_2$ is independent of $\xi$ and is simply the operator of multiplication by its symbol so that, in particular, it is explicitly invertible with
\[
\cT_{2}^{-1}=\Op_{{\rm per},\xi}\left((y,\eta)\mapsto
\f{1}{2}\bp 1& -\f{\i}{\sqrt{w(y)}}\\1& \f{\i}{\sqrt{w(y)} }\ep\right). 
\]
The $\xi$-symbol of $(\cT_{1,\xi}\cT_2)^{-1}\frL_{\xi}\cT_{1,\xi}\cT_2$ expands as
\begin{align} \label{diagonalization2}
(y,\eta)&\mapsto
\i c\,\I_2\, \eta+\i c \,\diag\left(\alpha_{\f{1}{2}}(y),-\alpha_{\f{1}{2}}(y)\right)\frac{\eta}{\langle \eta\rangle_J^{\f12}} \tanh(\eta)\\\nonumber
&\quad+c\bp \alpha_0(y)&\frac{d'(y)}{4d(y)} - \frac{w'(y)}{4w(y)}\\\frac{d'(y)}{4d(y)} - \frac{w'(y)}{4w(y)}&\alpha_0(y)\ep\\
&\quad+\sqrt{\frac{cw(y)}{d(y)}}\bp -\f{d'(y)}{8d(y)} +\f{3w'(y)}{8w(y)}&-\f{d'(y)}{8d(y)}+\f{w'(y)}{8w(y)}  \\ \f{d'(y)}{8d(y)}-\f{w'(y)}{8w(y)}& \f{d'(y)}{8d(y)}-\f{3w'(y)}{8w(y)}\ep \tanh(\eta)\langle \eta\rangle_J^{-\f12}+  S^{-1}.  
\nonumber
\end{align}
where
\begin{align}\label{concise-1}
\alpha_{\f{1}{2}}(y)&:=\sqrt{\frac{w(y)}{ cd(y)}}\,,&
\alpha_{0}(y)&:=\frac{d'(y)}{4d(y)} + \frac{w'(y)}{4w(y)}\,.
\end{align}
At this stage one observes a gap of order $\f12$. This is sufficient to conclude that one may perform an almost diagonalization to arbitrarily negative order (by gaining $(-\f12)$-order at each stage).  
To control the separation between consecutive values of symbols restricted to $\eta\in \xi+\kappa\mZ$, we need to perform the almost diagonalization explicitly up to order $-\f12$.

To begin this process we introduce 
\begin{align}\label{def:T3}
\cT_{3,\xi}&:=\Op_{{\rm per},\xi}\left((y,\eta)\mapsto\I_2+\sigma_3(y)\langle \eta\rangle_J^{-\f12}\right)\,,&
\sigma_3
:=\frac{\i}{8}\sqrt{\frac{c\,d}{w}}\left(\frac{d'}{d} -\frac{w'}{w}\right)\bp0&1\\-1&0\ep\,.
\end{align}
Choosing $J$ large enough enforces the invertibility of $\cT_{3,\xi}$ on $L^2(\mT;X'(y)\d y)^2$, uniformly in $\xi$, with an inverse obtained by a convergent Neumann series. Invertibility on all Sobolev spaces then follows by elliptic regularity and the Fredholm alternative. Then the $\xi$-symbol of its inverse expands as
\[
(y,\eta)\mapsto
\I_2-\sigma_3(y)\langle \eta\rangle_J^{-\f12}+\sigma_3(y)^2\langle \eta\rangle_J^{-1}-\sigma_3(y)^3\langle \eta\rangle_J^{-\f32}+ S^{-2}.
\]
We then compute that the $\xi$-symbol of $(\cT_{1,\xi}\cT_2\cT_{3,\xi})^{-1}\frL_\xi\cT_{1,\xi}\cT_2\cT_{3,\xi}$ expands as 
\begin{align} \label{diagonalization3}
(y,\eta)&\mapsto
\i c\,\I_2\, \eta+\i c \,\diag\left(\alpha_{\f{1}{2}}(y),-\alpha_{\f{1}{2}}(y)\right)\frac{\eta}{\langle \eta\rangle_J^{\f12}} \tanh(\eta)
+c \,\diag\left(\alpha_0(y),\alpha_0(y)\right)
\\\nonumber
&\quad+\,c\,\bp \alpha_{-\f{1}{2}}(y,\eta)&m_{2,-\f{1}{2}}(y,\eta)\\-m_{2,-\f{1}{2}}(y,\eta)&-\alpha_{-\f{1}{2}}(y,\eta)\ep\langle \eta\rangle_J^{-\f12}+ S^{-1},
\end{align}
where 
\ba\label{defm2m1o2}
\alpha_{-\f{1}{2}}(y,\eta)
:=\frac{1}{32}\sqrt{\frac{c\,d(y)}{w(y)}}&\left(
-\i\left(\frac{w'(y)}{w(y)}-\frac{d'(y)}{d(y)}\right)^2
+\frac{4w(y)}{c\,d(y)}\tanh(\eta)\left(3\frac{w'(y)}{w(y)}-\frac{d'(y)}{d(y)}\right)
\right)\,,\\
m_{2,-\f{1}{2}}(y,\eta):=\,\frac{1}{16}\sqrt{\frac{c\,d(y)}{w(y)}}&\Bigg(
-\i\left(\frac{d'(y)^2}{d(y)^2}-3\frac{w'(y)^2}{w(y)^2}-2\frac{d''(y)}{d(y)}+2\frac{w''(y)}{w(y)}+2\frac{d'(y)}{d(y)}\frac{w'(y)}{w(y)}\right)\\
&\quad+2\tanh(\eta)\frac{w(y)}{c\,d(y)}\left(-\frac{d'(y)}{d(y)}
+\frac{w'(y)}{w(y)}\right)\Bigg)\,.
\ea 

To diagonalize further, we set 
\begin{align}\label{def:T4}
\cT_{4,\xi}&:=\Op_{{\rm per},\xi}\left((y,\eta)\mapsto\I_2+ \sigma_4(y,\eta)\langle\eta\rangle_J^{-1} \right)\,,&\sigma_4(y,\eta):=\frac{\i}{2}\sqrt{\frac{c\,d(y)}{w(y)}}m_{2,-\f{1}{2}}(y,\eta)\bp0&1\\1&0\ep\,.
\end{align}
Similarly, $\cT_{4,\xi}$ is invertible if $J$ is sufficiently large and its inverse is given by a convergent Neumann series. Eventually, by setting
\begin{align}\label{def-cTxi}
\cT_{\xi}&:=\cT_{1,\xi}\cT_{2}\cT_{3,\xi}\cT_{4,\xi}\,,&
\cL_{\xi}&:=\cT_{\xi}^{-1}\frL_{\xi}\cT_{\xi}\,,
\end{align}
we obtain an operator $\cL_{\xi}$ acting on $L^2(\mT)^2$ in {\it almost} diagonal form
\begin{align}\label{transformedop}
\cL_{\xi}&=\diag\left(\cL_{\xi}^+,\cL_{\xi}^-\right) +\cR_{\xi}^1\,,&
\cL_{\xi}^\pm&:=\Op_{{\rm per},\xi}\left(\Lambda^\pm\right)\,,&
\cR_{\xi}^1&\in \Psi^{-1}\,,
\end{align}
where 
\ba\label{concise1}
\Lambda^\pm(y,\eta)&:=
c\left(\i \eta \pm \i\alpha_{\f{1}{2}}(y)\frac{\eta}{\langle\eta\rangle_J^{\f12}}\tanh(\eta)
+\alpha_{0}(y)\pm\alpha_{-\f{1}{2}}(y,\eta)\langle\eta\rangle_J^{-\f12}\right)\,.
\ea
\begin{remark}\label{rmk:highdiag}
Since the diagonal symbols $\Lambda^+$ and $\Lambda^-$ are
separated at high frequencies by a quantity of order $1/2$,
the off-diagonal elimination performed above can be pursued
up to arbitrary negative order. 
\end{remark}

\subsection{Approximate conjugation to a constant-coefficient operator}\label{sec:constant}

The aim of this subsection is to introduce transformations that convert the principal scalar operators $\cL_\xi^\pm$ into {\it almost} constant-coefficient operators. This is described as {\bf Step 2} in Section~\ref{sec:outline}.

It can be achieved by using a form of the Egorov theorem to provide a symbolic generalization of the Floquet theory for ODEs. For this purpose, we first need the following result, which states that conjugating a $\xi$-shifted toroidal pseudodifferential operator by the Schr\"odinger group generated by a suitable $\xi$-shifted toroidal pseudodifferential operator of order $\f12$ yields another $\xi$-shifted toroidal pseudodifferential operator of the same order.

\begin{proposition}\label{lem-Egorov}
Let $\Gamma\in S^{\f12}(\mT\times\mR)$ possess an expansion in homogeneous symbols of half-integer orders and have a real-valued principal part and $m\in\mR\cup \{-\infty\}$, $p\in S^m(\mT\times\mR)$.\\
Then for any $\sigma\in\mR$ there exists $p_\sigma \in S^m(\mT\times\mR)$ such that for any $\xi\in\mR$, with
\begin{align*}
A_\xi&:=\Op_{{\rm per},\xi}(\Gamma)\,,&
P_\xi&:=\Op_{{\rm per},\xi}(p)\,,
\end{align*}
there holds
\begin{align*}
\e^{-\i \sigma A_\xi} P_\xi \, \e^{\i \sigma A_\xi}\,=\,\Op_{{\rm per},\xi}(p_\sigma)\,,
\end{align*}
where $(\e^{\i \tau A_\xi})_{\tau\in\mR}$ denotes the $C^0$-group generated by $\i A_\xi$. Moreover if $p$ possesses an expansion in homogeneous symbols of half-integer orders so does $p_\sigma$ for every $\sigma\in\mR$.  
\end{proposition}

This result is a minor variant of the classical Egorov theorem; see, for instance, \cite[Chapter~7, Theorem 8.1]{Taylor-book-P2}. Actually, the present situation is slightly simpler than the classical case which assumes $\Gamma\in S^1$ and essentially deals with conjugation with Fourier Integral Operators, since when, as here, $\Gamma$ has order less than $1$ the Schr\"odinger operator is an exotic\footnote{The required class of symbols is not the one introduced here $S^m=S^m_{1,0}$. But it fits into the more general H\"ormander classes $S^m_{\rho,\delta}$, $0\leq \delta\leq\rho\leq 1$, the case $\rho=\delta$ being harder to handle than the case $\delta<\rho$; see for instance \cite{Taylor-PDObook}. In our case, $\e^{\i \sigma A_\xi}$ admits a $\xi$-shifted symbol in the exotic class $S^{0}_{\f12,\f12}$; see the proof of Proposition~\ref{lem-Pmodes} and Lemma~\ref{l:h-loc} for related estimates, in disguise.} pseudodifferential operator and the result follows from exotic pseudodifferential calculus. For the sake of completeness, we provide a direct short proof in Appendix~\ref{appen-Egorov}.

Let us recall that $\cL_{\xi}^{\pm}=\Op_{{\rm per},\xi} \left(\Lambda^{\pm}\right)\in \Psi^1$ and define
\ba\label{def:A_xi}
A_{\xi}^{\pm}&:=\Op_{{\rm per},\xi}\left(\Gamma^{\pm}\right)\,,& \Gamma^{\pm}(y,\eta)&:=\Gamma_{\f{1}{2}}^{\pm}(y,\eta)+\Gamma_{0}^{\pm}(y,\eta)\,,\\
\Gamma_{\f{1}{2}}^\pm(y,\eta)&:=\beta_{\f{1}{2}}^\pm(y)\frac{\eta}{\langle \eta\rangle_J^{\f12}}\tanh(\eta)\,,& \Gamma_0^\pm(y,\eta)&:=\beta_{0}^\pm\big(y, \eta\big)+  \beta_{-\f{1}{2}}^\pm(y,\eta)\langle \eta\rangle_J^{-\f12},
\ea
where $\beta_{\f{1}{2}}^\pm,\beta_0^{\pm},\beta_{-\f{1}{2}}^\pm\in S^0$ are to be determined with $\beta_{\f{1}{2}}^\pm$ real-valued. This fits the framework of Proposition~\ref{lem-Egorov}.

We are interested in the expansion of the $\xi$-shifted symbol of $\e^{-\i A_{\xi}^{\pm}} \cL_{\xi}^{\pm} \, \e^{\i A_{\xi}^{\pm}}$ up to order $-1/2$. The starting point is  
\begin{align*}
\e^{-\i A_{\xi}^{\pm}} \cL_{\xi}^{\pm} \, \e^{\i A_{\xi}^{\pm}} = \cL_{\xi}^{\pm}
&-\i \ad_{A_{\xi}^{\pm}}(\cL_{\xi}^{\pm})-\f{1}{2}\,\ad_{A_{\xi}^{\pm}}^2(\cL_{\xi}^{\pm})+\f{\i}{6} \ad_{A_{\xi}^{\pm}}^3(\cL_{\xi}^{\pm})\\
&\quad +\f16 \int_0^1 (1-\sigma)^3 \e^{-\i \sigma A_{\xi}^\pm} \ad_{A_{\xi}^{\pm}}^4(\cL_\xi^{\pm}) \e^{\i \sigma A_{\xi}^\pm} \d \sigma\,,
\end{align*} 
where $\ad_{B}(C):=[B,C]=BC-CB$, which arises from iterating the Duhamel formula. Note that each application of $\ad_{A_{\xi}^{\pm}}$ reduces the symbolic order by $1/2$. From the composition formula \eqref{asymptotic_expansion}, we deduce that the $\xi$-shifted symbol of $\e^{-\i A_{\xi}^{\pm}} \cL_{\xi}^{\pm} \, \e^{\i A_{\xi}^{\pm}}$ expands as
\begin{align*}
(y,\eta)\mapsto
\i c \left(
\,\eta+\left((\beta_{\f{1}{2}}^\pm)'\pm\alpha_{\f{1}{2}}\right)(y)\frac{\eta}{\langle\eta\rangle_J^{\f12}}\tanh(\eta)
\;+\left((\beta_{0}^\pm)'-\tilde{\alpha}_{0}^{\pm} \right)(y,\eta)+ \left((\beta_{-\f{1}{2}}^\pm)'-\tilde{\alpha}_{-\f{1}{2}}^\pm\right)(y,\eta)\langle\eta\rangle_J^{-\f12}\right)+  S^{-1} 
\end{align*}
where 
\begin{align*}
\tilde{\alpha}_0^{\pm}&(y,\eta)=\i \alpha_0(y)- \tanh(\eta)\left(  \f14((\beta_{\f{1}{2}}^\pm)')^2 - \f14\beta_{\f{1}{2}}^\pm(\beta_{\f{1}{2}}^\pm)''\pm \f{1}{2}(\beta_{\f{1}{2}}^\pm)' \alpha_{\f{1}{2}}\mp \f{1}{2} \beta_{\f{1}{2}}^\pm \alpha_{\f{1}{2}}' \right)(y),\\
\tilde{\alpha}_{-\f{1}{2}}^\pm&(y,\eta)=\pm\, \i \alpha_{-\f{1}{2}}(y,\eta)+\left(\f{1}{24}\beta_{\f{1}{2}}^\pm (\beta_{\f{1}{2}}^\pm)' (\beta_{\f{1}{2}}^\pm)''- \f{1}{24}(\beta_{\f{1}{2}}^\pm)^2 (\beta_{\f{1}{2}}^\pm)''' \mp \f18(\beta_{\f{1}{2}}^\pm)^2\alpha_{\f{1}{2}}''  \pm \f18\beta_{\f{1}{2}}^\pm(\beta_{\f{1}{2}}^\pm)''\alpha_{\f{1}{2}}\right)(y)\\
&+ \tanh(\eta)\left(\f14\beta_{\f{1}{2}}^{\pm}(y)(\beta_0^{\pm})''(y,\eta)-\f14(\beta_{\f{1}{2}}^{\pm})'(y)(\beta_0^{\pm})'(y,\eta)\mp \f{1}{2}(\beta_0^\pm)'(y,\eta)\alpha_{\f{1}{2}}(y)- \f{1}{2}\i\beta_{\f{1}{2}}^\pm(y)\alpha_0'(y)\right)\,,
\end{align*}
and ${}'$ denotes $\p_y$.

At this stage one may proceed on symbols as in the standard proof of classical Floquet theory for ODEs. For the sake of concision in the corresponding computations, we introduce notation $\avg_T(f)$ or simply $\avg(f)$ for the average over a periodic cell of a $T$-periodic function $f$,
\be \label{average}
\avg(f):=\f1T \int_0^T f(z)\,\d z\,.
\ee 
We now successively choose $\beta_{\f{1}{2}}^\pm, \beta_0^{\pm}, \beta_{-\f{1}{2}}^\pm$ to homogenize coefficients. To begin with, we define
\begin{align}\label{def:Cp12}
\beta_{\f{1}{2}}^\pm(y)&:=\pm \int_0^y\left(\avg(\alpha_{\f{1}{2}})-\alpha_{\f{1}{2}}(z)\right)\,\d z\,,&
C_{\f12}&:=\avg(\alpha_{\f{1}{2}})\in(0,\infty)\,,
\end{align}
which enforces
\[
(\beta_{\f{1}{2}}^\pm)'(y)\pm\alpha_{\f{1}{2}}(y)\equiv\pm C_{\f{1}{2}}\,.
\] 
With $\beta_{\f{1}{2}}^\pm$ defined, we set 
\begin{align}\label{beta0pm}
\beta_0^{\pm}(y,\eta):=\int_0^y\left(\tilde{\alpha}_0^{\pm}(z,\eta)-\avg(\tilde{\alpha}_0^{\pm}(\cdot,\eta))\right)\, \d z\,,
    \end{align}
so that $(\beta_{0}^\pm)'(y,\eta)-\tilde{\alpha}_{0}^{\pm}(y,\eta)\equiv-\avg(\tilde{\alpha}_0^{\pm}(\cdot,\eta))$. Since by \eqref{def:Cp12} 
\[
\f14((\beta_{\f{1}{2}}^\pm)')^2 - \f14\beta_{\f{1}{2}}^\pm(\beta_{\f{1}{2}}^\pm)''\pm \f{1}{2}\alpha_{\f{1}{2}}(\beta_{\f{1}{2}}^\pm)' \mp \f{1}{2} \beta_{\f{1}{2}}^\pm \alpha_{\f{1}{2}}'  
=\f{1}{2}\big(\avg(\alpha_{\f{1}{2}})^2-\alpha_{\f{1}{2}}^2\big)
-\frac{1}{4}\Big(\beta_{\f{1}{2}}^\pm\big((\beta_{\f{1}{2}}^\pm)'\pm 2\alpha_{\f{1}{2}}\big)\Big)'
\]
and by \eqref{concise-1} $\avg(\alpha_0)=0$, we may deduce
\begin{align} \label{def:C0}
-\avg(\tilde{\alpha}_0^{\pm}(\cdot,\eta))&=
C_0\tanh(\eta)\,,&
C_0&:=\f{1}{2}\left(\avg(\alpha_{\f{1}{2}})^2-\avg(\alpha_{\f{1}{2}}^2)\right) \in\mR\,.
\end{align}
Finally, we set
\begin{align}\label{def-betamhalf}
\beta_{-\f{1}{2}}^{\pm}(y,\eta)&:=\int_0^y\left(\tilde{\alpha}_{-\f{1}{2}}^{\pm}(z,\eta)-\avg(\tilde{\alpha}_{-\f{1}{2}}^{\pm}(\cdot,\eta))\right)\, \d z\,,
\end{align}
so that $(\beta_{-\f{1}{2}}^\pm)'(y,\eta)-\tilde{\alpha}_{-\f{1}{2}}^{\pm}(y,\eta)\equiv-\avg(\tilde{\alpha}_{-\f{1}{2}}^{\pm}(\cdot,\eta))$. To show that $\avg(\tilde{\alpha}_{-\f{1}{2}}^{\pm}(\cdot,\eta))\in \mathbb{R}$, we compute
\begin{align*}
\int_0^T &\left(\f14\beta_{\f{1}{2}}^{\pm}(z)(\Im \beta_0^{\pm})''(z,\eta)-\f14(\beta_{\f{1}{2}}^{\pm})'(z)(\Im\beta_0^{\pm})'(z,\eta)\mp \f{1}{2}(\Im\beta_0^\pm)'(z,\eta) \alpha_{\f{1}{2}}(z)- \f{1}{2}\beta_{\f{1}{2}}^\pm(z) \alpha_0'(z)\right)\,\d z\\
&=\int_0^T\left(-\f{1}{2} (\beta_{\f{1}{2}}^\pm)'\alpha_0\mp\f{1}{2}\alpha_0\alpha_{\f{1}{2}}-\f{1}{2}\beta_\f{1}{2}^\pm\alpha_0'\right)
=\mp\int_0^T\f12\alpha_0\alpha_{\f12}
=\mp\int_0^T\f14\frac{d'}{d}\sqrt{\frac{w}{c\,d}}
\end{align*}
(by $(\Im\beta_0^\pm)'=\alpha_0$ and integration by parts), thus, by substituting \eqref{defm2m1o2},
\begin{align*}
\int_0^T \Im \tilde{\alpha}_{-\f{1}{2}}^{\pm}(z,\eta)\,\d z
&=\int_0^T \left[\pm\Re\alpha_{-\f{1}{2}}(z,\eta)
\mp \tanh(\eta)\f14\left(\frac{d'}{d}\sqrt{\frac{w}{c\,d}}\right)(z)\right]\,\d z
\\
&=\,\pm\frac{3}{8} \tanh(\eta)   \int_0^T\left(\frac{w'}{w}-\frac{d'}{d}\right)\sqrt{\frac{w}{c\,d}}\,=\,0\,.
\end{align*}
We then compute 
\begin{align*}
-\int_0^T \Re \tilde{\alpha}_{-\f{1}{2}}^{\pm}(z,\eta)\,\d z&\,=\,
\int_0^T\left(- \frac{1}{24}\beta_{\f{1}{2}}^\pm(\beta_{\f{1}{2}}^\pm)'(\beta_{\f{1}{2}}^\pm)''+ \frac{1}{24}(\beta_{\f{1}{2}}^\pm)^2(\beta_{\f{1}{2}}^\pm)'''\pm \frac{1}{8}(\beta_{\f{1}{2}}^\pm)^2\alpha_{\f{1}{2}}'' \mp \frac{1}{8}\beta_{\f{1}{2}}^\pm(\beta_{\f{1}{2}}^\pm)''\alpha_{\f{1}{2}}\right)\\
&\quad\,+\int_0^T\left(\pm\Im \alpha_{-\f{1}{2}}(z,\eta)
+\tanh(\eta)\left(\pm\f{1}{2}\alpha_{\f{1}{2}}(z)+ \f{1}{2}(\beta_{\f{1}{2}}^\pm)'(z)\right)(\Re \beta_0^\pm)'(z,\eta)\,\right)\d z
\end{align*}
and observe that from $(\beta_{0}^\pm)'(y,\eta)-\tilde{\alpha}_{0}^{\pm}(y,\eta)=C_0\tanh(\eta)$ stems 
\[
(\Re\beta_0^\pm)'(y,\eta)=\tanh(\eta)\left(C_0 - \f14((\beta_{\f{1}{2}}^\pm)')^2 + \f14\beta_{\f{1}{2}}^\pm(\beta_{\f{1}{2}}^\pm)''\mp \f{1}{2}(\beta_{\f{1}{2}}^\pm)' \alpha_{\f{1}{2}}\pm \f{1}{2} \beta_{\f{1}{2}}^\pm (\alpha_{\f{1}{2}})'\right)(y)\,.
\]
Hence by further computations we obtain that $-\avg(\tilde{\alpha}_{-\f{1}{2}}^{\pm})=\pm C_{-\f{1}{2}}$ with
\begin{align}\label{def:Cm12}
C_{-\f{1}{2}}&:=\f18 \avg(\alpha_\f{1}{2})^3-\f14\avg(\alpha_\f{1}{2})\avg(\alpha_\f{1}{2}^2)+\f18\avg(\alpha_\f{1}{2}^3)+\avg(\Im \alpha_{-\f{1}{2}})\in \mR\,.
\end{align}

Note that in the organization of computations we have treated $\alpha_{-\f{1}{2}}$,  $\beta_{0}^{\pm}$, $\beta_{-\f{1}{2}}^{\pm}$, $\tilde{\alpha}_{0}^{\pm}$ and $\tilde{\alpha}_{-\f{1}{2}}^{\pm}$ as if they were independent of $\eta$. This is motivated by the fact that they depend on $\eta$ only through $\tanh(\eta)$, thus essentially they depend only on the sign of $\eta$. In particular they are homogeneous of order $0$ up to a $S^{-\infty}$ remainder and correspondingly $\Gamma^\pm$ is of order $1/2$ with an expansion in homogeneous symbols of half-integer orders.

Note that 
\begin{align}\label{betaproperties} -\beta_{\f{1}{2}}^-=\beta_{\f{1}{2}}^+&=:\beta_{\f{1}{2}},&
\beta_0^{+}=\beta_0^{-}&=:\beta_0\,,&
-\beta_{-\f{1}{2}}^-=\beta_{-\f{1}{2}}^+&=:\beta_{-\f{1}{2}}\,,&
\end{align}
and that, as required, $\beta_{\f{1}{2}}$ is real-valued. Consequently, the above choices do meet the requirements of Proposition~\ref{lem-Egorov}. 

Furthermore
\begin{align}\label{def:rpm}
\e^{-\i A_{\xi}^{\pm}} \cL_{\xi}^{\pm} \, \e^{\i A_{\xi}^{\pm}}
&\,=\,\Op_{{\rm per},\xi}\left((y,\eta)\mapsto \Lambda_{{\rm cst}}^\pm(\eta)+r^\pm(y,\eta)\right)\,,&
r^\pm\in S^{-1}\,,
\end{align}
with
\ba\label{def:Lambdacon}
\Lambda_{{\rm cst}}^\pm(\eta):=
\i c\,\left(\eta\pm  C_{\f{1}{2}}\frac{\eta}{\langle\eta\rangle_J^{\f12}}\tanh(\eta)+C_0\tanh(\eta)\pm C_{-\f{1}{2}}\langle\eta\rangle_J^{-\f12}\right)\,.
\ea
Correspondingly we set $\cP_{\xi}:=\diag\big(\cP_\xi^+,\cP_\xi^-\big)$, $\cL^{\rm cst}_{\xi}:= \diag\big(\cL_{{\rm cst},\xi}^+,\cL_{{\rm cst},\xi}^-\big)$, with
\begin{align}\label{def:PNLN0}
\cP_\xi^\pm&:=\e^{\i A_{\xi}^{\pm}},& 
\cL_{{\rm cst},\xi}^\pm&:=\Op_{{\rm per},\xi}\left(\Lambda_{{\rm cst}}^\pm\right).
\end{align}
Therefore $\diag\big(\cL_{\xi}^+,\cL_{\xi}^-\big)=\cL^{\rm app}_{\xi}+\cR_{\xi}^2$ with
\begin{align}\label{concise3}
\cL^{\rm app}_{\xi}&:=\cP_{\xi}\cL^{\rm cst}_{\xi}\cP_{\xi}^{-1}\,,&
\cR_{\xi}^2&:=\cP_{\xi}\,\Op_{{\rm per},\xi}\left(\diag\big( r^+,r^-\big)\right)\cP_{\xi}^{-1}\,.
\end{align}
Note that, by Proposition~\ref{lem-Egorov}, $\cR_{\xi}^2\in\Psi^{-1}$.

Combining with \eqref{transformedop}, we obtain the decomposition
\begin{align}\label{def-cLxi}
\cT_{\xi}^{-1}\frL_{\xi}\cT_{\xi}=\cL_{\xi}&=\cL^{\rm app}_{\xi}+\cR_{\xi}\,,& \text{ with } &&
\cR_{\xi}&:=\cR_{\xi}^1+\cR_{\xi}^2\in \Psi^{-1}\,.
\end{align}

\section{Spectrum of the leading-order operator}\label{sec:spectralanalysis}

The present section is devoted to the spectral analysis of the leading-order operator $\cL^{{\rm app}}_\xi$.

\subsection{Eigenvalues  of $\cL^{{\rm cst}}_\xi$ and $\cL^{{\rm app}}_\xi$} \label{subsec-eigenofconsop}

We begin by studying eigenvalues, as explained in the description of {\bf Step 3} in Section~\ref{sec:outline}. 

Since $\cL^{\rm app}_{\xi}=\cP_{\xi}\cL^{\rm cst}_{\xi}\cP_{\xi}^{-1}$, and $\sqrt{X'}\,\cL^{\rm cst}_{\xi}\,\sqrt{X'}^{-1}$ is genuinely constant-coefficient, it follows directly from Fourier series analysis that the common spectrum of $\cL^{\rm cst}_{\xi}$ and $\cL^{\rm app}_{\xi}$ is given by the eigenvalues
\ba \label{def-spec-cL0}
\lambda_k^{\pm}(\xi):=&\,\Lambda_{\rm cst}^\pm(\eta_{k,\xi})\\
=&\,\i c\left( \eta_{k,\xi}\pm C_{\f{1}{2}}\f{\eta_{k,\xi}\tanh(\eta_{k,\xi})}{\langle\eta_{k,\xi}\rangle_J^{\f12}}+ C_{0} \tanh(\eta_{k,\xi})\pm C_{-\f{1}{2}}\langle\eta_{k,\xi}\rangle_J^{-\f12}\right), \qquad  \eta_{k,\xi}:=\kappa k+\xi,
\ea
parameterized by $k\in\mZ$, with corresponding eigenfunctions of $\lambda_k^{\pm}(\xi)$ for $\cL^{\rm cst}_{\xi}$ and $\cL^{\rm app}_{\xi}$ respectively given by
\begin{align*}
\bp \frac{\e^{\i\kappa k \cdot}}{\sqrt{X'}}\\0\ep\,,&&
\bp 0\\\frac{\e^{\i\kappa k \cdot}}{\sqrt{X'}}\ep\,,&&
\cP_\xi\bp \frac{\e^{\i\kappa k \cdot}}{\sqrt{X'}}\\0\ep\,,&&
\cP_\xi\bp 0\\\frac{\e^{\i\kappa k \cdot}}{\sqrt{X'}}\ep\,.&&
\end{align*}

Our main goal here is to identify a double eigenvalue corresponding to a frequency gap, $\kappa\,\ell$, for any $\ell\in\mN$ sufficiently large. 

Let us first rule out the possibility of a single-branch double eigenvalue in the high-frequency regime. Note that, even if it had existed, such a crossing would have been useless alone since it would have brought a crossing with same-sign Krein signatures. Nevertheless we need, and prove now, a quantitative bound on eigenvalue separation of the leading-order operator so as to prepare the perturbative study leading to the spectral analysis of the original operator. 

\begin{lemma}\label{lem-crossing}
For any $\theta\in(0,1)$, there exists $M_\theta>0$ such that for any $(\eta,\eta')\in\mR^2$ with $|\eta|\geq M_\theta$,
\[
\left|\frac{\Lambda^\pm_{\rm cst}(\eta)-\Lambda^\pm_{\rm cst}(\eta')}{\i c}\right|
\geq \theta\,|\eta-\eta'|\,.
\]
\end{lemma}

\begin{proof}
Pick $\theta\in(0,1)$ and set $\theta'=(1+\theta)/2\in (0,1)$. From $\lim_{\pm\infty} (\Lambda^\pm_{\rm cst})'/\i c=1$, it follows that there exists $K_{\theta}>0$ such that for any $(\eta,\eta')\in\mR^2$
\[
\left|\frac{\Lambda^\pm_{\rm cst}(\eta)-\Lambda^\pm_{\rm cst}(\eta')}{\i c}\right|
\geq \theta'\,|\eta-\eta'|-K_{\theta}\,.
\]
This provides the expected lower bound when $|\eta-\eta'|\geq K_\theta/(\theta'-\theta)=:\eps_\theta$. It is then sufficient to choose $M_\theta$ large enough to guarantee that when $|\eta|\geq M_\theta$, there holds $|(\Lambda^\pm_{\rm cst})'/\i c|\geq \theta$ on $\mR\setminus [-M_\theta+\eps_\theta,M_\theta-\eps_\theta]$.
\end{proof}

Let us now focus on the inter-branch crossings. To do so, we study the existence of a positive real root $\eta_\ell$ of $F(\cdot,\kappa\ell)$ when $\ell\in\mN$ is sufficiently large, where the real-valued map $F$ is defined by
\begin{align}\label{def:Fetaell}
F(\eta,R)&:=\,\frac{\Lambda_{\rm cst}^-(\eta+R)-\Lambda_{\rm cst}^+(\eta)}{\i c}\\\nonumber
&\ =R-C_{\f{1}{2}}\left(\f{\eta\tanh(\eta)}{\langle\eta\rangle_J^{\f12}}+\f{(\eta+R)\tanh(\eta+R)}{\langle\eta+R\rangle_J^{\f12}}
\right)\\\nonumber
&\quad\ +C_{0}\left(\tanh(\eta+R)-\tanh(\eta)\right)-C_{-\f{1}{2}}\left(\langle\eta\rangle_J^{-\f12}+\langle\eta+R\rangle_J^{-\f12}\right)\,.
\end{align}
A direct first examination already gives that necessarily $\eta_\ell$ must be large when $\ell$ is large and furthermore $|\eta_\ell|\sim_{\ell\to\infty} (\kappa\ell)^2/(4C_{\f12}^2)$. This a priori insight is directly used in the proof of the following proposition.

\begin{proposition}\label{prop-crossing}
\begin{enumerate}
\item For any $r'>0$, there exist $R'>0$ and $K'>0$ such that for any $(\eta,\eta')\in\mR^2$ with 
\begin{align*}
\max(\{|\eta|;|\eta'|\})&\geq R'& \textrm{and} &&\Bigg(\eta'\leq \eta&&\textrm{or}&&
\left|\max(\{|\eta|;|\eta'|\})-\frac{|\eta'-\eta|^2}{4 C_{\f12}^2}\right|&\geq r'\,|\eta'-\eta|^2
\Bigg)\,,
\end{align*}
then
\[
\left|\frac{\Lambda^-_{\rm cst}(\eta')-\Lambda^+_{\rm cst}(\eta)}{\i c}\right|
\geq K'\,\max(\{|\eta|^{\f12};|\eta'|^{\f12};|\eta'-\eta|\})\,.
\]
\item There exist positive numbers $r_0$, $R_0$ and $K_0$ and a $C^\infty$ map $\widetilde{\mathfrak{N}}:[0,1/R_0]\to (0,\infty)$ satisfying $\widetilde{\mathfrak{N}}(0)=1/(4C_{\f12}^2)$ such that for any $(\eta,\eta')\in\mR^2$ with
\begin{align*}
\eta'-\eta&\geq R_0& \textrm{and} &&
\left|\max(\{|\eta|;|\eta'|\})-\frac{|\eta'-\eta|^2}{4 C_{\f12}^2}\right|&\leq r_0\,|\eta'-\eta|^2\,,
\end{align*}
then
\begin{align*}
\left|\frac{\Lambda^-_{\rm cst}(\eta')-\Lambda^+_{\rm cst}(\eta)}{\i c}\right|
&\geq K_0\frac{|\min(\{|\eta|;|\eta'|\})-(\eta'-\eta)^2\widetilde{\mathfrak{N}}((\eta'-\eta)^{-1})|}{\min(\{|\eta|^{\f12};|\eta'|^{\f12};|\eta'-\eta|\})}\\
&\qquad\,=\,
K_0\frac{|\max(\{|\eta|;|\eta'|\})-((\eta'-\eta)^2\widetilde{\mathfrak{N}}((\eta'-\eta)^{-1})+\,\eta'-\eta)|}{\min(\{|\eta|^{\f12};|\eta'|^{\f12};|\eta'-\eta|\})}
\,.
\end{align*}
\\
In particular, for any $\ell\in\mN$ satisfying $\kappa\ell \geq R_0$, the map $F(\cdot,\kappa\ell)$ possesses a unique root in $[0,\infty)$, denoted $\eta_\ell$, and, moreover $\eta_\ell=(\kappa\ell)^2\widetilde{\mathfrak{N}}((\kappa\ell)^{-1})$ and
\be\label{etaellasymptotic}
\eta_\ell\stackrel{\ell\to\infty}{=}\frac14 C_{\f12}^{-2}(\kappa\ell)^2-\frac12\kappa\ell+\left(\frac14 C_{\f12}^{2}-2C_{-\f12}C_{\f12}^{-1}\right)+\cO(\ell^{-2})\,.
\ee
\end{enumerate}
\end{proposition}

Note that only item (ii) identifies a suitable crossing. Item (i) is used, as Lemma~\ref{lem-crossing} is, to provide a quantitative control on eigenvalue separation.

\begin{proof}
We split the proof of item (i) in a few steps. To begin with, note that 
\begin{align*}
\left|(\eta'-\eta)-C_{\f12}(|\eta|^{\f12}+|\eta'|^{\f12})\right|&\geq |\eta'-\eta|+C_{\f12}\max(\{|\eta|^{\f12};|\eta'|^{\f12}\})\,,&\!\!\!\!\textrm{if }\quad\eta'\leq\eta\,,\\
\left|(\eta'-\eta)-C_{\f12}(|\eta|^{\f12}+|\eta'|^{\f12})\right|&\geq \frac{C_{\f12}}{2}\max(\{|\eta|^{\f12};|\eta'|^{\f12}\})\,,\qquad\textrm{if }&\!\!\!\!
0\leq \eta'-\eta\leq\frac{C_{\f12}}{2}\max(\{|\eta|^{\f12};|\eta'|^{\f12}\})\,.
\end{align*}
This is sufficient to conclude the claimed bound when $\eta'\leq \eta+\frac{1}{2}C_{\f12}\max(\{|\eta|^{\f12};|\eta'|^{\f12}\})$ when $\max(\{|\eta|;|\eta'|\})$ is large. There remains to treat the case when $\eta'-\eta\geq \frac{1}{2}C_{\f12}\max(\{|\eta|^{\f12};|\eta'|^{\f12}\})$ and the $r'$ lower bound holds. Under these assumptions
\begin{align*}
\left|(\eta'-\eta)-2\,C_{\f12}\max(\{|\eta|^{\f12};|\eta'|^{\f12}\})\right|
&\geq \f45\,C_{\f12}^2r'\,|\eta'-\eta|\,.
\end{align*}
This is sufficient to conclude the proof of item (i) in this final case when $\max(\{|\eta|;|\eta'|\})$ is large.

Note that in the regime of item (ii), $R:=\eta'-\eta\geq0$ and $|\eta|$, $|\eta'|$ and $|\eta'-\eta|^2$ have similar sizes, thus also $\eta$ and $\eta'$ have same sign. By using the symmetry $F(\eta,R)=F(-\eta-R,R)$, we may restrict to the case when $\eta\geq0$. Thus we focus on the case when the pair $(\eta/R^2,R^{-1})$ varies in a neighborhood of $(1/(4C_{\f12}^2),0)$. To carry out such local study we introduce $G$, a $C^\infty$ map on $(0,\infty)\times[0,\infty)$, defined by 
\[
G(\tilde{\eta},\eps):=\begin{cases}
\eps\,F\left(\frac{\tilde{\eta}}{\eps^2},\frac{1}{\eps}\right)&\textrm{ if }\eps>0\\
1-2C_{\f12}\sqrt{\tilde{\eta}}&\textrm{ if }\eps=0
\end{cases}\,.
\]
Then, except for the coefficients in \eqref{etaellasymptotic}, the rest of the proof stems from an application of the Implicit Function Theorem to $G$ based on 
\begin{align*}
G\left(1/(4C_{\f12}^2),0\right)&=0\,,& 
\p_{\tilde{\eta}}G\left(1/(4C_{\f12}^2),0\right)&=-2C_{\f12}^2\neq0\,,& 
\end{align*}
by combining with item (i) with $r':=r_0$ and noticing that the theorem comes with a lower bound of $|G(\widetilde{\eta},\eps)|$ by a multiple of $|\widetilde{\eta}-\widetilde{\mathfrak{N}}(\eps)|$. Expansion~\eqref{etaellasymptotic} is then computed from straightforward Taylor expansions.
\end{proof}

Correspondingly, for $\ell$ sufficiently large, we set
\begin{align}\label{kell_xisell}
\eta_\ell^+&:=\eta_\ell\,,&
\eta_\ell^-&:=\eta_\ell+\kappa\ell\,,&
\sigma_\ell&:=\Im\Lambda_{{\rm cst}}^+(\eta_\ell^+)=\Im\Lambda_{{\rm cst}}^-(\eta_\ell^-)\,,&
\xi_\ell&:=[\eta_\ell]\in\mR/\kappa\mZ\,,
\end{align}
where $[\cdot]$ is used to denote the equivalence class modulo $\kappa\mZ$. Note that from \eqref{etaellasymptotic} one derives
\be
\label{sigma_ell}
\sigma_{\ell}
\stackrel{\ell\to\infty}{=}\f{c}{4}\left(C_{\f{1}{2}}^{-2}(\kappa\ell)^2+4C_{0}-C_{\f{1}{2}}^2-8C_{-\f{1}{2}}C_{\f{1}{2}}^{-1}\right)+\cO(\ell^{-2})\,.
\ee

From Lemma~\ref{lem-crossing} and Proposition~\ref{prop-crossing} stems the following eigenvalue separation.

\begin{corollary}\label{cor-crossing}
There exist positive numbers $\ell_0$, $\iota_0$, $\delta_0$, $\sigma_0$, and $r_0$ such that 
\begin{enumerate}
\item For any $\ell\in\mN$, $\ell\geq\ell_0$, and $\ueta\in [\eta_\ell-\iota_0,\eta_\ell+\iota_0]$, there hold
\begin{align*}
|\Lambda_{{\rm cst}}^+(\ueta)-\i\sigma_\ell|&\leq \frac{\delta_0}{2}\,,&
|\Lambda_{{\rm cst}}^-(\ueta+\kappa\ell)-\i\sigma_\ell|&\leq \frac{\delta_0}{2}\,,&
\end{align*} 
and
\begin{align*}
\min_{\eta\in \ueta+\kappa\mZ\setminus\{0\}}|\Lambda_{{\rm cst}}^+(\eta)-\i\sigma_\ell|
&\geq 2\delta_0\,,&
\min_{\eta\in \ueta+\kappa\mZ\setminus\{\ell\}}|\Lambda_{{\rm cst}}^-(\eta)-\i\sigma_\ell|
&\geq 2\delta_0\,.&
\end{align*}
\item For any $\delta\in(0,\delta_0]$, if $\ueta\in\mR$ and $\sharp\in\{+,-\}$ are such that $\mu=\Lambda_{{\rm cst}}^\sharp(\ueta)$ satisfies
\begin{align*}
\Im(\mu)&\geq \sigma_0\,,&
\mu&\notin\bigcup_{\ell\in\mN\,,\ \ell\geq\ell_0} B_\delta(\i\sigma_\ell)
\end{align*}
then 
\begin{align*}
\min_{(\eta,\flat)\in \ueta+\kappa\mZ\times\{+,-\}\setminus\{(\ueta,\sharp)\}}|\Lambda_{{\rm cst}}^\flat(\eta)-\mu|
&\geq \frac{r_0}{|\mu|^{\f12}}\,\delta\,.&
\end{align*}
\end{enumerate}
\end{corollary}

\subsection{Eigenfunctions of $\cL^{\rm app}_{\xi}$} \label{subsec-eigenfofconsop}
In this subsection, we study the eigenfunctions of $\cL^{\rm app}_\xi$. 
This corresponds to {\bf Step 4} in Section~\ref{sec:outline}. 

Since we are moving from eigenvalues to eigenfunctions, we need to distinguish between real numbers $\xi\in\mR$ and their equivalence class modulo $\kappa\mZ$, $[\xi]\in\mR/\kappa\mZ$. To mitigate the impact on estimates of this difference, we shall use $\xi$-shifted Sobolev norms. Explicitly, for $\tau\in\mR$ and $\xi\in\mR$, we define $\|\cdot\|_{H^\tau_\xi}$ on $H^\tau(\mT)$ by
\begin{align}\label{shifted-norm}
\|u\|_{H_\xi^\tau}
&:=\|Q^\tau_{\xi}\,u\|_{L^2(X'(y)\d y)}\,,&
Q^\tau_\xi&:=\Op_{{\per},\xi}((y,\eta)\mapsto\langle \eta\rangle^{\tau})
\,.
\end{align}
All these norms are equivalent to standard norms on $H^\tau(\mT)$ and this equivalence is locally, but not globally, uniform in $\xi\in\mR$. Our point is that by using that for any $m\in\mZ$ the multiplication by $\e^{\i\kappa m\cdot}$ is unitary on $L^2(X'(y)\d y)$ and the algebraic relations \eqref{xi-algebra} satisfied by $\xi$-shifted quantizations one deduces that for any $\xi\in\mR$, $n\in\mZ$, and $(\tau,\tau')\in\mR^2$,
\[
\|\Op_{{\rm per},\xi+\kappa\,n}(b)\|_{H_{\xi+\kappa\,n}^{\tau}\to H_{\xi+\kappa\,n}^{\tau'}}
\,=\,\|\Op_{{\rm per},\xi}(b)\|_{H_{\xi}^{\tau}\to H_{\xi}^{\tau'}}\,.
\]
Thus $\|\Op_{{\rm per},\xi}(b)\|_{H_{\xi}^{\tau}\to H_{\xi}^{\tau'}}$ depends only on $[\xi]\in\mR/\kappa\mZ$, which varies in a compact space.

It is also at this stage that we shall start the conversion of symbolic expansions into expansions in powers of $\ell$ by applying operators to highly oscillating functions. To encode this, it is convenient to introduce a high-frequency cut-off projector. Explicitly for $\ueta\in\mR$, $r>0$ and $\xi\in\mR$, we set
\be\label{def:Pik}
\pi_\xi^{\ueta,r}:=\Op_{{\rm per},\xi}\left((y,\eta)\mapsto\mathbf{1}_{[-r,r]}(\eta-\ueta)\right)\,.
\ee
Note that we are using here quantization with a nonsmooth symbol. Nevertheless, on the one hand it is straightforward to check that it is well-defined and on the other hand, by using that frequencies on the torus are discrete, one may check that indeed\footnote{But it is not possible to find a single $b\in S^{-\infty}$ (depending on $\ueta$ and $r$) such that $\pi_\xi^{\ueta,r}=\Op_{{\rm per},\xi}(b)$ for any $\xi\in\mR$. However it is possible to split $\mR$ into a finite number of parts on which this holds.} $\pi_\xi^{\ueta,r}\in \Psi^{-\infty}$. The point here is that a cheap Bernstein inequality holds: for any $\theta\in(0,1)$ and $\tau'\in\mR$ there exists $K_{\theta,\tau'}$ such that for any $\tau\in\mR$, $\ueta\in (0,\infty)$, $\xi\in\mR$ and $u\in H^\tau (\mT)$
\begin{align}\label{HF-bound}
\|\pi_\xi^{\ueta,r}u\|_{H_\xi^{\tau+\tau'}}
&\leq K_{\theta,\tau'}\ \langle\ueta\rangle^{\tau'}\ \|u\|_{H_\xi^{\tau}}\,,&
\textrm{ when }0<r\leq \theta\,\ueta\,.
\end{align}
This follows readily from the fact that, in this case, $|\eta-\ueta|\leq r$ implies $(1-\theta)\ueta\leq |\eta|\leq (1+\theta)\ueta$.

As a first step towards the analysis of eigenfunctions of $\cL^{\rm app}_\xi$ we gather more information on $\cP_\xi$. Actually it is useful to consider the slightly more general
\[
\cP_\xi^\pm(\sigma):=\e^{\i \sigma A^\pm_\xi}\,,\qquad \sigma\in\mR\,.
\]
Note that though we did not identify them as $\xi$-shifted pseudodifferential operators, those operators do satisfy the algebraic relations \eqref{xi-algebra} so that we may apply to them the above discussion about $\xi$-shifted Sobolev bounds.

\begin{lemma}\label{lem-boundsofflow}
For every $\tau\in\mR$ and $m\in\mN$, there exists $K_{\tau,m}$ such that for any $\xi\in\mR$ and $\sigma\in[-1,1]$,
\be\label{derxi-flow}
\|\p_\xi^m(\cP_\cdot^\pm(\sigma))(\xi)\|_{H_\xi^{\tau-m/2}\to H_\xi^\tau}\leq K_{\tau,m}\,.
\ee
In particular, for every $\tau\in\mR$ and $m\in\mN$, there exists $K'_{\tau,m}$ such that for any $\xi\in\mR$ and $\sigma\in[-1,1]$, if $u\in H^\tau(\mT)$ is such that $u=\pi^{\ueta,r}_\xi u$ for some $\ueta\in(0,\infty)$ and $r\in (0,\ueta/2)$, then
\be\label{derxi-packet}
\|\p_\xi^m(\cP_\cdot^\pm(\sigma))(\xi)u\|_{H_\xi^\tau}
\leq K'_{\tau,m}\,
\ueta^{-m/2}\,\|u\|_{H_\xi^\tau}\,.
\ee
\end{lemma}
\begin{proof}
Let us first drop the ${}^\pm$ sign since they play no explicit role. Note moreover that it is sufficient to prove \eqref{derxi-flow} since \eqref{derxi-packet} follows from it and \eqref{HF-bound}. Besides, the $\p_\xi^m(\cP_\cdot^\pm(\sigma))(\xi)$ also satisfy the algebraic relations \eqref{xi-algebra} so that the uniformity in $\xi$ is immediate.

To prove \eqref{derxi-flow}, we argue recursively, starting with $m=0$. This case already enters in the proof of Proposition~\ref{lem-Egorov} given in Appendix~\ref{appen-Egorov}. Note that from the adjoint and composition formulas stem
\begin{align*}
A_\xi-A_\xi^*&\in\Psi^0\,,&
Q^\tau_\xi A_\xi (Q^\tau_\xi)^{-1}-A_\xi
&=[Q^\tau_\xi,A_\xi](Q^\tau_\xi)^{-1}\in\Psi^{-\f12}\,,
\end{align*}
where the adjoint is taken with respect to the scalar product of $L^2(X'(y)\d y)=H^0_\xi$. This implies that 
\[
Q^\tau_\xi A_\xi (Q^\tau_\xi)^{-1}-\left(Q^\tau_\xi A_\xi (Q^\tau_\xi)^{-1}\right)^*\in\Psi^0\,.
\]
When $u\in H^{\tau+\f12}(\mT)$---the domain of $A_\xi$ acting on $H^\tau(\mT)$---is enough, this is sufficient to conclude that 
\be\label{m0}
\|\cP_\xi(\sigma)u\|_{H_\xi^\tau}\leq K_\tau \|u\|_{H_\xi^\tau}\,,\qquad
|\sigma|\leq1\,,\quad \xi\in\mR\,,
\ee
for some constant $K_\tau$. The bound \eqref{m0} is then extended to $u\in H^{\tau}(\mT)$ by density hence concluding the proof of \eqref{derxi-flow} when $m=0$. Indeed the proof of \eqref{m0} when $u\in H^{\tau+\f12}(\mT)$ follows from the Gr\"onwall lemma combined with the fact that $v:=Q_\xi\cP_\xi(\cdot)u$ satisfies 
\[
\left|\frac{\d}{\d \sigma}\left(\|v\|_{H_\xi^0}^2\right)(\sigma)\right|
=\left|2\Re\langle\,\i Q^\tau_\xi A_\xi (Q^\tau_\xi)^{-1} v(\sigma),v(\sigma)\rangle_{H_\xi^0}\right|
\leq K'_\tau\,\|v(\sigma)\|_{H_\xi^0}^2
\]
for some $K'_\tau$.

We now consider $m\geq1$, assuming the result for any $m'$ such that $0\leq m'\leq m-1$. Arguing by density we may enforce the possibility to study $v$ defined by $v(\sigma):=\p_\xi^m(\cP_\cdot(\sigma) u)(\xi)$ through the Cauchy problem 
\begin{align*}
v(0)&=0\,,&
\frac{\d}{\d \sigma} v(\sigma)
&-\i A_\xi v(\sigma)\,=\, \i\,([\p_{\xi}^m,A_\cdot]\cP_\cdot(\sigma))(\xi)u\,.
\end{align*}
The claimed bound then stems from the $m=0$ case, the Duhamel formula and a bound 
\[
\|([\p_{\xi}^m,A_\cdot]\cP_\cdot(\sigma))(\xi)\|_{H_\xi^{\tau-m/2}\to H_\xi^\tau}
\leq K''_{\tau,m}\,,\qquad |\sigma|\leq1\,,\quad \xi\in\mR\,,
\] 
for some $K''_{\tau,m}$. In turn such a bound is derived from the inductive hypothesis, the observation that
\be\label{dxiA-order}
\p_\xi^{m'}\!\!A_\xi\in\Psi^{\f12-m'}(\mT),
\qquad m'\geq1\,,
\ee
and the explicit formula
\[
([\p_{\xi}^m,A_\cdot]\cP_\cdot(\sigma))(\xi)\,=\,\sum_{m'=1}^m \binom{m}{m'}\p_\xi^{m'}\!\!A_\xi\ \p_\xi^{m-m'}\!\cP_\xi(\sigma)\,.
\]
\end{proof}

The $m=0$ case of Lemma~\ref{lem-boundsofflow} is already sufficient to transfer the obvious resolvent bounds on $R_\lambda[\cL_\xi^{\rm cst}]$ arising from the Fourier diagonalization into bounds on $R_\lambda[\cL_\xi^{\rm app}]=\cP_\xi\,R_\lambda[\cL_\xi^{\rm cst}]\cP_\xi^{-1}$.

\begin{corollary}\label{res-app}
For any $(\tau,\tau')\in\mR^2$, there exists $K_{\tau,\tau'}$ and $K_{\tau,\tau'}'$ such that for any $\xi\in\mR$ and $\lambda\in\mC\setminus \sigma(\cL_\xi^{\rm app})$
\[
\|R_\lambda[\cL_\xi^{\rm app}]\|_{H_{\xi}^{\tau}\to H_{\xi}^{\tau'}}
\leq K_{\tau,\tau'}\,\sup_{\eta\in\xi+\kappa\mZ}\frac{\langle \eta\rangle^{\tau'-\tau}}{\min(\{
|\lambda-\Lambda^+_{\rm cst}(\eta)|;|\lambda-\Lambda^-_{\rm cst}(\eta)|\})}\,,
\]
and, if, in addition, $\tau'\leq\tau$, then
\[
\|R_\lambda[\cL_\xi^{\rm app}]\|_{H_{\xi}^{\tau}\to H_{\xi}^{\tau'}}
\leq K_{\tau,\tau'}'\,\left(\frac{1}{\langle\lambda\rangle}+\frac{1}{\langle\lambda\rangle^{\tau-\tau'}}\frac{1}{d(\lambda,\sigma(\cL_\xi^{\rm app}))}\right)\,.
\]
\end{corollary}

\begin{proof}
The first bound is derived exactly as expounded above. The second bound is then deduced by separating the cases when $\langle \eta\rangle\ll \langle\lambda\rangle$ yielding a $\langle\lambda\rangle^{-1}$ bound (through $|\Lambda^\pm_{\rm cst}(\eta)|=\cO(\langle\eta\rangle)$) and the case $\langle \eta\rangle\gtrsim \langle\lambda\rangle$ yielding a $\langle\lambda\rangle^{-(\tau-\tau')}\,d(\lambda,\sigma(\cL_\xi^{\rm app}))^{-1}$ bound.
\end{proof}

As a last preliminary comment, let us observe that since the $\cP_{\xi}^\pm$ satisfy \eqref{xi-algebra} we may define univocally 
\be\label{def:tvp}
\widetilde{\vp}^\pm(y,\kappa k+\xi):=\sqrt{X'(y)}\,\e^{-\i\kappa k y}\,\cP_\xi^\pm\left(\frac{\e^{\i\kappa k \cdot}}{\sqrt{X'}}\right)(y)
\ee
for any $k\in\mZ$, $\xi\in\mR$ and $y\in\mT$. For later use, note the simple representation
\[
\widetilde{\vp}^\pm(y,\eta)=\sqrt{X'(y)}\,\cP_\eta^\pm\left(\frac{1}{\sqrt{X'}}\right)(y)\,.
\]

The main result of this section is the following proposition.

\begin{proposition}\label{lem-Pmodes}
Let $h^\pm$ be complex-valued phases defined by
\ba\label{def:h}
h^{\pm}(y,\eta)&:=\,\Gamma^\pm(y,\eta)+\f{1}{4}\beta_{\f{1}{2}}'(y)\beta_{\f{1}{2}}(y)\tanh(\eta)\\
&\quad\,\pm\f{1}{4}\langle\eta\rangle_J^{-\f12}\left(\p_y\beta_{0}(y,\eta)\beta_{\f{1}{2}}(y)\tanh(\eta)+\f{1}{6}\beta_{\f{1}{2}}(y)^2\beta_{\f{1}{2}}''(y)\right),
\ea
where $\Gamma^\pm$ is as in \eqref{def:A_xi} and $\beta_{\f{1}{2}}$, $\beta_{0}$ are as in \eqref{betaproperties}. There exists $(K_m)_{m\in\mN}$ such that, the amplitude perturbations $r^\pm$ defined by 
\be \label{Pmodes}
\mathrm{r}^{\pm}(y,\eta):=\e^{-\i h^\pm(y,\eta)}\widetilde{\vp}^\pm(y,\eta)-1
\ee
satisfy, for any $\eta>0$ and any $m\in\mN$,
\be\label{es-rmr}
\|\p_\eta^m\mathrm{r}^{\pm}(\cdot,\eta)\|_{L^2(X'(y)\d y)}\leq\frac{K_m}{\eta}\,.
\ee
\end{proposition}
\begin{proof}
For the sake of readability, we only treat the positive case---the negative case being almost identical---and omit the superscript ${}^+$. Likewise we only prove the bound with $m=0$, the other ones being similar. Note also that the bound is nontrivial only when $\eta$ is large so that we may implicitly assume everywhere $\eta\geq1$. 

Again we shall use the dynamics in $\sigma$. Consistently we define $f$ through
\[
f(\sigma,y,\eta):=\e^{i\sigma A_\eta}\left(\frac{1}{\sqrt{X'}}\right)(y)\,,
\]
and note that $\p_\sigma f(\sigma,y,\eta)=\i A_{\eta}f(\sigma,y,\eta)$. For the sake of comparison we introduce $g$ and generalize the definition of $h$ according to
\begin{align}\label{def:g}
g(\sigma,y,\eta)&:=\frac{\e^{\i \sigma h(\sigma,y,\eta)}}{\sqrt{X'(y)}}\,,&
h(\sigma,y,\eta)&:=\Gamma(y,\eta)+\f{\sigma}{2} d_0(y,\eta)+\f{\sigma^2}{3}d_{-\f{1}{2}}(y,\eta)\langle\eta\rangle_J^{-\f12}\,,
\end{align}
where $d_0$, $d_{-\f12}$ are constrained to belong to $S^0$ but are for the moment left undetermined to stress how the formula \eqref{def:h} arises from the actual computations. Note that 
\[
\mathrm{r}(y,\eta)=\frac{f(1,y,\eta)-g(1,y,\eta)}{g(1,y,\eta)}
\]
so that by the Duhamel formula 
\[
\mathrm{r}(y,\eta)=-\frac{1}{g(1,y,\eta)}\int_0^1 \e^{\i (1-\sigma)A_{\eta}} \mathfrak{R}(\sigma,y,\eta)\, \d \sigma\,,
\]
where the residual $\mathfrak{R}$ is 
\be\label{def:mathfrakR}
\mathfrak{R}(\sigma,y,\eta):=\p_\sigma g(\sigma,y,\eta)-\i A_{\eta}g(\sigma,y,\eta)\,.
\ee
Therefore the result follows from the case $m=0$, $\tau=0$ of Lemma~\ref{lem-boundsofflow} and an obvious bound on $g$ once we establish the residual estimate
\be\label{residual-bound}
\sup_{\sigma\in[0,1]}\|\mathfrak{R}(\sigma,\cdot,\eta)\|_{L^2(X'(y)\d y)}
\leq \frac{K}{\eta}\,,
\ee
for some $K>0$.

A first direct computation gives 
\[
\mathfrak{R}(\sigma,y,\eta)
=-\i A_{\eta}(g(\sigma,\cdot,\eta))(y)+\i\left(\Gamma(y,\eta)+\sigma d_0(y,\eta)+\sigma^2d_{-\f{1}{2}}(y,\eta)\langle\eta\rangle_J^{-\f12}\right)g(\sigma,y,\eta)\,,
\]
where
\[
A_{\eta}(g(\sigma,\cdot,\eta))(y)\,=\,
\frac{1}{\sqrt{X'(y)}}\sum_{m\in\mZ}\Gamma(y,\eta+\kappa m)\,(\widehat{\e^{\i \sigma h(\sigma,\cdot,\eta)}})(m)\,\e^{\i\kappa my}\,,
\]
with $\ \widehat{\,\,}\ $ denoting the $T$-periodic Fourier series coefficients. 
Motivated by the above formula let us also introduce, for any symbol $b$,
\begin{align*}
&\mathfrak{R}_1[b](\sigma,y,\eta)\\
&:=\,
-\frac{\i}{\sqrt{X'(y)}}\sum_{m\in\mZ}
\left(b(y,\eta+\kappa m)-b(y,\eta)-\p_\eta b(y,\eta)\kappa m-\f12\p_\eta^2 b(y,\eta)(\kappa m)^2\right)\,(\widehat{\e^{\i \sigma h(\sigma,\cdot,\eta)}})(m)\,\e^{\i\kappa my}\,.
\end{align*}
Then we split $\mathfrak{R}$ according to
\[
\mathfrak{R}
=\mathfrak{R}_1[\Gamma]+\mathfrak{R}_2\,.
\]
A direct computation shows that
\begin{align*}
\frac{\mathfrak{R}_2(\sigma,y,\eta)}{\i\,g(\sigma,y,\eta)}
&\,=\,
\left(\i\p_\eta\Gamma(y,\eta)\p_y(\e^{\i \sigma h(\sigma,\cdot,\eta)})(y)+\f12\p_\eta^2\Gamma(y,\eta)\p_y^2(\e^{\i \sigma h(\sigma,\cdot,\eta)})(y)\right)
\,\e^{-\i \sigma h(\sigma,y,\eta)}\\
&\qquad+\sigma d_0(y,\eta)+\sigma^2d_{-\f{1}{2}}(y,\eta)\langle\eta\rangle_J^{-\f12}\,.
\end{align*}
Further computations yield that
\begin{align*}
\frac{\mathfrak{R}_2(\sigma,y,\eta)}{\i\,g(\sigma,y,\eta)}&
\,=\,\sigma \left(d_0-\p_y\Gamma\,\p_\eta\Gamma\right)(y,\eta)\\
&\quad\ +\sigma^2\left(d_{-\f{1}{2}}(y,\eta)\langle\eta\rangle_J^{-\f12}
-\f12\left(\p_y d_0\,\p_\eta\Gamma+(\p_y\Gamma)^2\,\p_\eta^2\Gamma\right)(y,\eta)\right)
\,+\,\frac{\widetilde{\mathfrak{R}_2}(\sigma,y,\eta)}{\i\,g(\sigma,y,\eta)}\,,
\end{align*}
with $\widetilde{\mathfrak{R}_2}$ already satisfying a bound similar to \eqref{residual-bound}. Then the choices
\begin{align}\label{def:d0dm12}
d_0(y,\eta)&:=\f12\beta_{\f12}'(y)\beta_{\f12}(y)\tanh(\eta)+\f12\p_y\beta_0(y,\eta)\beta_{\f12}(y)\tanh(\eta)\langle\eta\rangle_J^{-\f12}\,,&
d_{-\f12}&:=\f18\beta_{\f12}^2\beta_{\f12}''\,,
\end{align}
implicitly encoded in \eqref{def:h} ensure that $\mathfrak{R}_2$ also satisfies a bound similar to \eqref{residual-bound}.

There remains to bound $\mathfrak{R}_1[\Gamma]=\mathfrak{R}_1[\Gamma_{\f12}]+\mathfrak{R}_1[\Gamma_0]$. To estimate the $\Gamma_{\f12}$ contribution, we define $\fp$ through
\[
\fp(\zeta):=\frac{\zeta}{\langle\zeta\rangle_J^{\f12}}\tanh(\zeta)\,,
\] 
and set
\[
\fp^\eta_m:=\fp(\eta+\kappa m)-\fp(\eta)-\fp'(\eta)\kappa m-\f12\fp''(\eta)(\kappa m)^2\,.
\]
On the one hand, when $m\in\mZ$, $|m|\leq \eta/(2\kappa)$, from Taylor's expansion stems
\[
\left|\fp^\eta_m\right|\leq \frac{K(\kappa |m|)^3}{\eta^{\f52}}\,,
\]
for some universal $K$, since any $\zeta$ between $\eta$ and $\eta+\kappa m$ satisfies $\eta/2\leq\zeta\leq 3\eta/2$. On the other hand, when $|m|\geq \eta/(2\kappa)$, a direct application of the triangle inequality gives for any $r\geq0$
\[
\left|\fp^\eta_m\right|\leq \frac{K(\kappa |m|)^2}{\eta^{\f32}}
\leq \frac{2^rK(\kappa |m|)^{2+r}}{\eta^{\f32+r}}\,,
\]
for some universal $K$. By combining the two estimates on $\fp^\eta_m$ (with $r=1$), 
we deduce that
\begin{align*}
\|\mathfrak{R}_1[\Gamma_{\f12}](\sigma,\cdot,\eta)\|_{L^2(\mT)}^2
\leq K\frac{\|\p_y^3(\e^{\i\sigma h(\sigma,\cdot,\eta)})\|_{L^2(\mT)}^2}{\eta^5}
\leq \frac{K'}{\eta^2}
\end{align*}
for some $K$, $K'$ and any $\eta>0$ and $|\sigma|\leq 1$. This shows that a bound similar to \eqref{residual-bound} holds for $\mathfrak{R}_1[\Gamma_{\f12}]$.

Proving similar bounds for $\mathfrak{R}_1[\Gamma_0]$ concludes the proof. We omit details on this since it follows from a simpler but similar argument than for $\mathfrak{R}_1[\Gamma_{\f12}]$.
\end{proof}

In the subsequent analyses the contributions of $\mathrm{r}^{\pm}(\cdot,\eta)$ are bounded roughly. In turn the contributions of $\e^{\i\,h^{\pm}(\cdot,\eta)}$ are tracked more finely and rely on the fact that at leading order they are precisely spectrally localized. The part that is not suitably spectrally localized is bounded roughly through the following lemma.

\begin{lemma}\label{l:h-loc}
For every $m\in\mN$ and $N\in\mN$, there exists $K_{m,N}$ such that for every $(k,\xi)\in\mZ\times\mR$ and $r>0$
\[
\left\|\left(\I-\pi_\xi^{\eta_{k,\xi},r}\right)\left(\frac{\e^{\i\kappa k\,\cdot}}{\sqrt{X'}}\p_\xi^m\left(\e^{\i h^{\pm}(\cdot,\kappa k+\cdot)}\right)(\xi)\right)\right\|_{L^2(X'(y)\d y)}
\ \leq\ K_{m,N}\frac{\langle\eta_{k,\xi}\rangle^{\frac{N-m}{2}}}{r^N}\,.
\]
\end{lemma}

The lemma is particularly useful with $r=\langle\eta_{k,\xi}\rangle^{\theta}$ for some $\theta>\f12$.

\begin{proof}
We only detail the case when $m=0$. Then it is sufficient to prove that for any $N\in\mN$
\[
\left\|\left(\I-\pi_\eta^{\eta,r}\right)\left(\frac{1}{\sqrt{X'}}\e^{\i h^{\pm}(\cdot,\eta)}\right)\right\|_{L^2(X'(y)\d y)}
\ \leq\ \frac{K'_{N}}{r^N}\,\|\p_y^N(\e^{\i h^{\pm}(\cdot,\eta)})\|_{L^2(\mT)}\,.
\]
In turn this follows from
\[
\left(\I-\pi_\eta^{\eta,r}\right)\left(\frac{1}{\sqrt{X'}}\e^{\i h^{\pm}(\cdot,\eta)}\right)(y)
\,=\,
\frac{1}{\sqrt{X'(y)}}\sum_{q\in\mZ}
\mathbf{1}_{\mR\setminus [-r,r]}(\kappa\,q)\,\frac{(\widehat{\p_y^N\e^{\i h(\cdot,\eta)}})(q)}{(\i\kappa q)^N}\,\e^{\i\kappa q y}\,.
\]
\end{proof}

\section{Original spectrum}\label{sec:specoriginal}

\subsection{Resolvents, Riesz projectors and spectral subspaces}\label{sec:resolvent}

We now begin the transfer of properties of $\cL_\xi^{\rm app}$ to $\cL_\xi$ by standard spectral perturbation techniques as in \cite{Kato}. The strategy is to analyze, in this order, perturbations of resolvent operators, of Riesz projectors onto the spectral subspace of interest, of direct and dual bases for these subspaces, and of the corresponding matrices encoding the action of the operator on them.

Many of the standard perturbation arguments rely implicitly on a homotopy argument and, in the present case, the continuous, artificial, curve of interest is $\theta\mapsto \cL_\xi^{\rm app}+\theta\,\cR_\xi=:\cL_\xi^\theta$, which is indeed analytic of Type A (in the sense of \cite[Chapter~7, \S 2]{Kato}).

In this subsection, we study resolvents and projectors and provide a first basis for two-dimensional spectral subspaces associated with approximate crossings. This contains {\bf Step 5} in Section~\ref{sec:outline} but is also sufficient to prove a large part of Theorem~\ref{thm-shape}, including that all possible sufficiently high-frequency unstable spectrum is confined to fixed neighborhoods of the approximate crossings. Toward this goal, we first observe that if $\lambda\notin \sigma(\cL_\xi^{\rm app})$ and suitable operator norms of $\cR_\xi R_\lambda[\cL_\xi^{\rm app}]$ and $ R_\lambda[\cL_\xi^{\rm app}]\cR_\xi$ are smaller than $1$, then $\lambda\notin \sigma(\cL_\xi)$ and
\begin{align*}
R_\lambda[\cL_\xi]\,=\,R_\lambda[\cL_\xi^{\rm app}]\,(\I-\cR_\xi R_\lambda[\cL_\xi^{\rm app}])^{-1}
\,=\,(\I-R_\lambda[\cL_\xi^{\rm app}]\,\cR_\xi )^{-1}\,R_\lambda[\cL_\xi^{\rm app}]\,.
\end{align*}
The assumption also guarantees that this holds for $\cL_\xi^\theta$, $\theta\in[0,1]$.

Combining the fact that $\cR_\xi$ is a $\xi$-shifted toroidal pseudodifferential operator of order $-1$ with Corollary~\ref{res-app} yields the following.

\begin{lemma}\label{lem-resol-convergence}
For any $\tau \in\mR$, there exists $K_\tau$ such that for any $\xi\in\mR$ and $\lambda\in\mC\setminus \sigma(\cL_\xi^{\rm app})$
\[
\|\cR_\xi R_\lambda[\cL_\xi^{\rm app}]\|_{H_{\xi}^{\tau}\to H_{\xi}^{\tau}}
+\|R_\lambda[\cL_\xi^{\rm app}]\ \cR_\xi\|_{H_{\xi}^{\tau}\to H_{\xi}^{\tau}}
\leq \,\frac{K_\tau}{\langle\lambda\rangle}\left(1+\frac{1}{d(\lambda,\sigma(\cL_\xi^{\rm app}))}\right)\,.
\]
\end{lemma}

This provides readily a first rough spectral localization.

\begin{corollary}\label{first-loc}
There exists $K$ such that for any $\xi\in\mR$
\[
\sigma(\cL_\xi)\subset\left\{\,\lambda\in\mC\,;\,d(\lambda,\sigma(\cL_\xi^{\rm app}))\leq \frac{K}{\langle \lambda\rangle}\,\right\}\,.
\]
\end{corollary}

As for the next step, we recall that, acting on projectors, the rank is continuous\footnote{See \cite[Chapter~1, \S 4.6]{Kato} for Kato's theory of pairs of projectors.}, thus locally constant, so that if for some $\mu\in\mC$ and $r>0$, the Riesz spectral projector 
\[
\f{1}{2\,\i\pi} \oint_{\p B_{r}(\mu)} R_\lambda[\cL_\xi^\theta]\d \lambda
\]
is well-defined and depends continuously on $\theta$, when $\theta\in [0,1]$, then the multiplicity of the spectrum of $\cL_\xi$ inside $B_{r}(\mu)$ agrees with that of $\cL_\xi^{\rm app}$. As a result, combining Lemma~\ref{lem-resol-convergence} with Corollary~\ref{cor-crossing} extends localization of eigenvalues from $\cL_\xi^{\rm app}$ to $\cL_\xi$.

\begin{proposition}\label{localization}
There exist positive $\ell_0'$, $\iota_0$, $\delta_0$, $\sigma_0'$, $r_0$ and $r_0'$ such that 
\begin{enumerate}
\item For any $\ell\in\mN$, $\ell\geq\ell_0'$, $\ueta\in [\eta_\ell-\iota_0,\eta_\ell+\iota_0]$, and $\xi\in \ueta+\kappa\mZ$, both $B_{\f34\delta_0}(\i\sigma_\ell)$ and $B_{\f54\delta_0}(\i\sigma_\ell)$ contain exactly two eigenvalues of $\cL_\xi$ counted with multiplicity.
\item For any $\delta\in(0,\delta_0]$, if $\ueta\in\mR$ and $\sharp\in\{+,-\}$ are such that $\mu:=\Lambda_{{\rm cst}}^\sharp(\ueta)$ satisfies
\begin{align*}
\Im(\mu)&\geq \max(\{\sigma_0';r_0'\,\delta^{-2}\})\,,&
\mu&\notin\bigcup_{\ell\in\mN\,,\ \ell\geq\ell_0'} B_\delta(\i\sigma_\ell)\,,
\end{align*}
then for any $\xi\in \ueta+\kappa\mZ$, $B_{r_0\,\delta/(2|\mu|^{\f12})}(\mu)$ contains exactly one eigenvalue of $\cL_\xi$ and this eigenvalue lies on $\i\mR$. 
\item For any $\xi\in\mR$, 
\[
\sigma(\cL_\xi)\cap \{\,z\in \mC\,;\,\Im z \geq \sigma_0'\,\}\setminus \bigcup_{\ell\in\mN\,,\ \ell\geq \ell_0'} B_{\delta_0}(\i\sigma_\ell)
\,\subset\,\i[\sigma_0',\infty)\,.
\] 
\end{enumerate}
\end{proposition}

To facilitate the comparison with Corollary~\ref{cor-crossing} we use here compatible notation.

\begin{proof}
To begin with, note that item (iii) follows by combining item (ii) with Corollary~\ref{first-loc} and that, in item (ii), the fact that the eigenvalue lies on $\i\mR$ stems from the simplicity of the spectrum (yet to be proved) and its symmetry with respect to the imaginary axis.

The core of the proof is to check that the underlying Riesz projectors are well-defined when $\ell_0'$ and $\sigma_0'$ are sufficiently large. When $\lambda\in \p B_{r}(\i\sigma_\ell)$, $r\in [\f34\delta_0,\f54\delta_0]$, the distance to the spectrum of $\cL_\xi^{\rm app}$ when $\xi$ is as in item (i) is uniformly lower bounded whereas $|\lambda|$ grows as $\ell^2$. Therefore item (i) follows by taking $\ell_0'$ sufficiently large.

Likewise, for $\xi$, $\mu$ and $\delta$ as in item (ii), and $\lambda\in \p B_{r_0\,\delta/(2|\mu|^{\f12})}(\mu)$, the distance to the spectrum of $\cL_\xi^{\rm app}$ is uniformly lower bounded by a multiple of $\delta/|\mu|^{\f12}$ whereas $|\lambda|$ grows as $|\mu|$. Thus item (ii) follows by taking $\sigma_0'$ sufficiently large.
\end{proof}

From now on we focus on the analysis of the action of $\cL_\xi$ on the range of $\Pi_\ell[\cL_\xi]$, with
\[
\Pi_\ell[\cL_\xi]:=\f{1}{2\i\pi} \oint_{\p B_{\delta}(\i \sigma_\ell)} R_\lambda[\cL_\xi]\d \lambda\,,
\]
or equivalently of $\frL_\xi$ on the range of $\Pi_\ell[\frL_\xi]=\cT_\xi\Pi_\ell[\cL_\xi]\cT_\xi^{-1}$, when $\xi \in [\eta_\ell-\iota_0,\eta_\ell+\iota_0]+\kappa\mZ$ and $\ell$ sufficiently large. Let us recall from \eqref{def:tvp} and Proposition~\ref{lem-Pmodes} that, for any $(k,\xi)\in\mZ\times \mR$ such that $\eta_{k,\xi} \in [\eta_\ell-\iota_0,\eta_\ell+\iota_0]$,
\begin{align*}
\vp_{{\rm app},\ell}^{+}(\cdot,\xi)&=\cP_{\xi}\bp \frac{\e^{\i\kappa k\,\cdot}}{\sqrt{X'}}\\0\ep
=\frac{\e^{\i\kappa k\,\cdot}}{\sqrt{X'}}\e^{\i h^+(\cdot,\eta_{k,\xi})}(1+\mathrm{r}^+(\cdot,\eta_{k,\xi}))\bp 1\\0\ep\,,&\\
\vp_{{\rm app},\ell}^{-}(\cdot,\xi)&=\cP_{\xi}\bp 0\\\frac{\e^{\i\kappa(k+\ell)\,\cdot}}{\sqrt{X'}}\ep
=\frac{\e^{\i\kappa (k+\ell)\,\cdot}}{\sqrt{X'}}\e^{\i h^-(\cdot,\eta_{k+\ell,\xi})}(1+\mathrm{r}^-(\cdot,\eta_{k+\ell,\xi}))\bp 0\\1\ep\,,
\end{align*}
and set
\begin{align*}
\vp_{\ell,+}(\cdot,\xi)&:=\Pi_\ell[\cL_\xi]\left(\vp_{{\rm app},\ell}^{+}(\cdot,\xi)\right)\,,&
\vp_{\ell,-}(\cdot,\xi)&:=\Pi_\ell[\cL_\xi]\left(\vp_{{\rm app},\ell}^{-}(\cdot,\xi)\right)\,,\\
\vp_\ell^{+}(\cdot,\xi)&:=\cT_\xi\Pi_\ell[\cL_\xi]\left(\vp_{{\rm app},\ell}^{+}(\cdot,\xi)\right)\,,&
\vp_\ell^{-}(\cdot,\xi)&:=\cT_\xi\Pi_\ell[\cL_\xi]\left(\vp_{{\rm app},\ell}^{-}(\cdot,\xi)\right)\,.
\end{align*}

Note that the proof of item (i) of Proposition~\ref{localization} comes with a bound 
\begin{align*}
\|\Pi_\ell[\cL_\xi]-\Pi_\ell[\cL_\xi^{\rm app}]\|_{H_{\xi}^{\tau}\to H_{\xi}^{\tau}}\,\leq\,\frac{K_\tau}{|\eta_\ell|}
\end{align*}
for any $\tau\in\mR$ and some associated uniform $K_\tau$. Combined with the exact orthogonality of $\vp_{{\rm app},\ell}^{+}(\cdot,\xi)$ and $\vp_{{\rm app},\ell}^{-}(\cdot,\xi)$, this yields that
\begin{align*}
\frac{\left|\langle \vp_{\ell,+}(\cdot,\xi),\vp_{\ell,-}(\cdot,\xi) \rangle_{L^2(X'(y)\d y)}\right|}{\|\vp_{\ell,+}(\cdot,\xi)\|_{L^2(X'(y)\d y)}\,\|\vp_{\ell,-}(\cdot,\xi) \|_{L^2(X'(y)\d y)}}
\,\leq\,\frac{K}{|\eta_\ell|}
\end{align*}
for some $K$. This is sufficient to deduce that $\vp_{\ell,+}(\cdot,\xi)$ and $\vp_{\ell,-}(\cdot,\xi)$ are linearly independent if $\ell$ is sufficiently large to ensure $K/|\eta_\ell|<1$. Hence the following lemma.

\begin{lemma}\label{Lem:cLeigenbasis}
Within the framework, notation and assumptions of item (i) of Proposition~\ref{localization}, one may enforce\footnote{By enlarging $\ell_0'$ if necessary.} that $\vp_{\ell,+}(\cdot,\xi)$ and $\vp_{\ell,-}(\cdot,\xi)$ form a basis of the range of $\Pi_\ell[\cL_\xi]$, that is, that $\vp_{\ell}^+(\cdot,\xi)$ and $\vp_{\ell}^-(\cdot,\xi)$ form a basis of the range of $\Pi_\ell[\frL_\xi]$.
\end{lemma}

Before moving to considerations based on the Hamiltonian structure, we would like to track by how much $\xi$-derivatives improve decay estimates. From Lemma~\ref{lem-boundsofflow} it follows that one cannot expect to gain more than a factor of $\eta_\ell^{-\f12}$ per $\xi$-derivative. The following lemma encodes that this is indeed the case.

\begin{lemma}\label{der-pixi}
Within the framework, notation and assumptions of item (i) of Proposition~\ref{localization}, one may enforce that for some uniform $K$, for any $(r,m)\in [0,\infty)\times \mN$ such that $r+m/2\leq1$,
\begin{align}\label{der-U-negative}
\|\p_\xi^m\vp_{{\rm app},\ell}^{\pm}(\cdot,\xi)\|_{H_\xi^{-r}}&\leq \frac{K}{\eta_\ell^{r+\frac{m}{2}}}\,,&
\|\p_\xi^m(\vp_{\ell,\pm}-\vp_{{\rm app},\ell}^{\pm})(\cdot,\xi)\|_{H_\xi^{-r}}&\leq \frac{K}{\eta_\ell^{1+r+\frac{m}{2}}}\,,
\end{align}
and, for any $m\in\mN$ such that $m/2\leq1$,
\ba\label{der-residual}
\|\p_\xi^m((\cL_{\cdot}-\Lambda^+_{\rm cst}(\kappa\,k+\cdot))\vp_{\ell,+})(\cdot,\xi)\|_{H^0_\xi}
&\leq \frac{K}{\eta_\ell^{1+\frac{m}{2}}}\,,\\
\|\p_\xi^m((\cL_{\cdot}-\Lambda^-_{\rm cst}(\kappa\,(k+\ell)+\cdot))\vp_{\ell,-})(\cdot,\xi)\|_{H^0_\xi}
&\leq \frac{K}{\eta_\ell^{1+\frac{m}{2}}}\,,
\ea
where $k$ is held fixed and is such that $\eta_{k,\xi}\in [\eta_\ell-\iota_0,\eta_\ell+\iota_0]$.
\end{lemma}

The limitations to  $r+m/2\leq1$ and $m/2\leq 1$ are purely artificial and are due to the fact that we have decided to stop previous asymptotic expansions at order $-1$. 

\begin{proof}
The first estimate of \eqref{der-U-negative} follows from Lemma \ref{lem-boundsofflow}.
For the second estimate of \eqref{der-U-negative} as well as \eqref{der-residual}, the proof stems from directly expanding the derivatives and readily collecting the gains generated by extra derivatives when acting on highly oscillating functions, except for one aspect that we explicitly discuss now.

Differentiating $R_\lambda[\cL_\xi^{\rm cst}]$ implicitly appearing in $\Pi_\ell[\cL_\xi]-\Pi_\ell[\cL_\xi^{\rm app}]$ does not bring an obvious improvement. Indeed 
\[
\p_\xi (R_\lambda[\cL_\cdot^{\rm cst}])(\xi)=R_\lambda[\cL_\xi^{\rm cst}]\ \p_\xi(\cL_\cdot^{\rm cst})(\xi)\ R_\lambda[\cL_\xi^{\rm cst}]
\]
and $\p_\xi(\cL_\cdot^{\rm cst})(\xi)$ is of order $0$. Yet $\p_\xi(\cL_\cdot^{\rm cst})(\xi)-\i c\,\I$ is of order $-1/2$ so that
\[
\p_\xi (R_\lambda[\cL_\cdot^{\rm cst}])(\xi)
+\i c\,\p_\lambda (R_\cdot[\cL_\xi^{\rm cst}])(\lambda)
=R_\lambda[\cL_\xi^{\rm cst}]\ \left(\p_\xi(\cL_\cdot^{\rm cst})(\xi)-\i c\,\I\right)\ R_\lambda[\cL_\xi^{\rm cst}]
\]
does gain the required extra $-1/2$ order. To benefit from the foregoing observation, we note that the integral of any term of the form $\p_\lambda(\cdots)$ over a closed contour vanishes, so that from the identity $$R_\lambda[\cL_\xi]-R_\lambda[\cL_\xi^{\rm app}]=R_\lambda[\cL_\xi]\cR_{\xi}R_\lambda[\cL_\xi^{\rm app}],$$ it holds
for any $m'\in\mN,$
\[
\p_\xi^{m'}(\Pi_\ell[\cL_\cdot]-\Pi_\ell[\cL_\cdot^{\rm app}])(\xi)
=\f{1}{2\pi\,\i}\oint_{\p B_\delta(\i\sigma_\ell)}
(\p_\xi+\i c\,\p_\lambda)^{m'}\left(R_{\cdot}[\cL_\cdot]\cR_\cdot R_{\cdot}[\cL_\cdot^{\rm app}]\right)(\lambda,\xi)\,\d\lambda\,.
\]
From this, the second estimate of \eqref{der-U-negative} follows. For \eqref{der-residual}, we observe the identities
\bes
\big(\cL_{\xi}-\Lambda^+_{\rm cst}(\kappa\,k+\xi)\big)\varphi_{\ell,+}
=\Pi_{\ell}[\cL_{\xi}]\cR_\xi\,\varphi_{{\rm app},\ell}^{+},\quad
\big(\cL_{\xi}-\Lambda^-_{\rm cst}(\kappa\,(k+\ell)+\xi)\big)\varphi_{\ell,-}
=\Pi_{\ell}[\cL_{\xi}]\cR_\xi\,\varphi_{{\rm app},\ell}^{-},
\ees
and apply a similar differentiation formula to the contour
integrals of
$R_{\lambda}[\cL_{\xi}]\cR_\xi\,\varphi_{{\rm app},\ell}^{\pm}.$
\end{proof}

\subsection{Krein signatures and representation matrices}\label{spectralofLxi}

Now we return to $\frL_{\xi}$ so as to benefit from the Hamiltonian structure \eqref{Hamiltonian}, following the exposition in Subsection~\ref{s:Ham}. In the present subsection we perform the {\bf Step 6} of Section~\ref{sec:outline}.

As derived in Subsection~\ref{s:Ham}, it is sufficient to stick to the scalar product of $L^2(\mT;X'(y)\d y)^2$. Thus, for the sake of convenience, henceforth we simply denote
\[
\langle \cdot, \cdot\rangle:=\langle \cdot, \cdot\rangle_{L^2(\mT;X'(y)\d y)}\,.
\] 
Likewise, from now on, the adjoint is always taken with respect to $\langle \cdot, \cdot\rangle$.

To begin with, we aim at computing the signature of $\langle -\i\cJ^{-1} \cdot, \cdot\rangle=\langle \i\cJ\cdot, \cdot\rangle$ on the range of $\Pi_\ell[\frL_\xi]$, which is spanned by $\vp_\ell^{+}(\cdot,\xi)$ and $\vp_\ell^{-}(\cdot,\xi)$, and derive a corresponding orthogonal basis. Correspondingly we introduce
\begin{align}\label{def-bij}
b_{\ell}^{\sharp\flat}(\xi)&:=\big\langle \i \cJ \vp^\sharp_{\ell}(\cdot,\xi),  \vp^{\flat}_{\ell}(\cdot,\xi)\big\rangle
=\big\langle M_\xi\vp_{\ell,\sharp}(\cdot,\xi),  \vp_{\ell,\flat}(\cdot,\xi)\big\rangle
\,,& (\sharp,\flat)\in\{+,-\}^2\,,
\end{align}
when $\xi\in [\eta_\ell-\iota_0,\eta_\ell+\iota_0]+\kappa\mZ$, with 
\be\label{def-transop}
M_\xi:=\i\cT_\xi^*\cJ\cT_\xi\,.
\ee
Evidently, from available symmetries stem that $b^{++}_{\ell}(\xi)$, $b^{--}_{\ell}(\xi)\in \mR$ and $b^{+-}_{\ell}(\xi)=\overline{b^{-+}_{\ell}(\xi)}$, and  $b^{++}_{\ell}(\xi)$, $b^{--}_{\ell}(\xi)$ and $b^{+-}_{\ell}(\xi)$ depend only on $[\xi]\in\mR/\kappa\mZ$.

A straightforward computation yields that $M_\xi$ is a $\xi$-shifted toroidal pseudodifferential operator of order $-1/2$ with symbol expanding as 
\be\label{exp-transop}
(y,\eta)\mapsto
2\sqrt{\f{d(y)w(y)}{c}}\,\langle\eta\rangle_J^{-\f12}\,\bp 1&0\\0&-1\ep
+S^{-1}\,.
\ee
Combining this with Proposition~\ref{lem-Pmodes} and Lemmas~\ref{l:h-loc} and~\ref{der-pixi} yields the following lemma.

\begin{lemma}\label{lem-krein-pre}
Within the framework, notation and assumptions of item (i) of Proposition~\ref{localization}, one may enforce that for some uniform $K$,
\begin{align}\label{bij-firstes}
\left|b^{++}_{\ell}(\xi)-C_*\eta_\ell^{-\f12}\right|&\leq \frac{K}{\eta_\ell}\,,&
\left|b^{--}_{\ell}(\xi)+C_*\eta_\ell^{-\f12}\right|&\leq \frac{K}{\eta_\ell}\,,&
\end{align}
where
\[
C_*:=2\,T\,\sqrt{\f{d(0)\,w(0)}{c}}\,,
\]
and, for  $m\in\{0,1,2\}$,
\begin{align}\label{bij-seconds}
\left|\p_\xi^mb^{++}_{\ell}(\xi)\right|&\leq \frac{K}{\eta_\ell^{\f12+\frac{m}{2}}}\,,&
\left|\p_\xi^mb^{--}_{\ell}(\xi)\right|&\leq \frac{K}{\eta_\ell^{\f12+\frac{m}{2}}}\,,&
\left|\p_\xi^mb^{+-}_{\ell}(\xi)\right|&\leq \frac{K}{\eta_\ell^{1+\frac{m}{2}}}\,,
\end{align}
when $\xi\in [\eta_{\ell}-\iota_0,\eta_{\ell}+\iota_0]+\kappa\mZ$.
\end{lemma}

Note that the limitation of the decay of $b^{+-}_{\ell}(\xi)$ is directly due to the fact that we have decided to stop our previous asymptotic expansions at order $-1$. 

\begin{proof}
As announced above, up to the exact computation of $C_*$, this follows readily from the derived estimates and expansions. In turn note that the formula for $C_*$ arises from 
\[
2\int_0^T\sqrt{\f{d(y)w(y)}{c}}\e^{-2\int_0^y\alpha_0}\,\d y
\,=\,2\int_0^T\sqrt{\f{d(y)w(y)}{c}}\e^{-\f12\int_0^y\left(\frac{d'}{d}+\frac{w'}{w}\right)}\,\d y
\,=\,2\,T\,\sqrt{\f{d(0)w(0)}{c}}\,,
\]
since 
\[
|\e^{\i h^\pm(y,\eta)}|\,\stackrel{\eta\to\infty}{=}\e^{-\Im(\beta_0^\pm(y,\eta))}\,
+\cO(\eta^{-\f12})
\stackrel{\eta\to\infty}{=}\e^{-\int_0^y\alpha_0}\,
+\cO(\eta^{-\f12})\,,
\]
because $\avg(\alpha_0)=0$.
\end{proof}

Lemma~\ref{lem-krein-pre} proves the required  $+-$ signature (when $\ell$ is large) and allows us to perform the orthogonalization
\begin{align}\label{defpsi12}
\psi^+_{\ell}(\cdot,\xi)&:=\vp^+_{\ell}(\cdot,\xi)\,,&
\psi^-_{\ell}(\cdot,\xi)&:=\vp^-_{\ell}(\cdot,\xi)-\f{b^{+-}_{\ell}(\xi)}{b^{++}_{\ell}(\xi)}\vp^+_{\ell}(\cdot,\xi)\,,
\end{align}
so that the symplectic inner product vanishes
\begin{align}\label{orthogonalid}
\big\langle \i \cJ \psi^+_{\ell}(\cdot,\xi),  \psi^-_{\ell}(\cdot,\xi)\big\rangle \,=\,0\,.
\end{align}
Setting
\begin{align*}
\gamma^+_{\ell}(\xi)&:=\big\langle \i \cJ \psi^+_{\ell}(\cdot,\xi),  \psi^+_{\ell}(\cdot,\xi)\big\rangle
\,=\,b^{++}_{\ell}(\xi)
\in\mR\,,&\\
\gamma^-_{\ell}(\xi)&:=\big\langle \i \cJ \psi^-_{\ell}(\cdot,\xi),  \psi^-_{\ell}(\cdot,\xi)\big\rangle
\,=\,b^{--}_{\ell}(\xi)-\frac{|b^{+-}_{\ell}(\xi)|^2}{b^{++}_{\ell}(\xi)}
\in\mR\,,&
\end{align*}
we also observe that from Lemma~\ref{lem-krein-pre} one derives the following lemma, with the same $C_*$.

\begin{lemma}\label{lem-krein-duo}
Within the framework, notation and assumptions of item (i) of Proposition~\ref{localization}, one may enforce that for some uniform $K$,
\begin{align}
\left|\gamma^{+}_{\ell}(\xi)-C_*\eta_\ell^{-\f12}\right|&\leq \frac{K}{\eta_\ell}\,,&
\left|\gamma^{-}_{\ell}(\xi)+C_*\eta_\ell^{-\f12}\right|&\leq \frac{K}{\eta_\ell}\,,&
\end{align}
and, for  $m\in\{0,1,2\}$,
\begin{align}
\left|\p_\xi^m\gamma^{\pm}_{\ell}(\xi)\right|&\leq \frac{K}{\eta_\ell^{\f12+\frac{m}{2}}}\,,
\end{align}
when $\xi\in [\eta_{\ell}-\iota_0,\eta_{\ell}+\iota_0]+\kappa\mZ$.
\end{lemma}

As expounded in Subsection~\ref{s:Ham}, in the basis $(\psi^+_{\ell}(\cdot,\xi),\psi^-_{\ell}(\cdot,\xi))$ the action of $\frL_\xi$ on the range of $\Pi_\ell[\frL_\xi]$ is represented by the matrix 
\ba \label{representation_D}
\bD_\ell(\xi)=\bp d^{++}_{\ell}(\xi)& d^{+-}_{\ell}(\xi)\\ d^{-+}_{\ell}(\xi) & d^{--}_{\ell}(\xi)\ep:=&\,-\i \bp \f{\langle   \psi^+_{\ell}(\cdot,\xi),  \,\cA_{\xi}\psi^+_{\ell}(\cdot,\xi) \rangle}{\gamma^+_{\ell}(\xi)}  & \f{\langle  \psi^+_{\ell}(\cdot,\xi),  \,\cA_{\xi}\psi^-_{\ell}(\cdot,\xi) \rangle}{\gamma^+_{\ell}(\xi)}  \\ \f{\langle \psi^-_{\ell}(\cdot,\xi),\,  \cA_{\xi}\psi^+_{\ell}(\cdot,\xi) \rangle}{\gamma^-_{\ell}(\xi)} &  \f{\langle  \psi^-_{\ell}(\cdot,\xi), \, \cA_{\xi}\psi^-_{\ell}(\cdot,\xi) \rangle}{\gamma^-_{\ell}(\xi)}\ep.
\ea
where from the self-adjointness of $\cA_{\xi}$ follows
\begin{align*}
d^{++}_{\ell}(\xi)&\in\i\mR\,,& d^{--}_{\ell}(\xi)&\in \i \mR\,,& d^{+-}_{\ell}(\xi)&=-\f{\gamma^-_{\ell}(\xi)}{\gamma^+_{\ell}(\xi)}\ \overline{d^{-+}_{\ell}(\xi)}\,.
\end{align*}
The eigenvalues of $\bD_\ell(\xi)$ are then given by
\begin{align}\label{exactspectrum}
\lambda_\ell^{\pm}(\xi):=\i m_{\ell,\xi}\pm\frac12\sqrt{\Delta_{\ell,\xi}}\,,
\end{align}
with
\begin{align}\label{def-Delta}
m_{\ell,\xi}&:=\f{1}{2\,\i}\left(d_\ell^{++}+d_\ell^{--}\right)(\xi)\in\mR\,,&
\Delta_{\ell,\xi}&:=\left(\left(d_\ell^{++}-d_\ell^{--}\right)^2-4\frac{\gamma_\ell^-}{\gamma_\ell^+}|d_\ell^{-+}|^2\right)(\xi)\in\mR\,.
\end{align}
Let us recall, again, that, as expected, all these quantities depend only on $[\xi]\in\mR/\kappa\mZ$.

At this stage the role of $\Delta_{\ell,\xi}$ is clear but, for the record, let us store some of it in the following elementary proposition.
\begin{proposition}\label{p:trivial}
Within the framework, notation and assumptions of item (i) of Proposition~\ref{localization}, for any $\xi\in [\eta_{\ell}-\iota_0,\eta_{\ell}+\iota_0]+\kappa\mZ$.
\be\label{firstcriterion}
  \sigma(\frL_{\xi})\cap B_{\delta_0}(\i \sigma_{\ell})
  \subset   \i \mR   \iff  \Delta_{\ell,\xi}\leq 0\,.
 \ee
\end{proposition}

This naturally suggests to introduce the sharp high-frequency indices, for $\ell$ sufficiently large,
\be\label{def:Iell}
\mI_\ell:=\max_{\ueta\in [\eta_{\ell}-\iota_0,\eta_{\ell}+\iota_0]} \Delta_{\ell,\ueta}\,.
\ee
We study $\mI_\ell$ in detail in the next section. To prepare this, we collect a few more properties on the coefficients of $\bD_\ell(\xi)$.

\begin{lemma}\label{lemma-diagonal}
Within the framework, notation and assumptions of item (i) of Proposition~\ref{localization}, one may enforce that for some uniform $K$,
\begin{align}\label{leadingd1122}
\left|d^{++}_{\ell}(\ueta)-\Lambda^+_{\rm cst}(\ueta)\right|&\leq\frac{K}{\eta_\ell}\,,&
\left|d^{--}_{\ell}(\ueta)-\Lambda^-_{\rm cst}(\ueta+\kappa\ell)\right|&\leq\frac{K}{\eta_\ell}\,,
\end{align}
\ba\label{es-der-f}
\left|\p_\xi\left(d^{++}_{\ell}-d^{--}_{\ell}\right)(\ueta)
-\,\i\,c\,C_{\f12}\frac{\eta_\ell^{-\f12}+(\eta_\ell+\kappa\ell)^{-\f12}}{2}\right|
&\leq\frac{K}{\eta_\ell^{\f32}}\,,\\ 
\left|\p_\xi^2\left(d^{++}_{\ell}-d^{--}_{\ell}\right)(\ueta)\right|\leq\frac{K}{\eta_\ell^{\f32}}\,,
\qquad\qquad\qquad& 
|\p_\xi^m d^{-+}_{\ell}(\ueta)|\leq \frac{K}{\eta_\ell^{1+\frac{m}{2}}}\,,\qquad m=0,1,2,
\ea
when $\ueta\in [\eta_{\ell}-\iota_0,\eta_{\ell}+\iota_0]$.
\end{lemma}

\begin{proof}
The estimates follow in a rather direct way from Lemma~\ref{der-pixi} after the observation that
\[
\p_\xi(\Lambda^+_{\rm cst}-\Lambda^-_{\rm cst}(\kappa\ell+\cdot))(\ueta)
\,\stackrel{\ell\to\infty}{=}\,
\i\,c\,C_{\f12}\frac{\eta_\ell^{-\f12}+(\eta_\ell+\kappa\ell)^{-\f12}}{2}
\,+\,\cO(\eta_\ell^{-\f32})\,,
\]
uniformly in $\ueta\in [\eta_{\ell}-\iota_0,\eta_{\ell}+\iota_0]$, and the following reformulations
\begin{align*}
d_\ell^{++}(\ueta)-\Lambda^+_{\rm cst}(\ueta)&=\,
\f{1}{\gamma^+_{\ell}(\ueta)}\big\langle M_{\ueta}\vp_{\ell,+}(\cdot,\ueta),\big(\cL_{\ueta}-\Lambda^+_{\rm cst}(\ueta)\big)\vp_{\ell,+}(\cdot,\ueta)\big\rangle\,,\\
d_\ell^{--}(\ueta)-\Lambda^-_{\rm cst}(\ueta+\kappa\ell)&=\,
\f{1}{\gamma^-_{\ell}(\ueta)}\bigg\langle M_{\ueta}\big(\vp_{\ell,-}(\cdot,\ueta)-\f{b^{+-}_{\ell}(\ueta)}{b^{++}_{\ell}(\ueta)}\vp_{\ell,+}(\cdot,\ueta)\big),
\big(\cL_{\ueta}-\Lambda^-_{\rm cst}(\ueta+\kappa\ell)\big)\vp_{\ell,-}(\cdot,\ueta)\bigg\rangle\\
&\quad-\f{b^{+-}_{\ell}(\ueta)}{\gamma^-_{\ell}(\ueta)b^{++}_{\ell}(\ueta)}\bigg\langle M_{\ueta}\big(\vp_{\ell,-}(\cdot,\ueta)-\f{b^{+-}_{\ell}(\ueta)}{b^{++}_{\ell}(\ueta)}\vp_{\ell,+}(\cdot,\ueta)\big),
\big(\cL_{\ueta}-\Lambda^+_{\rm cst}(\ueta)\big)\vp_{\ell,+}(\cdot,\ueta)\bigg\rangle\,,\\
d_\ell^{-+}(\ueta)&=\,
\f{1}{\gamma^-_{\ell}(\ueta)}
\big\langle M_{\ueta}\vp_{\ell,-}(\cdot,\ueta),(\cL_{\ueta}-\Lambda^+_{\rm cst}(\ueta))\vp_{\ell,+}(\cdot,\ueta)\big\rangle\\
&\quad-\f{b^{-+}_{\ell}(\ueta)}{\gamma^-_{\ell}(\ueta)\gamma^+_{\ell}(\ueta)}
\big\langle M_{\ueta}\vp_{\ell,+}(\cdot,\ueta),\big(\cL_{\ueta}-\Lambda^+_{\rm cst}(\ueta)\big)\vp_{\ell,+}(\cdot,\ueta)\big\rangle\,.
\end{align*}
\end{proof}

\section{High-frequency instability indices}\label{sec:HF}

In this section, we conclude the proof of Theorems~\ref{thm-main} and~\ref{thm-shape} by completing the analyses of $\mI_\ell$. This corresponds to {\bf Step 7} of Section~\ref{sec:outline}.

\subsection{Refined stability criterion}

Proposition~\ref{p:trivial} shows that the positivity of $\mI_\ell$ is a sharp criterion for instability in the $\ell$-crossing zone. To show that its nonvanishing is a sharp criterion, we need to prove that it is always nonnegative. This is provided by the following lemma.

\begin{lemma}\label{lemma-cross}
Within the framework, notation and assumptions of item (i) of Proposition~\ref{localization}, one may enforce that for some uniform $K$, there exists a unique $\ueta_\ell^{\rm cross}\in [\eta_\ell-\iota_0,\eta_\ell+\iota_0]$ such that
\begin{align}\label{maincolision}
d^{++}_{\ell}(\ueta_\ell^{\rm cross})=d^{--}_{\ell}(\ueta_\ell^{\rm cross})\,,
\end{align}
and, moreover, it also satisfies
\[
|\ueta_\ell^{\rm cross}-\eta_\ell|\,\leq\,\frac{K}{\eta_\ell^{\f12}}\,.
\]
\end{lemma}

To facilitate the comparison with the description in Section~\ref{sec:outline}, we may set $\xi_\ell^{\rm cross}=[\ueta_\ell^{\rm cross}]$.

\begin{proof}
We already know from Lemma~\ref{lemma-diagonal} that if $\ell$ is sufficiently large, $d^{++}_{\ell}-d^{--}_{\ell}$ is purely-imaginary valued, that $\Im(d^{++}_{\ell}-d^{--}_{\ell})$ is strictly increasing on $[\eta_\ell-\iota_0,\eta_\ell+\iota_0]$, and, unless it vanishes at $\eta_\ell$, takes opposite signs at
\begin{align*}
\eta_\ell\pm2\eta_\ell^{\f12}\frac{\Im \big(d^{++}_{\ell}(\eta_\ell)-d^{--}_{\ell}(\eta_\ell)\big)}{c\,C_{\f12}}
&\stackrel{\ell\to\infty}{=}\eta_\ell+\cO\left(\eta_\ell^{-\f12}\right)\,,
\end{align*}
since $\Lambda^+_{\rm cst}(\eta_\ell)=\Lambda^-_{\rm cst}(\eta_\ell+\kappa\ell)$. Hence the result.
\end{proof}

By design this implies $\mI_\ell\geq \Delta_{\ell,\ueta_\ell^{\rm cross}}\geq0$ and combined with Proposition~\ref{p:trivial} yields the following proposition.

\begin{proposition}\label{prop-key}
Within the framework, notation and assumptions of item (i) of Proposition~\ref{localization}, we may enforce
\be
\bigcup_{\xi\in[\eta_\ell-\iota_0,\eta_\ell+\iota_0]+\kappa\mZ}\hspace{-1em}\sigma(\frL_{\xi})\cap B_{\delta_0}(\i\sigma_{\ell})
\subset\i\mR
 \iff \mI_\ell=0\,.
\ee
\end{proposition}

The definition \eqref{def:Iell} is visibly sharp but there is an a priori risk that taking a maximum loses the smooth dependence on the wave. To discard this risk, we now prove that the maximum is reached at a unique point in $[\eta_\ell-\iota_0,\eta_\ell+\iota_0]$.

\begin{lemma}\label{l:concave}
Within the framework, notation and assumptions of item (i) of Proposition~\ref{localization}, we may enforce that for some uniform $K$, $\ueta\mapsto \Delta_{\ell,\ueta}$ is strictly concave on $[\eta_\ell-\iota_0,\eta_\ell+\iota_0]$ and reaches its maximal value at a unique $\ueta_\ell^{\rm max}\in [\eta_\ell-\iota_0,\eta_\ell+\iota_0]$, which, moreover, satisfies
\[
|\ueta_\ell^{\rm max}-\eta_\ell|\,\leq\,\frac{K}{\eta_\ell^{\f12}}\,.
\]
\end{lemma}

\begin{proof}
It follows from \eqref{es-der-f} that
\be\label{2nd-deriv}
\p_\xi^2(\Delta_{\ell,\cdot})(\ueta)
\,\stackrel{\ell\to\infty}{=}\,
-2\,c^2\,C_{\f12}^2\,\eta_\ell^{-1}
+\cO(\eta_{\ell}^{-\f32})\,, 
\ee
uniformly in $\ueta\in[\eta_\ell-\iota_0,\eta_\ell+\iota_0]$. Hence the strict concavity follows for $\ell$ sufficiently large.

To conclude it is sufficient to prove that, for some uniform $K'$, when $\ell$ is sufficiently large 
\[
\mI_\ell=\max_{\ueta\in \left[\ueta_\ell^{\rm cross}-K'\eta_{\ell}^{-1/2},\ \ueta_\ell^{\rm cross}+K'\eta_{\ell}^{-1/2}\right]} \Delta_{\ell,\ueta}\,.
\]
In turn this follows from 
\begin{align*}
\Delta_{\ell,\ueta}-\Delta_{\ell,\ueta_\ell^{\rm cross}}
&\,\stackrel{\ell\to\infty}{=}\,\left(d_\ell^{++}(\ueta)-d_\ell^{--}(\ueta)\right)^2+\cO(\eta_\ell^{-2})\\
&\,\stackrel{\ell\to\infty}{=}\,-\eta_\ell^{-1}\left(c\,C_{\f12}+\cO(\eta_\ell^{-\f12})\right)^2\,\left(\ueta-\ueta_\ell^{\rm cross}\right)^2+\cO(\eta_\ell^{-2})
\end{align*}
which holds uniformly in $\ueta\in[\eta_\ell-\iota_0,\eta_\ell+\iota_0]$.
\end{proof}

\begin{remark}\label{rk:complex-index}
Lemma~\ref{l:concave} also implies that $I_\ell=d_\ell^{+-}(\ueta_\ell^{\rm cross})$ could alternatively be used as a \emph{sharp} complex-valued index. Indeed we already know that $I_\ell\neq0$ implies $\mI_\ell\neq0$ so that it is sufficient to check that $I_\ell=0$ implies $\mI_\ell=0$. Yet, $I_\ell=0$ implies\footnote{Since 
\[
\p_\xi(\Delta_{\ell,\cdot})
=2\,\left(d_\ell^{++}-d_\ell^{--}\right)\,\p_\xi\left(d_\ell^{++}-d_\ell^{--}\right)
-4\p_\xi\left(\frac{\gamma_\ell^-}{\gamma_\ell^+}\right)\,|d_\ell^{-+}|^2
-8\,\frac{\gamma_\ell^-}{\gamma_\ell^+}\,\Re\left(\overline{d_\ell^{-+}}\p_\xi d_\ell^{-+}\right)
\,,
\]
and $d_\ell^{++}-d_\ell^{--}$ vanishes at $\ueta_\ell^{\rm cross}$.}
 $\p_\xi(\Delta_{\ell,\cdot})(\ueta_\ell^{\rm cross})=0$ thus $\ueta_\ell^{\rm cross}=\ueta_\ell^{\rm max}$. Hence the claim. Nevertheless, we prefer $\mI_\ell$ above $I_\ell$ because $\mI_\ell$ is intrinsic whereas a priori $I_\ell$ depends on the choice of bases of the spectral subspaces.
\end{remark}

\subsection{Shape of the unstable bubbles}

Now, we study the shape of the unstable bubbles so as to prove Theorem~\ref{thm-shape}.

We begin by collecting information on sizes. We first derive a direct, though rather rough, upper bound on the instability indices, before establishing their decay beyond all algebraic orders.

\begin{proposition}\label{prop-upper-bound-growth}
Within the framework, notation and assumptions of item (i) of Proposition~\ref{localization}, we may enforce that for some uniform $K$,
\begin{align}\label{growth-upper-bound}
0\leq\mI_\ell\leq\frac{K}{\eta_\ell^2}
\end{align}
and
\[
\Sigma_\ell:=\left\{\,\ueta\in[\eta_\ell-\iota_0,\eta_\ell+\iota_0]\,;\,\Delta_{\ell,\ueta}\geq0\,\right\}
\subset\left[\eta_\ell-K\,\eta_\ell^{-\f12},\ \eta_\ell+K\,\eta_\ell^{-\f12}\right]\,.
\]
\end{proposition}

To facilitate the comparison with Theorem~\ref{thm-shape}, we recall from \eqref{etaellasymptotic} that $\eta_\ell$ scales like $\ell^2$.

\begin{proof}
The upper bound on $\mI_\ell$ stems from
\[
\mI_\ell\leq \max_{[\eta_{\ell}-\iota_0,\eta_{\ell}+\iota_0]}\left(-4\frac{\gamma_\ell^-}{\gamma_\ell^+}|d_\ell^{-+}|^2\right)
\,\stackrel{\ell\to\infty}{=}\cO(\eta_\ell^{-2})\,.
\]
The inclusion is derived from Lemma~\ref{l:concave} which bounds $|\eta_\ell^{\rm max}-\eta_\ell|$ and the observation that, since
\[
\Delta_{\ell,\ueta_\ell^{\rm cross}}\stackrel{\ell\to\infty}{=}\cO(\eta_\ell^{-2})
\]
there also holds
\begin{align*}
\Delta_{\ell,\ueta}
&\,\stackrel{\ell\to\infty}{=}\,-\eta_\ell^{-1}\left(c\,C_{\f12}+\cO(\eta_\ell^{-\f12})\right)^2\,\left(\ueta-\ueta_\ell^{\rm cross}\right)^2+\cO(\eta_\ell^{-2})\,.
\end{align*}
\end{proof}

The estimate \eqref{growth-upper-bound} is spuriously pessimistic and reflects purely the fact that we have stopped our approximate diagonalization \eqref{transformedop} at order $-1$. Indeed $\mI_\ell$ is expected to decay exponentially fast with respect to $\ell$ but proving such a sharp bound is beyond the scope of the present work. We show, however, that $\mI_\ell$ decays faster than any algebraic power of $\ell$.

\begin{proposition}\label{prop-improved-growth}
Within the framework, notation and assumptions of item (i) of Proposition~\ref{localization}, for any $N\in\mN$, $N\geq2$, there exists a uniform $K_{[N]}$ such that, for any $\ell\geq\ell_0'$,
\be\label{improved-growth}
0\leq\mI_\ell\leq\frac{K_{[N]}}{\eta_\ell^{N}}\,.
\ee
\end{proposition}

\begin{proof}
As already pointed out in Remark \ref{rmk:highdiag}, the approximate diagonalization may be continued up to arbitrary order $-N/2$, $N\in\mN$, $N\geq2$, yielding a remainder in $\Psi^{-N/2}.$ Precisely,  for any $N\geq2$, there is an invertible
$\cS_{\xi,[N]}\in\Id+\Psi^{-\frac32}$ such that
\be\label{high-diag}
\cL_{\xi,[N]}:=\cS_{\xi,[N]}^{-1}\cL_\xi\cS_{\xi,[N]}
=\cL_{\xi,[N]}^{\rm diag}+\cR_{\xi,[N]},\qquad
\cR_{\xi,[N]}\in\Psi^{-N/2},
\ee
where $\cL_{\xi,[N]}^{\rm diag}$ is diagonal and differs from $\diag\big(\cL_{\xi}^+,\cL_{\xi}^-\big)$ by an operator in $\Psi^{-1}.$ 
To proceed, we first construct the eigenfunctions of
$\cL_{\xi,[N]}^{\rm diag}$. Writing
$\cL_{\xi,[N]}^{\rm diag}=\cL_\xi^{\rm app}+\cB_{\xi,[N]}$,
with $\cB_{\xi,[N]}\in\Psi^{-1}$ diagonal, and following
the perturbation argument as in Section \ref{sec:resolvent} separately for each
diagonal entry, we obtain eigenfunctions
$\vp_{{\rm app},\ell,[N]}^\pm$ satisfying the same Sobolev
estimates as $\vp_{{\rm app},\ell}^\pm$. From there, 
we construct a basis of the spectral subspace of $\frL_\xi$
as in Step 5,
\[
\vp_{\ell,[N]}^\pm
:=\cT_\xi\cS_{\xi,[N]}\Pi_\ell[\cL_{\xi,[N]}]
\vp_{{\rm app},\ell,[N]}^\pm.
\]
The rest of the construction may then be pursued as in Section \ref{spectralofLxi},
now benefiting from the fact that $\cR_{\xi,[N]}\in\Psi^{-N/2}$.
In particular, the symplectic orthogonalization and the
Hamiltonian symmetry allow us to obtain, for
$\ell\geq \ell_{0,[N]}'$, a representation matrix
$\bD_{\ell,[N]}(\xi)$ such that
\[
d^{+-}_{\ell,[N]}(\xi)\stackrel{\ell\to\infty}{=}
\cO\left(\eta_\ell^{-\frac{N}{2}}\right)\,.
\]
It is useful to note that, though $\bD_{\ell,[N]}(\xi)$ and $
\bD_{\ell}(\xi)$ are a priori distinct, they are similar (when they are both defined), since they both represent $\frL_\xi$ on the same spectral subspace, and thus yield the same discriminant $\Delta_{\ell,\xi}$. 
Therefore when $\ell\geq \ell_{0,[N]}'$,
\[
\mI_\ell=\mI_{\ell,[N]}\leq \max_{\Sigma_{\ell}}\left(-4\frac{\gamma_{\ell,[N]}^-}{\gamma_{\ell,[N]}^+}|d_{\ell,[N]}^{-+}|^2\right)
\,\stackrel{\ell\to\infty}{=}\cO(\eta_\ell^{-N})\,.
\]
This provides a bound similar to \eqref{improved-growth} when $\ell\geq \ell_{0,[N]}'$ and this is extended to the full range $\ell\geq \ell_0'$ by increasing the constant if necessary.
\end{proof}

Note that deriving an estimate such as \eqref{improved-growth} for a non intrinsic index $I_\ell$ would be significantly more cumbersome. See for instance \cite{HI-book}---notably \cite[Remark~2.14]{HI-book}---for related discussions on central manifolds that are non unique but share a common Taylor expansion.

In the following proposition, we provide a description of the asymptotic shape of unstable bubbles. To prepare this description, recalling \eqref{exactspectrum}, \eqref{def-Delta}, and Lemma~\ref{l:concave}, we set
\begin{align}\label{def:mell}
m_{\ell}&:=m_{\ell,\ueta_\ell^{\rm max}}\,,&
\omega_{{\rm h},\ell}&:\equiv \f12\,.
\end{align}
\begin{proposition}\label{prop-shape}
Within the framework, notation and assumptions of item (i) of Proposition~\ref{localization}, we may enforce that for some uniform $K$, 
\begin{enumerate}
\item The set $\Sigma_\ell$ is a closed interval $[\ueta_{\ell,-},\ueta_{\ell,+}]$ such that
\[
\left|\ueta_{\ell,\pm}-\left(\ueta_\ell^{\rm max}\pm (c\,C_{\f12})^{-1}\,\eta_\ell^{\f12}\mI_\ell^{\f12}\right)\right|\leq K\,\mI_\ell^{\f12}\,.
\]
\item There hold
\begin{align*}
\left|\min_{\Sigma_\ell}(m_{\ell,\cdot})-\left(m_\ell-\,C_{\f12}^{-1}\,\eta_\ell^{\f12}\,\mI_\ell^{\f12}\right)\right|\leq K\,\mI_\ell^{\f12}\,,\\
\left|\max_{\Sigma_\ell}(m_{\ell,\cdot})-\left(m_\ell+\,C_{\f12}^{-1}\,\eta_\ell^{\f12}\,\mI_\ell^{\f12}\right)\right|\leq K\,\mI_\ell^{\f12}\,.
\end{align*}
\item If $I:=\{\,\ell\in\mN\,;\,\ell\geq\ell_0'\ ,\ I_\ell\neq0\,\}$ is infinite, then, when $\ell\to\infty$ with $\ell\in I$, the scaled bubble
\[
\left\{\,\frac{2\Re(\lambda_\ell^\sharp(\ueta))}{\mI_\ell^{\f12}}
+\i\frac{\Im(\lambda_\ell^\sharp(\ueta))-m_\ell}{C_{\f12}^{-1}\eta_\ell^{\f12}\mI_\ell^{\f12}}\,;\,(\ueta,\sharp)\in\Sigma_\ell\times\{+,-\}\,\right\}
\]
converges to $\left\{\,\lambda\in\mC\,;\,|\lambda|=1\,\right\}$.
\item There hold 
\begin{align*}
0\leq \max_{\Sigma_\ell}(m_{\ell,\cdot})-\min_{[\ueta_{\ell,+},\eta_\ell+\iota_0]}\left(m_{\ell,\cdot}-\f12\sqrt{-\Delta_{\ell,\cdot}}\right)\leq K\,\mI_\ell^{\f12}\,\eta_\ell^{-\f12}\,,\\
0\leq \max_{[\eta_\ell-\iota_0,\ueta_{\ell,-}]}\left(m_{\ell,\cdot}+\f12\sqrt{-\Delta_{\ell,\cdot}}\right)-\min_{\Sigma_\ell}(m_{\ell,\cdot})\leq K\,\mI_\ell^{\f12}\,\eta_\ell^{-\f12}\,.
\end{align*}
\end{enumerate}
\end{proposition}
Let us point out that one may also prove that all the above $K$-inequalities are sharp. In particular, sharpness in item (iv) yields the strict inequalities for $m_{\ell,\pm}$ in item (ii) of Theorem~\ref{thm-shape}.

\begin{proof}
From the continuity and strict concavity it follows that $\Sigma_\ell$ is a closed interval. Moreover from \eqref{2nd-deriv} it follows that
\be\label{asymp-re}
\Delta_{\ell,\ueta}\,\stackrel{\ell\to\infty}{=}\,\mI_\ell
-\eta_\ell^{-1}\left(\,c^2\,C_{\f12}^2\,
+\cO(\eta_{\ell}^{-\f12})\right)\left(\ueta-\ueta_\ell^{\rm max}\right)^2\,,
\ee
uniformly in $\ueta\in[\eta_\ell-\iota_0,\eta_\ell+\iota_0]$. This leads to the expansions of $\ueta_{\ell,\pm}$ through $\Delta_{\ell,\ueta_{\ell,\pm}}=0$.

Likewise from 
\[
\p_\xi (m_{\ell,\cdot})(\ueta)\stackrel{\ell\to\infty}{=}c+\cO(\eta_\ell^{-\f12})
\]
stems that $m_{\ell,\cdot}$ is strictly increasing and that
\be\label{asymp-im}
m_{\ell,\ueta}\stackrel{\ell\to\infty}{=}m_\ell+\left(c+\cO(\eta_\ell^{-\f12})\right)(\ueta-\ueta_\ell^{\rm max})
\ee
uniformly in $\ueta\in[\eta_\ell-\iota_0,\eta_\ell+\iota_0]$. This implies
\begin{align*}
\min_{\Sigma_\ell}(m_{\ell,\cdot})&=\,m_{\ell,\ueta_{\ell,-}}\,,&
\max_{\Sigma_\ell}(m_{\ell,\cdot})&=\,m_{\ell,\ueta_{\ell,+}}\,,
\end{align*}
and the corresponding expansions.

Combining \eqref{asymp-re} with \eqref{asymp-im} gives
\[
\Delta_{\ell,\ueta}+
\eta_\ell^{-1}\left(\,\,C_{\f12}^2\,
+\cO(\eta_{\ell}^{-\f12})\right)\left(m_{\ell,\ueta}-m_\ell\right)^2\,=\,\mI_\ell
\]
which yields the claimed convergence of the shape of unstable bubbles.

There remains to prove item (iv). Let us recall that $m_{\ell,\cdot}$ is increasing and note that
\begin{align*}
-\Delta_{\ell,\ueta}-4\,(m_{\ell,\ueta}-m_{\ell,\ueta_{\ell,+}})^2
&\stackrel{\ell\to\infty}{=}\,-\p_\xi(\Delta_{\ell,\cdot})(\ueta_{\ell,+})\,(\ueta-\ueta_{\ell,+})
-4\,(c^2+\cO(\eta_\ell^{-\f12}))\,(\ueta-\ueta_{\ell,+})^2\,.
\end{align*} 
Thus, when $\ueta\in [\ueta_{\ell,+},\eta_\ell+\iota_0]$, 
\[
m_{\ell, \ueta}-\f12\sqrt{-\Delta_{\ell, \ueta}}\leq m_{\ell,\ueta_{\ell,+}}
\]
implies
\[
\ueta_{\ell,+}\leq \ueta \leq 
\ueta_{\ell,+}+\left(-\p_\xi(\Delta_{\ell,\cdot})(\ueta_{\ell,+})\right)\left(
\frac{1}{4c^2}+\cO(\eta_\ell^{-\f12})\right)\,.
\]
As a result, for some $K'$,
\begin{align*}
m_{\ell,\ueta_{\ell,+}}
&-\min_{[\ueta_{\ell,+},\eta_\ell+\iota_0]}\left(m_{\ell,\cdot}-\f12\sqrt{-\Delta_{\ell,\cdot}}\right)\\
&\leq \max_{\left[\ueta_{\ell,+},\,\ueta_{\ell,+}
+\left(-\p_\xi(\Delta_{\ell,\cdot})(\ueta_{\ell,+})\right)\left(
\frac{1}{4c^2}+K'\,\eta_\ell^{-\f12}\right)\right]}\!\f12\sqrt{-\Delta_{\ell,\cdot}}\\
&\leq 
\left(-\p_\xi(\Delta_{\ell,\cdot})(\ueta_{\ell,+})\right)\left(
\frac{1}{4c}+\cO(\eta_\ell^{-\f12})\right)
\,\stackrel{\ell\to\infty}{=}\,\cO(\mI_\ell^{\f12}\,\eta_\ell^{-\f12})\,.
\end{align*}
The remaining bound is proved similarly.
\end{proof}

Combined with  Proposition~\ref{localization}, Proposition~\ref{prop-shape} provides all the geometrical elements of Theorem~\ref{thm-shape}. Let us provide some comments to facilitate this identification. Firstly, note that Theorem~\ref{thm-shape} is expressed in terms of Floquet exponent classes $\xi=[\ueta]\in\mR/\kappa\mZ$ and frequency gap label $\ell$ instead of $\ueta$ and $\eta_\ell^{\f12}$, but the transfer is immediate since the spectrum depends $\kappa\mZ$-periodically on the Floquet exponent and
\[
\eta_\ell^{\f12}\stackrel{\ell\to\infty}{\sim}\f12C_{\f12}^{-1}\kappa\ell\,. 
\]
Secondly note that the spectral complex ball of Theorem~\ref{thm-shape} is centered on $\i m_\ell$ instead of $\i \sigma_\ell$, but since the ball is of radius $\cO(1)$ whereas the distance between $\i m_\ell$ and $\i\sigma_\ell$ is $\cO(\eta_\ell^{-\f12})$, the difference is immaterial. Combining the foregoing observations with item (ii) of Proposition~\ref{prop-shape} and \eqref{sigma_ell}, we identify $\omega_{\rm ver}$ and $m$ appearing in Theorem~\ref{thm-shape} as
\[
\omega_{\rm ver}=\frac{\kappa}{2C_{\f12}^2}\,,\qquad m=\frac{c\kappa^2}{4C_{\f12}^2}\,.
\]
We omit to mention other similar obviously irrelevant variations. 

\subsection{Analyticity and nontriviality of the indices}
\label{section-analyticity}

So far we have gathered all the elements to prove Theorems~\ref{thm-main} and~\ref{thm-shape} except for those focused on the description of how often $\mI_\ell$ may vanish. This is the only target of the present subsection.

Throughout this section, we restore---or introduce---the marks of the dependence on the wave parameters $(\kappa,s)$. Likewise we also mark the dependence on $\delta_0$ and $\iota_0$. In particular, we denote by $\mI_\ell^{\delta_0,\iota_0}(\kappa,s)$ the index defined in \eqref{def:Iell}, where $\delta_0$ specifies the radius of the ball used for spectral localization.

As a preliminary, note that to compare periodic functions with different periods, we choose to scale periods according to 
\begin{align*}
\cD_\kappa(f)(\tilde{y})&:=\,f\left(\frac{\tilde{y}}{\kappa}\right)\,,&
\cD_\kappa(a)(\tilde{y},\tilde{z},\tilde{\eta})&:=\,a\left(\frac{\tilde{y}}{\kappa},\frac{\tilde{z}}{\kappa},\kappa\,\tilde{\eta}\right)\,,&
\cD_\kappa(b)(\tilde{y},\tilde{\eta})&:=\,b\left(\frac{\tilde{y}}{\kappa},\kappa\,\tilde{\eta}\right)\,.
\end{align*}
This uniformizes period to $2\pi$, as in item \upshape{(ii)} of Proposition~\ref{prop:additional-properties}. Similarly it is convenient to perform a change of unknowns and variables so as to render the quantization, and the associated Sobolev norms, independent of both the period and the background wave. To do so, we introduce
\begin{align*}
\cD_{\kappa,s}(f)(\tilde{y})&:=\,\left(\sqrt{X_{\kappa,s}'}f\right)\left(\frac{\tilde{y}}{\kappa}\right)\,,
\end{align*}
so as to enforce
\begin{align*}
\cD_{\kappa,s}\Op_{\kappa,X_{\kappa,s},{\rm per},\xi}(b)\cD_{\kappa,s}^{-1}
\,=\,\Op_{1,\Id_\mR,{\per},\frac{\xi}{\kappa}}(\cD_\kappa(b))\,.
\end{align*}

To benefit fully from the above discussion it is convenient to slightly modify the definition of $\xi$-shifted Sobolev norms, given by \eqref{shifted-norm}, by replacing the original $Q_{\kappa,X_{\kappa,s},\xi}^\tau$ with
\begin{align*}
\Op_{\kappa,X_{\kappa,s},{\rm per},\xi}((y,\eta)\mapsto \kappa^{\f12-\tau}\,\langle \eta\rangle_\kappa^{\tau})\,.
\end{align*}
The change is immaterial to the fixed-wave analysis. After this change, we have
\begin{align*}
\left\|\cD_{\kappa,s}^{-1}(g)\right\|_{H_{\kappa,X_{\kappa,s},\xi}^\tau(\mT_\kappa)}
=\left\|g\right\|_{H_{1,\Id_\mR,\frac{\xi}{\kappa}}^\tau(\mT_1)}\,.
\end{align*}
We implicitly stick to this alteration along the present subsection.

The main goal of the present subsection is the following proposition.

\begin{proposition}\label{thm-analy-index}
Let $s_*>0$ and $0<\kappa_*<\kappa^*$. Set $\Omega_*:=[\kappa_*,\kappa^*]\times[-s_*,s_*]$.\\
There exist positive $\ell_*'$, $\iota_*$, $\delta_*$, $\sigma_*'$, $r_*$ and $r_*'$ such that 
\begin{enumerate}
\item Proposition~\ref{localization} and its consequences apply with this choice of constants for any wave of parameters $(\kappa,s)$ belonging to $\Omega_*$.
\item For any $\ell\in\mN$, $\ell\geq \ell_*'$, and any $\kappa\in [\kappa_*,\kappa^*]$, the function $\mI_\ell^{\delta_*,\iota_*}(\kappa,\cdot):\,[-s_*,s_*]\to[0,\infty)$ is real-analytic up to local reparametrization.
\end{enumerate}
\end{proposition}

\begin{proof}
 The uniformization of the constants encoded by item (i) follows from item (ii) of Proposition~\ref{prop:additional-properties}. Indeed, the single-wave $0$-constants arise by requiring $J$, $\ell_0'$, $\iota_0^{-1}$, $\delta_0^{-1}$, $\sigma_0'$, $r_0^{-1}$ and $r_0'$ to be sufficiently large compared to a finite number of
\begin{align*}
\|f\|_{L^\infty(\mT_\kappa)}\,,&&
\|b\|_{L^\infty(\mT_\kappa\times\mR)}\,.&&
\end{align*}
To uniformize the argument with $*$-constants one requires\footnote{We do not change the notation for $J$ but it must also be changed from a $J_0$ to a $J_*$.} $J$, $\ell_*'$, $\iota_*^{-1}$, $\delta_*^{-1}$, $\sigma_*'$, $r_*^{-1}$ and $r_*'$ to be sufficiently large compared to those finite number of analogous
\begin{align*}
\sup_{(\kappa,s)\in\Omega_*}\|\cD_\kappa(f)\|_{L^\infty(\mT_1)}\,,&&
\sup_{(\kappa,s)\in\Omega_*}\|\cD_\kappa(b)\|_{L^\infty(\mT_1\times\mR)}\,,&&
\end{align*}
 whose finiteness stems from item (ii) of Proposition~\ref{prop:additional-properties}, through \eqref{ycoordinates}--\eqref{def-dsws} and the symbolic calculus. 
The list of $f$s and $b$s involved in the argument is finite but large and providing its exact explicit form would bring no further insight but require a tedious book-keeping. 

 Therefore we concentrate on reviewing how fixed-$\kappa$ real-analyticity up to local reparametrization is propagated through the whole single-wave argument. Let us make explicit that throughout the rest of the proof $\kappa$ is fixed and, even when frequency parameters are involved, we track local analyticity in all the remaining parameters after reparametrization in $s$.

At the beginning of the analysis, Proposition~\ref{prop:additional-properties} endows us with the expected regularity for 
$\cD_\kappa(d_{\kappa,s})$ and $\cD_\kappa(w_{\kappa,s})$, hence also for $\cD_\kappa(X'_{\kappa,s})$ and $\cD_\kappa(a_{\kappa,s,{\rm DN}})$. This is transferred to $\cD_\kappa(b_{\kappa,s,{\rm DN}})$ by Proposition~\ref{prop-exp-amplitude} (and the accompanying \eqref{pseudo-analytic1}). In turn this regularity is readily kept along the explicit symbolic manipulations of the approximate diagonalization. Likewise it is readily transferred to the equally explicit $\Lambda_{\kappa,s,{\rm cst}}^{\pm}(\kappa\,\cdot\,)$.

Then $\eta_\ell(\kappa,s)/\kappa$ inherits the expected regularity from it through the implicit function theorem applied to $(s,\tilde{\eta})\mapsto F_{\kappa,s}(\kappa\tilde{\eta},\kappa\ell)$, with $F_{\kappa,s}$ defined as in \eqref{def:Fetaell}. It is then passed also to $\sigma_{\kappa,s,\ell}$ through the explicit formula \eqref{kell_xisell}. Note however that the argument does not provide analyticity in $\ell^{-1}$.

Then, through Proposition~\ref{prop-analytic-GN} (and the accompanying \eqref{pseudo-analytic2}-\eqref{pseudo-analytic3}), regularity of symbols is transferred to regularity of operators for the strong operator topology. In particular, we observe that uniformly in $\widetilde{\lambda}\in\p B_{\delta_*}(0)$, $R_{\i \sigma_{\kappa,s,\ell}+\widetilde{\lambda}}[\cD_{\kappa,s}\frL_{\kappa,s,\eta_\ell(\kappa,s)+\widetilde{\ueta}}\cD_{\kappa,s}^{-1}]$ has the required regularity as a bounded operator from $L^2(\mT_1)$ to $L^2(\mT_1)$, when $\widetilde{\ueta}$ is restricted to vary in $[-\iota_*,\iota_*]$. This implies that the same is true for both $\cD_{\kappa,s}\Pi_{\kappa,s,\ell}[\frL_{\kappa,s,\eta_\ell(\kappa,s)+\widetilde{\ueta}}]\cD_{\kappa,s}^{-1}$ and  $\cD_{\kappa,s}\frL_{\kappa,s,\eta_\ell(\kappa,s)+\widetilde{\ueta}}\Pi_{\kappa,s,\ell}[\frL_{\kappa,s,\eta_\ell(\kappa,s)+\widetilde{\ueta}}]\cD_{\kappa,s}^{-1}$. 

At this stage, instead of tracking how the regularity is transferred to $\cP_{\kappa,s,\eta_\ell(\kappa,s)+\widetilde{\ueta}}$, we take the following shortcut. For any $\kappa\in [\kappa_{*},\kappa^{*}],$ any $(s_0,\widetilde{\eta}_0)\in [-s_{*}, s_{*}]\times [-\iota_*,\iota_*]$, one may define, when  $(s,\widetilde{\eta})$ is sufficiently close to $(s_0,\widetilde{\eta}_0)$, two independent functions
\begin{align*}
\tilde{\vp}_{\kappa,s,\ell}^{+,\kappa,s_0,\widetilde{\eta}_0}(\cdot,\eta_\ell(\kappa,s)+\widetilde{\ueta})
&:=\cD_{\kappa,s}\Pi_{\kappa,s,\ell}[\frL_{\kappa,s,\eta_\ell(\kappa,s)+\widetilde{\ueta}}]\cD_{\kappa,s}^{-1}
\cD_{\kappa,s_0}\vp_{\kappa,s_0,\ell}^+(\cdot,\eta_\ell(\kappa,s_0)+\widetilde{\ueta}_0)\,,\\
\tilde{\vp}_{\kappa,s,\ell}^{-,\kappa,s_0,\widetilde{\eta}_0}(\cdot,\eta_\ell(\kappa,s)+\widetilde{\ueta})
&:=\cD_{\kappa,s}\Pi_{\kappa,s,\ell}[\frL_{\kappa,s,\eta_\ell(\kappa,s)+\widetilde{\ueta}}]\cD_{\kappa,s}^{-1}
\cD_{\kappa,s_0}\vp_{\kappa,s_0,\ell}^-(\cdot,\eta_\ell(\kappa,s_0)+\widetilde{\ueta}_0)\,.
\end{align*}
They immediately inherit the required regularity and so do 
\begin{align*}
\cD_{\kappa,s}\frL_{\kappa,s,\eta_\ell(\kappa,s)+\widetilde{\ueta}}\cD_{\kappa,s}^{-1}\,
\tilde{\vp}_{\kappa,s,\ell}^{+,\kappa,s_0,\widetilde{\eta}_0}(\cdot,\eta_\ell(\kappa,s)+\widetilde{\ueta})\,,&&
\cD_{\kappa,s}\frL_{\kappa,s,\eta_\ell(\kappa,s)+\widetilde{\ueta}}\cD_{\kappa,s}^{-1}\,
\tilde{\vp}_{\kappa,s,\ell}^{-,\kappa,s_0,\widetilde{\eta}_0}(\cdot,\eta_\ell(\kappa,s)+\widetilde{\ueta})\,.
\end{align*}
From there, performing a suitable orthonormalization starting as in \eqref{defpsi12}, one obtains a matrix $\tilde{\bD}^{\kappa,s_0,\widetilde{\eta}_0}_{\kappa,s,\ell}(\eta_\ell(\kappa,s)+\widetilde{\ueta})$ with the required regularity near $(s_0,\widetilde{\eta}_0)$, that is similar to the original $\bD_{\kappa,s,\ell}(\eta_\ell(\kappa,s)+\widetilde{\ueta})$. 
Hence, as a result, their common discriminant $\Delta_{\kappa,s,\ell,\eta_\ell(\kappa,s)+\widetilde{\ueta}}$ has the required regularity. 

Finally it follows from Lemma~\ref{l:concave} that $\ueta_{\ell}^{\rm max}(\kappa,s)-\eta_\ell(\kappa,s)$ inherits this regularity through the implicit function theorem applied to $(s,\tilde{\ueta})\mapsto \p_\xi\Delta_{\kappa,s,\ell,\eta_\ell(\kappa,s)+\widetilde{\ueta}}$. This provides the final regularity for $\mI_\ell(\kappa,s)=\Delta_{\kappa,s,\ell,\ueta_{\ell}^{\rm max}(\kappa,s)}$.
\end{proof}

Now there only remains to connect our analysis with known small-amplitude results. We begin by checking the consistency of our location of approximate crossings---designed to be accurate in the large frequency gap limit $\ell\to\infty$ locally uniformly in $(\kappa,s)$---with the fixed $\ell$ small-amplitude limit.
\begin{lemma}\label{l:crossing}
With notation as in Proposition~\ref{thm-analy-index}, there exists $K_*>0$ such that for any $\ell\in\mN$, $\ell\geq \ell_*'$ and any $(\kappa,s)\in\Omega_*$,
\begin{align*}
\left|\eta_\ell(\kappa,s)-\frac14\frac{(\kappa\ell-\gamma_0(\kappa))^2}{\gamma_0(\kappa)}\right|
&\leq K_*\left(\ell^2\,s^2+\frac{1}{\ell^2}\right)\,,\\
\left|\sigma_\ell(\kappa,s)-\frac14\left(\frac{(\kappa\ell)^2}{\gamma_0(\kappa)}-\gamma_0(\kappa)\right)\right|
&\leq K_*\left(\ell^2\,s^2+\frac{1}{\ell^2}\right)\,.
\end{align*}
\end{lemma}

\begin{proof} Let us first observe that in \eqref{etaellasymptotic} and \eqref{sigma_ell} the $\cO(\ell^{-2})$ remainders are now uniform over the compact $\Omega_*$. Thus it is sufficient to derive small-amplitude asymptotics for $c_{\kappa,s}$, $C^{\kappa,s}_{\f12}$, $C^{\kappa,s}_0$ and $C^{\kappa,s}_{-\f{1}{2}}$ defined in \eqref{ycoordinates}, \eqref{def:Cp12}, \eqref{def:C0}, \eqref{def:Cm12}. In turn, direct computations give
\begin{align*}
c_{\kappa,s}&=1+\cO(s^2)\,,&
C^{\kappa,s}_{\f12}&=\sqrt{\gamma_0(\kappa)}+\cO(s^2)\,,&
C^{\kappa,s}_0&=\cO(s^2)\,,&
C^{\kappa,s}_{-\f{1}{2}}&=\cO(s^2)\,.
\end{align*}
uniformly over $\Omega_*$. Hence the result.
\end{proof}

For the sake of comparison we introduce the zero-amplitude dispersion relations
\be
\Lambda_{\kappa,0}^{\pm}(\eta):=\i\left(\eta\pm\sqrt{\gamma_0(\kappa)}\sqrt{\eta\tanh(\eta)}\right)
\ee
(see for instance \cite[Eq. (4.16)]{Hur-Yang-ARMA}) and complete the by-now classical zero-amplitude crossing analysis with $\ell\to\infty$ asymptotics.

\begin{lemma}\label{l:crossing0}
For any $0<\kappa_*<\kappa^*$, there exists $K'_*>0$ such that for any $\ell\in\mN$, $\ell\geq 2$ and any $\kappa\in[\kappa_*,\kappa^*]$, there exists a unique $\eta_{0,\ell}(\kappa)\in(0,\infty)$ such that $\Lambda_{\kappa,0}^{+}(\eta_{0,\ell}(\kappa))=\Lambda_{\kappa,0}^{-}(\eta_{0,\ell}(\kappa)+\kappa\ell)$, and, moreover,
\begin{align*}
\left|\eta_{0,\ell}(\kappa)-\frac14\frac{(\kappa\ell-\gamma_0(\kappa))^2}{\gamma_0(\kappa)}\right|
&\leq \frac{K_*'}{\ell^2}\,,
\end{align*}
and, setting $\sigma_{0,\ell}(\kappa):=\Im(\Lambda_{\kappa,0}^{+}(\eta_{0,\ell}(\kappa)))$,
\begin{align*}
\left|\sigma_{0,\ell}(\kappa)-\frac14\left(\frac{(\kappa\ell)^2}{\gamma_0(\kappa)}-\gamma_0(\kappa)\right)\right|
&\leq \frac{K_*'}{\ell^2}\,.
\end{align*}
\end{lemma}

\begin{proof}
The existence and uniqueness is a direct restatement of \cite[Lemmas~6.1 and~6.2]{Hur-Yang-ARMA}. 
The expansions are derived exactly as were derived\footnote{At a formal algebraic level note that one transforms $\Lambda_{\kappa,s,{\rm cst}}^{\pm}$, defined in \eqref{def:Lambdacon}, into $\Lambda_{\kappa,0}^{\pm}$ by replacing $c_{\kappa,s}$, $C^{\kappa,s}_{\f12}$, $C^{\kappa,s}_0$ and $C^{\kappa,s}_{-\f{1}{2}}$ with their $s\to0$ limits $1$, $\sqrt{\gamma_0(\kappa)}$, $0$, $0$, and replacing $J$ and $\tanh(\eta)$ with $0$ and $\sqrt{\tanh(\eta)}$.} \eqref{etaellasymptotic} and \eqref{sigma_ell}.
\end{proof}

We may now bring in the small-amplitude results of \cite{berti-highfreq} so as to help us check nontriviality of our instability indices.

\begin{theorem}\label{thm:BCMV-restatement}
For any $\ell\in\mN$, $\ell\geq 2$, there exists a discrete set $\mathfrak{D}_\ell\subset (0,\infty)$ such that  for any $\kappa\in (0,\infty)\setminus \mathfrak{D}_\ell$, there exists $s_\ell(\kappa)>0$ and a continuous map $[-s_\ell(\kappa),s_\ell(\kappa)]\to \mR\times\mC$, $s\mapsto (\eta^s_\ell(\kappa),\lambda^s_\ell(\kappa))$ such that
\begin{align*}
\eta^0_{\ell}(\kappa)&=\eta_{0,\ell}(\kappa)\,,&
\lambda^0_{\ell}(\kappa)&=\i\sigma_{0,\ell}(\kappa)\,,
\end{align*}
and for any $0<|s|\leq s_\ell(\kappa)$,
\begin{align*}
\lambda^s_\ell(\kappa)&\in \sigma(\fL_{\kappa,s,\eta^s_\ell(\kappa)})\,,&
\Re(\lambda^s_\ell(\kappa))&>0\,.
\end{align*}
\end{theorem}

This is a reformulation of part of \cite[Theorem~1.2]{berti-highfreq}. Let us indicate in which ways the original formulation differs. In \cite{berti-highfreq} the 
 period is normalized to $2\pi$
and the Bernoulli constant to zero, whereas here both the
reference and conformal mean depths are normalized to $1$.
Thus, after a vertical translation and a spatial rescaling,
our wave with parameters $(\kappa,s)$ corresponds to a wave
in \cite{berti-highfreq} with parameters
$\mathrm{h}=\kappa\big(1+\frac{B(\kappa,s)}{\gamma(\kappa,s)}\big)=\kappa+\cO(s^2),\,
\epsilon=\kappa\sinh(\kappa)s+\cO(s^2).$
In particular, along our fixed-$\kappa$ curve, $\mathrm{h}$
may vary with $s$ but converges to $\kappa$ as $s\to0$.
This is immaterial since the instability result of
\cite{berti-highfreq} is locally uniform in $\mathrm{h}$
away from the zeros of $\beta_1^{(\ell)}$, as follows
from the analytic dependence on $\mathrm{h}.$

We have now all the ingredients at hand to deduce the claimed nontriviality.

\begin{proposition}\label{thm:finite-zeros}
With notation from Proposition~\ref{thm-analy-index} and Theorem~\ref{thm:BCMV-restatement},\\
there exists $\ell_*''\in\mN$, $\ell_*''\geq \ell_*'$ such that for any $\ell\in\mN$, $\ell\geq \ell_*''$, for any $\kappa\in [\kappa_*,\kappa^*]\cap (0,\infty)\setminus \mathfrak{D}_\ell$,\\ $\mI_\ell^{\delta_*,\iota_*}(\kappa,\cdot)$ is not constantly zero.
\end{proposition}

\begin{proof}
By combining Lemmas~\ref{l:crossing} and~\ref{l:crossing0} we may obtain $\ell_*''\geq \ell_*'$ such that for any $\ell\in\mN$, $\ell\geq \ell_*''$, for any $\kappa\in [\kappa_*,\kappa^*]$,
\begin{align*}
|\eta_{0,\ell}(\kappa)-\eta_\ell(\kappa,0)|&<\iota_*\,,&
|\sigma_{0,\ell}(\kappa)-\sigma_\ell(\kappa,0)|&<\delta_*\,.
\end{align*}
If moreover $\kappa\in [\kappa_*,\kappa^*]\cap (0,\infty)\setminus \mathfrak{D}_\ell$, we obtain, by continuity in $s$ at fixed $\kappa$, that if $s$ is sufficiently small, then
\begin{align*}
|\eta^s_\ell(\kappa)-\eta_\ell(\kappa,s)|&<\iota_*\,,&
|\lambda^s_\ell(\kappa)-\i \sigma_\ell(\kappa,s)|&<\delta_*\,,
\end{align*}
so that, when furthermore $s\neq0$, Proposition~\ref{prop-key} implies $\mI_\ell^{\delta_*,\iota_*}(\kappa,s)\neq0$ since $\Re(\lambda^s_\ell(\kappa))>0$.
\end{proof}

\subsection{Proofs of Theorems~\ref{thm-main} and~\ref{thm-shape}}

\begin{proof}[Proof of Theorem~\ref{thm-main}]

With notation from Propositions~\ref{thm-analy-index} and~\ref{thm:finite-zeros}, we set
\[
\mB_{0,*}:=\bigcap_{\substack{\ell \in\mN,\\\ell\geq \ell_*''}}\left\{\,\kappa\in[\kappa_*,\kappa^*]\,;\,\mI_\ell^{\delta_*,\iota_*}(\kappa,\cdot)\equiv0\,\right\}\,,\qquad\mB_{*,\kappa}:=\bigcap_{\substack{\ell \in\mN,\\\ell\geq \ell_*''}}\mI_\ell^{\delta_*,\iota_*}(\kappa,\cdot)^{-1}(\{0\})\,.
\]
It follows from Proposition~\ref{prop-key} that $s\in [-s_*,s_*]\setminus \mB_{*,\kappa}$ implies that the wave of parameters $(\kappa,s)$ is spectrally exponentially unstable. 

Moreover it follows from Proposition~\ref{thm:finite-zeros} that 
\[
\mB_{0,*}\subset [\kappa_*,\kappa^*]\cap \mathfrak{D}_{\ell_*''}
\]
thus that $\mB_{0,*}$ is finite (as the intersection of a discrete set with a compact set). Moreover it follows from item (ii) of Proposition~\ref{thm-analy-index} that each $[-s_*,s_*]\cap\mI_\ell^{\delta_*,\iota_*}(\kappa,\cdot)^{-1}(\{0\})$ is either finite or equal to $[-s_*,s_*]$. Thus when $\kappa\in [\kappa_*,\kappa^*]\setminus \mB_{0,*}$, $\mB_{*,\kappa}$ is indeed finite since it is included in at least one such finite set.
\end{proof}

\begin{proof}[Proof of Theorem~\ref{thm-shape}]
With notation from Propositions~\ref{thm-analy-index} and~\ref{thm:finite-zeros}, we choose the $\ell_*^{\rm thm}$ of Theorem~\ref{thm-shape} to be equal to $\ell_*''$ and set
\begin{align*}
\mF_{\ell}&:=
\left\{\,\kappa\in[\kappa_*,\kappa^*]\,;\,
\mI_\ell^{\delta_*,\iota_*}(\kappa,\cdot)\equiv0\,\right\}\,.
\end{align*}
Again it follows from Proposition~\ref{thm:finite-zeros} that for every $\ell\in\mN$ such that $\ell\geq \ell_*''$, 
\[
\mF_\ell\subset [\kappa_*,\kappa^*]\cap \mathfrak{D}_{\ell}
\]
thus that $\mF_\ell$ is finite.

The decay of $\mI_\ell$ beyond all algebraic orders in $\ell$ follows from Proposition~\ref{prop-improved-growth}.
The description of the spectral shape follows by combining item (ii) of Proposition~\ref{localization} with Proposition~\ref{prop-shape}. However, to conclude, we must ensure that item (ii) of Proposition~\ref{localization} also covers the eigenvalues
\[
\lambda\in\sigma(\frL_{\kappa,s,\xi})\cap B_{\delta_*}(\i\sigma_\ell(\kappa,s))
\]
for some $\ell\in\mN$ with $\ell\geq \ell_*''$ and $\xi\in\mR\setminus\left([\eta_\ell(\kappa,s)-\iota_*,\eta_\ell(\kappa,s)+\iota_*]+\kappa\mZ\right)$, that are not covered by items (i) and (iii) of Proposition~\ref{localization}. It follows from Lemma~\ref{lem-crossing} and Corollary~\ref{first-loc} that there exist some uniform positive constants $\delta_*'$, $\iota^*$, and $K_*$ such that those eigenvalues are included in the eigenvalues such that $\lambda\in \sigma(\frL_{\kappa,s,\xi})\cap B_{K_*/\langle\lambda\rangle}(\Lambda^{\sharp}_{\rm cst}(\ueta))$ for some $\ell\in\mN$ with $\ell\geq \ell_*''$, $\ueta\in\mR$, $\iota_*\leq|\ueta-\eta_\ell^\sharp(\kappa,s)|\leq \iota^*$, $\sharp\in\{-,+\}$, $\xi\in\ueta+\kappa\mZ$,
\[
\Lambda^{\sharp}_{\rm cst}(\ueta)\notin\bigcup_{\substack{\ell'\in\mN\,,\\\ell'\geq\ell_*'}} B_{\delta_*'}(\i\sigma_{\ell'}(\kappa,s))\,.
\]
Therefore it is sufficient to choose the $\sigma_*^{\rm thm}$ of Theorem~\ref{thm-shape} sufficiently large to enforce
\[
\sigma_*^{\rm thm}-\frac{K_*}{\langle\sigma_*^{\rm thm}\rangle}\geq \max\left\{\,\sigma_*'\,;\,r_*'\,(\delta_*')^{-2}\,\right\}\,.
\]
\end{proof}

\appendix

\section{Existence theory}
\label{appendix-existence}

We provide here the proof of Proposition~\ref{prop:additional-properties} and some elements facilitating the recognition of the results of \cite{CSV-acta} in Theorem~\ref{thm-existence} and the existence of a conformal flattening used in Subsection~\ref{s:conform}.

The main differences between the present work and \cite{CSV-acta} are that we restrict to irrotational flows and we have performed the scaling \eqref{changeofvarible} to normalize both the wave speed and the reference height to $1$.

Since our notational convention is not directly compatible with the one of \cite{CSV-acta}, here we mark the quantities of \cite{CSV-acta} with 
${}^{\rm CSV}$.

\subsection*{Wave profile equations}

We begin by recasting the wave profile equations in our coordinates in a form closer to  \cite[System~2.2]{CSV-acta}.

Let $\phi$ be the velocity potential associated with the sought profile $(\zeta,\vp)$, through
\begin{align*}
\Delta\phi&=0\textrm{ in }\Omega_{\zeta}\,,&\p_z\phi(\cdot,-1)&=0\text{ on }\mR\,,&
\phi(\cdot,\zeta(\cdot))&=\vp\text{ on }\mR\,,&
\end{align*}
where
\[
\Omega_{\zeta}=\big\{(x,z)\,;\,x\in \mR,\,-1<z<\zeta(x)\big\}\,.
\]
Then being a stationary solution to \eqref{sur-mov-uni} is equivalent to
\begin{align*}
\zeta_x(\phi_x(\cdot,\zeta(\cdot))-1)-\phi_z(\cdot,\zeta(\cdot))&=0\,,&
(\phi_x(\cdot,\zeta(\cdot))-1)^2+(\phi_z(\cdot,\zeta(\cdot)))^2+2\gamma \, \zeta&= 1+2B\,.
\end{align*}

Then we switch from a representation with a velocity potential $\phi$ to a representation with a relative stream function $\psi$, defined by 
\begin{align}\label{eqsphipsi}
\psi_z&=\phi_x -1\,,& \psi_x&=-\phi_z\,.
\end{align}
The equations above take the following form
\ba\label{eqns:ww;4;steady}
\Delta\psi&=0 && \text{in }\Omega_{\zeta}\,, \\  \psi_z(\cdot,\zeta(\cdot)) \zeta_x+\psi_x(\cdot,\zeta(\cdot))&=0&&\text{on }\mR\,,\\
 (\psi_x(\cdot,\zeta(\cdot)))^2+(\psi_z(\cdot,\zeta(\cdot)))^2+2\gamma \, \zeta&= 1+2B&&\text{on }\mR\,,\\
 \psi_x(\cdot,-1)&=0&&\text{on }\mR\,.
\ea
The second (respectively fourth) equation of \eqref{eqns:ww;4;steady} is equivalent to $\psi$ being constant on the free surface (respectively at the bottom). One of these two constants can be set to zero without loss of generality. Therefore \eqref{eqns:ww;4;steady} amounts to the existence of a constant $m$ such that
\ba\label{eqns:ww;5;steady}
\Delta\psi&=0 &&\text{in }\Omega_{\zeta}\,,\\
    \psi(\cdot,-1)&=-m &&\text{on }\mR\,,\\
  \psi(\cdot,\zeta(\cdot))&=0&&\text{on }\mR\,,\\
 (\psi_x(\cdot,\zeta(\cdot)))^2+(\psi_z(\cdot,\zeta(\cdot)))^2+2\gamma \, \zeta&= 1+2B &&\text{on }\mR\,.
\ea
Up to rescaling and renaming constants this is \cite[System~2.2]{CSV-acta} (with zero vorticity) which is the starting point of the analysis in \cite{CSV-acta}. 

To be more explicit on the effect of scaling, we note that the free-surface parametrization in \cite{CSV-acta} by $(u^{\rm CSV},v^{\rm CSV})$ is connected to ours by $(\Id_{\mR},\zeta)$ through
\[
v^{\rm CSV}=h^{\rm CSV}\,\left(1+\zeta\Big(\frac{u^{\rm CSV}}{h^{\rm CSV}}\Big)\right)\,,
\]
so that the total height constant there is connected to our Froude-like parameter $\gamma$ through
\[
\frac{1+2B}{\gamma}=\frac{Q^{\rm CSV}-2g^{\rm CSV}h^{\rm CSV}}{g^{\rm CSV}h^{\rm CSV}}\,.
\]
In particular, 
\[
\frac{1+2B}{\gamma}-2\zeta\Big(\frac{u^{\rm CSV}}{h^{\rm CSV}}\Big)\,=\,\frac{Q^{\rm CSV}-2g^{\rm CSV}v^{\rm CSV}}{g^{\rm CSV}h^{\rm CSV}}
\]
so that the non-stagnation condition, which is item (iv) in \cite[Theorem~5]{CSV-acta}, encoded by the fact that $Q^{\rm CSV}-2g^{\rm CSV}v^{\rm CSV}$ is everywhere positive is indeed equivalent to $1+2B-2\gamma\zeta$ being everywhere positive, which is item (iii) of Theorem~\ref{thm-existence}. 

To complete the derivation of Theorem~\ref{thm-existence} from the results of \cite[Theorem~5]{CSV-acta} there only remains to recall, as in the introduction, that it was already observed in \cite{CSV-acta} that for irrotational flows a graph parametrization of the free-surface is in force \cite{Varvaruca_properties} and that, combined with the nodal analysis in \cite{CSV-acta}, especially \cite[Theorem 13]{CSV-acta}, this also excludes the closed‑curve alternative (reducing the global trichotomy to a global dichotomy). 

\subsection*{Further properties}

We now prove Proposition~\ref{prop:additional-properties}. As a first comment, note that the parity properties are immediately derived from those of Theorem~\ref{thm-existence}. 

\subsubsection*{Positivities}

We begin with the discussion of item (i) involving the quantities $U$ and $V$ defined in \eqref{def-UV}. Note that since $U$ is constantly zero at zero amplitude, in order to prove that $1-U$ is everywhere positive it is sufficient to prove that it is nowhere vanishing. In turn, this follows from the following algebraic consequence of profile equations
\be\label{non-degenerate}
(1-\p_x\vp)\,(1-U)\,=\,1+2B-2\,\gamma\,\zeta\,.
\ee
Incidentally we point out that this also yields that $1-\p_x\vp$ is everywhere positive.

To study the second positivity claim, it is natural to go back to the original fluid formulation and to recognize it as the Taylor sign condition for free-boundary incompressible dynamics. Explicitly, we are going back to the scaled, co-moving, stationary version of \eqref{eqns:ww;1}
\begin{align}\label{scaled-pressure}
-\nabla P&=\left((u-1,v)\cdot\nabla\right)\bp u\\v\ep+\gamma\bp0\\1\ep\quad\textrm{on }\Omega_\zeta\,.
\end{align}
Combining with the equations at the free surface, in the form
\[
v(\cdot,\zeta(\cdot))=(u(\cdot,\zeta(\cdot))-1)\,\p_x\zeta\,,\qquad \p_xP(\cdot,\zeta(\cdot))=-\p_zP(\cdot,\zeta(\cdot))\,\p_x\zeta\,,
\]
this leads to
\[
-\bp -\p_x\zeta\\1\ep\cdot \nabla P(\cdot,\zeta(\cdot))
\,=\,(1+(\p_x\zeta)^2)\,\left(\gamma-(1-U)\p_xV\right)\,,
\]
since $U=u(\cdot,\zeta(\cdot))$ and $V=v(\cdot,\zeta(\cdot))$. Therefore the second positivity claim follows from the Taylor sign condition that we recall and recover in the following lemma.

\begin{lemma}
$\bp -\p_x\zeta\\1\ep\cdot \nabla P(\cdot,\zeta(\cdot))$ is everywhere negative.
\end{lemma}

Note that this is identical to checking that the unit outward normal derivative of $P$ is everywhere negative on the free-surface. 

\begin{proof}
Combining \eqref{scaled-pressure} with the pressure continuity at the surface and the no penetration at the bottom, one derives
\begin{align*}
\Delta P&=-\|\nabla(u,v)\|^2\leq0\quad\textrm{on }\Omega_\zeta\,,&
\p_zP(\cdot,-1)&=-\gamma<0\quad\textrm{on }\mR\,,&P(\cdot,\zeta(\cdot))&=0\quad\textrm{on }\mR\,,&
\end{align*}
where, here, $\|\cdot\|$ denotes the Frobenius norm on $2\times 2$ matrices. The domain, when considered modulo spatial periodicity, possesses enough regularity to deduce the claim from this and the Hopf lemma (noticing that $(-\p_x\zeta,1)$ is an outward normal to $\Omega_\zeta$ at the free surface).
\end{proof}

\subsubsection*{Regularity}

We now turn to the regularity properties, items (ii) and (iii) of Proposition~\ref{prop:additional-properties}. We first prove item (iii), which also implies the continuity in $s$ at fixed $\kappa$ asserted in item (ii). The choice of parametrizations ensuring the uniform bounds of item (ii) is discussed after the conformal flattening.

As a preliminary, since some of the references we quote below only state explicitly the regularity of the free surface, thus of $\zeta$, let us explain how to recover from this the regularity of $\vp$. We have proved above that 
\begin{align*}
1-\p_x\vp&>0\,,&
(\p_x\vp-1)^2\,=\,(1+(\p_x\zeta)^2)(1+2B-2\gamma\zeta)\,,
\end{align*}
which imply
\[\p_x\vp\,=\,1-\sqrt{(1+(\p_x\zeta)^2)(1+2B-2\gamma\zeta)}\,.
\]
Since $\vp$ is odd, this determines $\vp$ uniquely and transfers the regularity of $\zeta$ to $\vp$.

To establish joint analyticity we rely on Siciak's theorem \cite{Siciak} that reduces the issue to proving separate-variable analyticity with uniform control on the radius of analyticity. The functional framework of the existence theorem, \cite[Theorem~5]{CSV-acta}, already provides real-analyticity with respect to the amplitude parameter (after a local reparametrization) uniformly with respect to the spatial variable. 

In turn, the needed spatial analyticity is proved in \cite{CE-analyticity}, and the corresponding proof transforms uniform upper bounds on the H\"older norms as provided by \cite[Theorem~5]{CSV-acta} and lower bounds on the positive quantities of item (iii) from Theorem~\ref{thm-existence}, item (i) from Proposition~\ref{prop:additional-properties} and $1-\p_x\vp$ (as derived from \eqref{non-degenerate}) into  uniform positive lower bounds on radii of analyticity. The foregoing claim, implicit in the analysis of \cite{CE-analyticity}, is explicitly worked out in \cite{CLW-analyticity}. This proves item (iii) of Proposition~\ref{prop:additional-properties}, and, after a homeomorphic reparametrization, the continuity in $s$ at fixed $\kappa$ in the $C^k$ topologies, for any $k\in\mN$.

Let us recall that here we restrict to curl-free flows and note that the main difference between \cite{CE-analyticity} and \cite{CLW-analyticity} is that \cite{CE-analyticity} studies how a real-analytic vorticity yields a real-analytic solution whereas \cite{CLW-analyticity} proves a similar result for Gevrey regularity.

\subsection*{Conformal flattening}

We conclude this appendix by discussing the existence of the conformal flattening used in Subsection~\ref{s:conform}. The normalization used in Theorem~\ref{thm-existence} does ensure that every wave along the global bifurcation curve admits a conformal mapping from the fixed strip $\Omega_{0_{\mR}}=\mR\times(-1,0)$ onto the corresponding fluid domain $\Omega_{\zeta}$, that preserves horizontal $T$-periodicity.

Let us stress that without the normalization we would still know that there exists a unique $d>0$, called \emph{conformal mean depth}, such that there would exist such a conformal map from $\mR\times(-d,0)$ to $\Omega_\zeta$. In \cite[Theorem 5]{CSV-acta}, the conformal mean depth is fixed prior to the construction of the global bifurcation curve. Since the bifurcating constant flow has conformal mean depth $d=1$ in our dimensionless setting \eqref{changeofvarible}, so do all waves along the global bifurcation curve \eqref{def:waveset}. Note that in general the conformal mean depth differs from the physical mean depth. The latter is easier to define but the former is more deeply connected to the underlying analysis.

As pointed out in Subsection~\ref{s:conform}, the one-dimensional change of variable $\rho$ introduced there is inherited by restriction to the surface of the corresponding conformal flattening of the full two-dimensional domain $\Omega_\zeta$. Explicitly,  $\rho:=U_1(\cdot,0)$ where $(\ux,\uz)\mapsto (U_1(\ux,\uz),U_2(\ux,\uz))$ is an invertible conformal mapping from $\Omega_{0_{\mR}}$ onto $\Omega_{\zeta}$, such that, for any $\uz\in[-1,0]$, $(U_1(\cdot,\uz)-\Id_{\mR},U_2(\cdot,\uz))$ is $T$-periodic. Such a pair $(U_1,U_2)$ is obtained from the $(U^{\rm CSV},V^{\rm CSV})$ of \cite{CSV-acta} by scaling and translation. 

Let us only stress that $\rho$ is indeed a good change of variables. This is essentially equivalent to checking that the graph parametrization property holds, a fact recalled above but not at the core of \cite{CSV-acta} (where this occurs only for special cases of the analysis there). Explicitly we want to check that $\rho'$ is everywhere positive. 

To this end, we first note that in our normalization the periodicity of $\vp$, as required in Theorem~\ref{thm-existence}, forces $m=-1$ in \eqref{eqns:ww;5;steady}. Indeed, from the first three equations of \eqref{eqns:ww;5;steady}, we deduce that $\psi\big(U_1(\ux,\uz),U_2(\ux,\uz)\big)=m\uz$. Then the Cauchy--Riemann equations and \eqref{eqsphipsi} yield
\[
m=\p_{\uz}(\psi\circ(U_1,U_2))
=\p_{\ux}(\phi\circ(U_1,U_2)-U_1)\,.
\]
Restricting to $\uz=0$ and averaging over one period, we obtain $m=-1$ since both $\vp\circ\rho$ and $\rho-\Id_{\mR}$ are periodic. The equation at $\uz=0$ then reads $\rho'\,\big(1-(\p_x\vp)\circ\rho\big)=1$. Since as proved above $1-\p_x\vp$ is everywhere positive, so is $\rho'$.

\subsection*{Choice of global parametrizations}

 To complete the proof of item (ii) of Proposition~\ref{prop:additional-properties}, note that the above identity for $\rho'$, combined with parity, yields $\rho=(\Id_\mR-\vp)^{-1}$. The analytic implicit function theorem thus
transfers the joint real-analyticity of item (iii) to $\rho$, and
\eqref{def-UV} (with $G[\zeta]\vp=-\p_x\zeta$) and
\eqref{def-uduw} further transfer it to $\ud$ and $\uw$.

For each $\kappa$, start from a parametrization satisfying Theorem~\ref{thm-existence}, chosen near $s=0$ by carrying out local bifurcation with $\kappa$ as an additional parameter after scaling to period $2\pi$, so that the expansions of item (ii) of Theorem~\ref{thm-existence} hold locally uniformly in $\kappa$. Denote by $\ud^{[n]}_{\kappa,s}$ and $\uw^{[n]}_{\kappa,s}$ the $n$th derivatives of the scaled coefficients $\ud_{\kappa,s}(\frac{\cdot}{\kappa})$ and $\uw_{\kappa,s}(\frac{\cdot}{\kappa})$, and set
\[
A_\kappa(s):=\frac{1}{\min_x\{\ud_{\kappa,s}\}}+\frac{1}{\min_x\{\uw_{\kappa,s}\}}+\sup_{n\geq0}\left(\frac{\|\ud^{[n]}_{\kappa,s}\|_{L^\infty}+\|\uw^{[n]}_{\kappa,s}\|_{L^\infty}}{(n!)^2}\right)^{\frac{1}{n+1}}\,.
\]
By local joint analyticity the numerator is bounded by $C^{n+1}n!$, locally in $s$ at fixed $\kappa$, so the terms in the supremum tend to zero locally uniformly. Thus $A_\kappa$ is continuous, and $A_\kappa(0)=2+\gamma_0(\kappa)+\frac{1}{\gamma_0(\kappa)}$. Set
\begin{align*}
M_\kappa(s)&:=\max\left\{A_\kappa(0)+1,\ \max_{\min(0,s)\leq r\leq\max(0,s)}A_\kappa(r)\right\}\,,\\
\widetilde{s}_\kappa(s)&:=s+\sgn(s)\big(M_\kappa(s)-A_\kappa(0)-1\big)\,.
\end{align*}
Then $s\mapsto\widetilde{s}_\kappa(s)$ is an increasing homeomorphism of $\mR$ onto itself, equal to the identity near zero, with $|s|\leq|\widetilde{s}_\kappa(s)|$ and $A_\kappa(s)\leq A_\kappa(0)+1+|\widetilde{s}_\kappa(s)|$. The latter bound yields the claimed uniformity on rectangles, and the former preserves the locally uniform small-amplitude estimates. All other assertions of Theorem~\ref{thm-existence} and Proposition~\ref{prop:additional-properties} are unchanged: in particular, the local analytic parametrizations are recovered through $\tau\mapsto\widetilde{s}_\kappa(S_{\kappa,s_0}(\tau))$. We henceforth denote the new parameter again by $s$.

\section{Pseudodifferential calculus}
\label{Pseudo}

We recall that in Section~\ref{sec:formulation} Definition~\ref{def:PDOonR} introduces the amplitude and symbol classes on $\mR$, together with the corresponding quantization leading to pseudodifferential operators with measure, whereas Definition~\ref{def:toroidal-op} introduces the toroidal symbol classes and the corresponding quantization leading to toroidal pseudodifferential operators with measure. We collect in the present appendix the required calculus facts, restricting to those actually used in our proofs.

The main upshot is that the weighted symbolic calculus is identical to its weightless counterpart. This follows almost immediately from the connection
\begin{align}\label{pseudo-reduc}
\Op_X(a)(f)&\,=\, \frac{1}{\sqrt{X'}}\Op_{\Id_{\mR}}(a)(\sqrt{X'}f)\,,&
\Op_X(b)(f)&\,=\, \frac{1}{\sqrt{X'}}\Op_{\Id_{\mR}}(b)(\sqrt{X'}f)\,,&
\end{align}
that holds at least when $f\in C^\infty_c(\mR)$. Below we derive our formulas through this connection, or its toroidal counterpart. 

The corresponding computations are used extensively throughout Section~\ref{sec:conjugation}.

Another motivation is to provide formulas that are so explicit that checking the transfer of regularity as used in the proof of Proposition~\ref{thm-analy-index} is immediate.

\subsection*{Pseudodifferential operators on $\mR$}

\subsubsection*{From amplitudes to symbols}

\begin{proposition}\label{prop-exp-amplitude}
Let $m\in\mR$ and $a\in  A^m(\mR^3)$ be an amplitude. Define 
\be \label{symbolofamplitude}
b(y,\eta):=\f{1}{2\pi}\int_\mR\int_\mR a(y,z,\xi)\,\e^{\i(y-z)(\xi-\eta)}\,\d z\,\d\xi\,,
\ee 
as an oscillatory integral. Then $b$ is the unique symbol in $S^m(\mR^2)$ such that 
\be\label{symbolidentification}
\Op_X\big(a\big)=\Op_X\big(b\big).
\ee
Moreover, $b$ possesses the asymptotic expansion
\be\label{expansionofsymbol}
b(y,\eta)\sim\sum_{\alpha=0}^\infty \frac{1}{\,\i^{\alpha}\,\alpha!}\,
\partial_\eta^\alpha\partial_z^\alpha a(y,y,\eta).
\ee
\end{proposition}

Formulas \eqref{symbolofamplitude} and~\eqref{expansionofsymbol} are exactly (3.4) and (3.6) in \cite[Chapter~7, Section~13]{Taylor-book-P2} that cover the case $X=\Id_{\mR}$; see \cite[Chapter~7, Section~13, Proposition~3.1]{Taylor-book-P2} (specialized to $\rho=1$, $\delta=0$) for a proof of these formulas. This is readily extended to the general case through \eqref{pseudo-reduc}.

Let us simply supplement Formula \eqref{symbolofamplitude} with a convergent formula by which checking the propagation of regularity is straightforward. To do so, we introduce $\chi:\mR \rightarrow \mR$ a smooth cut-off function that equals constantly $1$ on $[-1,1]$ and vanishes constantly on $\mR\setminus [-2,2]$. Then
\begin{align}\label{pseudo-analytic1}
b=b_{\rm diag, LF}+b_{\rm diag, HF}+b_{\rm off\hbox{-}diag}
\end{align}
with
\begin{align*}
b_{\rm diag,LF}(y,\eta)&:=\f{1}{2\pi}\int_\mR\int_\mR \chi(y-z)\,\chi(\xi-\eta)\,a(y,z,\xi)\,\e^{\i(y-z)(\xi-\eta)}\,\d z\,\d\xi\,\\
b_{\rm diag,HF}(y,\eta)
&:=\f{1}{2\pi}\int_\mR\int_\mR \frac{\i^M(1-\chi(\xi-\eta))}{(\eta-\xi)^M}\,\p_z^M\left(\chi(y-\cdot)\,a(y,\cdot,\xi)\right)(z)\,\e^{\i(y-z)(\xi-\eta)}\,\d z\,\d\xi\,,\\
b_{{\rm off\hbox{-}diag}}(y,\eta)
&:=\f{1}{2\pi}\int_\mR\int_\mR \frac{\i^M(1-\chi(y-z))}{(y-z)^{M}}\,\p_\eta^M\!a(y,z,\xi)\,\e^{\i(y-z)(\xi-\eta)}\,\d z\,\d\xi\,,
\end{align*}
where $M\in\mN$ is chosen such that $M\geq m+2$, all the involved integrands being integrable.

\subsubsection*{Adjoint operators}

Since $f\mapsto \sqrt{X'}\,f$ defines an isometry between $L^2(\mR;X'(y)\d y)$ and $L^2(\mR)$, we may also deduce from the corresponding classical computation the weighted computation of the formal adjoint. Explicitly, denoting with an exponent $\dagger_{X}$ the formal adjoint for the $L^2(\mR;X'(y)\d y)$ Hilbert structure, for an amplitude $a\in A^\infty(\mR^3)$, there holds 
\begin{align}\label{adjoint-o_R}
(\Op_X(a))^{\dagger_{X}}&:=\Op_X(a^\dagger)\,,&
a^\dagger(y,z,\eta)&:=\overline{a(z,y,\eta)}\,.
\end{align}

\subsection*{Toroidal pseudodifferential operators, on $\mT_\kappa$}

Likewise, to begin with, note that
\begin{align}\label{pseudoT-reduc}
\Op_{\kappa,X,{\rm per}}(b)(f)&\,=\, \frac{1}{\sqrt{X'}}\Op_{\kappa,\Id_{\mR},{\rm per}}(b)(\sqrt{X'}f)\,,&
\end{align}
that holds at least when $f\in C^\infty(\mT_\kappa)$.

\subsubsection*{Adjoint of multipliers}

When $b\in S^\infty(\mT_\kappa\times\mR)$ is spatially homogeneous, that is, $\p_yb\equiv0$, the formal adjoint for the $L^2(\mT_\kappa;X'(y)\d y)$ Hilbert structure of the associated shifted toroidal pseudodifferential operator is readily computed to be
\ba\label{adjoint-o}
\Op_{\kappa,X,{\rm per},\xi}(b)^{\dagger_{\kappa,X,{\rm per}}}
\,=\,
\Op_{\kappa,X,{\rm per},\xi}(\,\overline{b}\,)\,,
\ea
for any $\xi\in\mR$.

\subsubsection*{Composition}

\begin{proposition}
Let $(m_1,m_2)\in\mR^2$, $p\in S^{m_1}(\mT_\kappa\times\mR)$ and $q\in S^{m_2}(\mT_\kappa\times\mR)$. There exists a unique $p\#_\kappa q\in S^{m_1+m_2}(\mT_\kappa\times\mR)$ such that for every $\xi\in\mR$,
\be
\Op_{\kappa,X,{\rm per},\xi}(p)\circ
\Op_{\kappa,X,{\rm per},\xi}(q)
=\Op_{\kappa,X,{\rm per},\xi}(p\#_\kappa q),
\ee
and, moreover,
\be\label{asymptotic_expansion}
p\#_\kappa q\sim \sum_{\alpha=0}^\infty \frac{1}{\i^{\alpha}\alpha!}\p_\eta^\alpha p\,\p_y^\alpha q\,.
\ee
\end{proposition}

The relation \eqref{pseudoT-reduc} reduces the analysis to the case $X=\Id_{\mR}$, so that the existence and the expansion follows from \cite[Theorem~4.7.10]{RT_torus} specialized to the case when symbols possess extensions (which is the only case considered here) as in \cite[Remark~4.7.11]{RT_torus}. 

The uniqueness is directly deduced from \eqref{recover-symbol} since necessarily
\begin{align*}
p\#_\kappa q(y,\eta)
&=\sqrt{X'(y)}\,\Op_{\kappa,X,{\rm per},\eta}(p)\circ
\Op_{\kappa,X,{\rm per},\eta}(q)\left(\frac{1}{\sqrt{X'}}\right)(y)\\
&=\,\Op_{\kappa,\Id_{\mR},{\rm per},\eta}(p)\circ
\Op_{\kappa,\Id_{\mR},\eta}(q)\left(\textbf{1}_{\mT_\kappa}\right)(y)\,.
\end{align*}

In the special case when $q$ is spatially homogeneous, that is, $\p_yq\equiv0$, a direct computation proves the much simpler relation
\begin{align}\label{pseudo-analytic2}
p\#_\kappa q\,=\,p\,q\,.
\end{align}
It is only under this trivial form, with $q$ a power of scaled Japanese bracket, that we need to check the propagation of regularity for symbols of compositions, in the proof of Proposition~\ref{thm-analy-index}. 

\subsubsection*{$L^2$ boundedness}

To conclude, we need to transform the boundedness of symbols (encoded by the associated seminorms) into boundedness of operators acting on suitable Sobolev spaces, as defined in \eqref{shifted-norm}.

\begin{proposition}\label{prop-analytic-GN}
Let $m\in\mR$, $\tau\in\mR$ and $b\in S^m(\mT_\kappa\times\mR)$.\\
There exists $K\geq 0$ such that for any $\xi\in\mR$
\[
\|\Op_{\kappa,X,{\rm per},\xi}(b)\|_{H_{\kappa,X,\xi}^{\tau+m}(\mT_\kappa)\to H_{\kappa,X,\xi}^{\tau}(\mT_\kappa)}\,\leq\,K\,.
\]
\end{proposition}

This is a direct consequence of \cite[Corollary~4.8.3]{RT_torus}.

To supplement Proposition~\ref{prop-analytic-GN} with an observation, used in the proof of Proposition~\ref{thm-analy-index}, that the regularity of symbols on other parameters is transferred to the regularity of operators for the strong operator topology, one may first note that the uniform boundedness provided by Proposition~\ref{prop-analytic-GN} (locally in a complex neighborhood when dealing with real-analyticity) reduces the proof of such an observation to checking that the regularity of the action on elements of a Hilbert basis. In turn the foregoing is readily derived from \eqref{recover-symbol}
\begin{align}\label{pseudo-analytic3}
\Op_{\kappa,X,{\rm per},\xi}(b)\left(\frac{\e^{\i \kappa j\,\cdot}}{\sqrt{X'}}\right)
&\,=\, b(\cdot,\kappa\,j+\xi)\,\frac{\e^{\i \kappa j\,\cdot}}{\sqrt{X'}}\,,&j\in\mZ\,.
\end{align}

\section{The Egorov theorem}
\label{appen-Egorov}

We sketch here a proof of Proposition~\ref{lem-Egorov}. To a large extent it is identical to one of the classical proofs of the classical Egorov theorem, as provided in \cite[Chapter~7, Theorem 8.1]{Taylor-book-P2}. Our motivation is to check that it interacts well with our framework, encoded by the notion of shifted toroidal pseudodifferential operators. One thing we gain is that, following the discussion near \eqref{recover-symbol}, we may prove that the smoothing remainder is also a shifted toroidal pseudodifferential operator.

We study $P_{\sigma,\xi}:=\e^{-\i \sigma A_\xi} P_\xi \, \e^{\i \sigma A_\xi}$ through the equation it satisfies,
\begin{align*}
\p_\sigma P_{\cdot,\xi}+[\,\i A_\xi,P_{\cdot,\xi}]&\,=\,0\,,&
P_{0,\xi}=P_\xi\,.
\end{align*}
To begin with, we build recursively $(p_{j,\sigma})_{j\in\mN}$ such that, for any $j\in\mN$, $p_{j,\sigma}\in S^{m-\frac{j}{2}}(\mT\times\mR)$, and, for any $N\in\mN$, setting $p_{[N],\sigma}:=\sum_{j=0}^Np_{j,\sigma}$ and $P_{[N],\sigma,\xi}:=\Op_{{\per},\xi}(p_{[N],\sigma})$, one obtains  
\begin{align*}
\p_\sigma P_{[N],\cdot,\xi}+[\,\i A_\xi,P_{[N],\cdot,\xi}]&\,\in\,\Psi^{m-\frac{1+N}{2}}(\mT\times\mR)\,,&
P_{[N],0,\xi}=P_\xi\,.
\end{align*}
Explicitly we choose $p_{0,\cdot}$ constant in $\sigma$ as $p_{0,\sigma}:=p$, and, for any $j\in\mN$, we denote $r_{j,\sigma}$ the symbol of the residue 
\[
\Op_{{\per},\xi}(r_{j,\sigma})
\,=\,\p_\sigma P_{[j],\cdot,\xi}+[\,\i A_\xi,P_{[j],\cdot,\xi}]
\]
then we set
\[
p_{j+1,\sigma}:=-\int_0^\sigma r_{j,\tau}\,\d\tau\,.
\]
At this stage, we invoke Borel's lemma on asymptotic summability of symbols, to obtain a symbol $p_{[\infty],\sigma}\in\,S^{m}(\mT\times\mR)$ such that
\[
p_{[\infty],\sigma}\sim \sum_{j=0}^\infty p_{j,\sigma}\,.
\]
Then, we set $P_{[\infty],\sigma,\xi}:=\Op_{{\per},\xi}(p_{[\infty],\sigma})$ and obtain  
\begin{align*}
R_{[\infty],\cdot,\xi}:=
\p_\sigma P_{[\infty],\cdot,\xi}+[\,\i A_\xi,P_{[\infty],\cdot,\xi}]&\,\in\,\Psi^{-\infty}(\mT\times\mR)\,,&
P_{[\infty],0,\xi}=P_\xi\,.
\end{align*}
Finally, we observe that from
\[
P_{\sigma,\xi}-P_{[\infty],\sigma,\xi}
=-\int_0^\sigma\e^{-\i(\sigma-\tau)A_\xi}R_{[\infty],\tau,\xi}\e^{\i(\sigma-\tau)A_\xi}\,\d\tau
\]
it follows that $P_{\sigma,\cdot}-P_{[\infty],\sigma,\cdot}$ satisfies the symmetry constraint \eqref{xi-algebra} and is a smoothing operator thus takes the form $\Op_{{\rm per},\cdot}(p_{[-\infty],\sigma})$, for some $p_{[-\infty],\sigma}\in \Psi^{-\infty}(\mT\times\mR)$. The proof is concluded by setting $p_\sigma:=p_{[\infty],\sigma}+p_{[-\infty],\sigma}$.

\bigskip

\noindent{\bf Elaboration process and use of A.I.} The initial idea of investigating high-frequency spectral instability by relating the linearized operator to a constant-coefficient operator emerged during a visit of the first author to the third author in Beijing in Fall 2024. After a year-long work, some further important progress was made during the visit of the first two authors to the third author in Beijing in Summer 2025, when the first reduction to a constant-coefficient operator, presented in Section 4, was developed. 
After several more months of struggling with the remaining difficulties, further key ideas underlying Steps 4–7 were developed during the winter of 2025–2026. The first complete version containing Theorem~\ref{thm-main} and a preliminary version of Theorem~\ref{thm-shape} was achieved in April 2026. Final results were polished during a visit of the second author to the first, in Rennes in Summer 2026. Since then, we have carried out several rounds of revisions to refine the proofs and exposition. ChatGPT (OpenAI) was used to audit the manuscript at the final stage of preparation, mid-December~2026. A.I. tools played no substantive role in the development of the mathematical results and proof strategies presented in the present paper.

\bigskip

\bibliographystyle{alphaabbr}
\bibliography{wwlarge.bib}

\end{document}